\RequirePackage[l2tabu,orthodox]{nag}
\documentclass
[11pt,letterpaper]
{article}

\usepackage[notes=true,later=false,camera=false]{dtrt}
\usepackage[utf8]{inputenc}
\usepackage{ stmaryrd }
\usepackage{xspace,enumerate}
\usepackage[T1]{fontenc}
\usepackage[full]{textcomp}
\usepackage[american]{babel}
\usepackage{mathtools}
\usepackage{booktabs,tabularx}

\usepackage{amsthm}
\usepackage{thmtools}
\usepackage[capitalise,nameinlink]{cleveref}

\usepackage{empheq}

\hypersetup{
colorlinks=true,
urlcolor=NavyBlue,
linkcolor=NavyBlue,
citecolor=PineGreen,
linktocpage=true,
}
\renewcommand*\backref[1]{\ifx#1\relax \else (pg. #1) \fi}

\renewcommand{\le}{\leqslant}
\renewcommand{\ge}{\geqslant}

\usepackage{paralist}
\usepackage{turnstile}
\usepackage[framemethod=TikZ]{mdframed}
\mdfsetup{frametitlealignment=\center}
\usepackage{tikz}
\usepackage{caption}
\DeclareCaptionType{Algorithm}
\usepackage{newfloat}

\newtheorem{theorem}{Theorem}[section]
\newtheorem{lemma}[theorem]{Lemma}
\newtheorem*{lemma*}{Lemma}
\newtheorem{claim}[theorem]{Claim}
\newtheorem{proposition}[theorem]{Proposition}
\newtheorem{fact}[theorem]{Fact}
\newtheorem{corollary}[theorem]{Corollary}
\newtheorem{conjecture}[theorem]{Conjecture}

\theoremstyle{definition}
\newtheorem{definition}[theorem]{Definition}
\newtheorem*{definition*}{Definition}
\newtheorem{remark}[theorem]{Remark}

\newtheorem{example}[theorem]{Example}

\usepackage[linesnumbered,ruled]{algorithm2e}
\crefname{lemma}{Lemma}{Lemmas}
\crefname{fact}{Fact}{Facts}
\crefname{theorem}{Theorem}{Theorems}
\crefname{mtheorem}{Theorem}{Theorems}
\crefname{itheorem}{Theorem}{Theorems}
\crefname{corollary}{Corollary}{Corollaries}
\crefname{claim}{Claim}{Claims}
\crefname{example}{Example}{Examples}
\crefname{algorithm}{Algorithm}{Algorithms}
\crefname{problem}{Problem}{Problems}
\crefname{definition}{Definition}{Definitions}
\crefname{equation}{Eq.}{Eq.}
\crefname{strategy}{Strategy}{Strategies}
\crefname{observation}{Observation}{Observations}

\Crefname{algocf}{Algorithm}{Algorithms}

\usepackage[
letterpaper,
top=1.2in,
bottom=1.2in,
left=1in,
right=1in]{geometry}
\usepackage{newpxtext} 
\usepackage[scr=rsfso]{mathalfa}
\usepackage{bm}

\usepackage{microtype}

\usepackage{footnotebackref}

\renewcommand{\bar}{\overline}
\newcommand{\rank}{\operatorname{rank}}
\newcommand{\cT}{\mathcal{T}}

\newcommand{\AND}{\operatorname{AND}}

\allowdisplaybreaks

\newcommand{\eps}{\varepsilon}

\newcommand{\F}{{\mathbb F}}
\newcommand{\cF}{{\mathcal F}}
\newcommand{\E}{{\mathbb E}}
\newcommand{\cE}{{\mathcal E}}

\newcommand{\1}{\mathbf{1}}

\newcommand{\C}{\mathbb C}

\newcommand{\cH}{\mathcal H}

\newcommand{\cA}{\mathcal A}

\newcommand{\cG}{\mathcal G}

\newcommand{\mper}{\,.}

\newcommand{\seq}{\subseteq}

\renewcommand{\emptyset}{\varnothing}
\renewcommand{\geq}{\geqslant}
\renewcommand{\leq}{\leqslant}

\renewcommand{\epsilon}{\varepsilon}

\newcommand{\ignore}[1]{}

\AtBeginDocument{%

}
\begin{document}

\title{Counting and Concentration on Pseudorandom Hypergraphs}
\author{%
  Arpon Basu\\
  Princeton University\\
  \texttt{arpon.basu@princeton.edu}
  \and
  Max Hopkins\thanks{
    Supported by NSF Award DMS-2424441.%
  }\\
  Institute for Advanced Study\\
  \texttt{nmhopkin@ias.edu}
}
\maketitle

\vspace{-1em}
\begin{abstract}
Motivated by recent progress in average-case hardness amplification and PCPs, we initiate the study of concentration of measure for pseudorandom hypergraphs. Let $X$ be a $d$-partite simplicial complex. Generalizing Hoeffding's bound for U-statistics (JASA '63), Dikstein and Hopkins (FOCS '24) proved that for any $\mathcal{F} \subset X(k)$ of a sufficiently strong local-spectral expander $X$, the probability a random $s \sim X(d)$ over-samples $\mathcal{F}$ is at most

\[
\Pr_{s \sim X(d)}[\mathbb{E}_{t \subset s}[t \in \mathcal{F}] > \mu(\mathcal{F}) + \alpha ] \leq \exp\left(-\Omega\left(\alpha^2 \frac{d}{k}\right)\right),
\]
and that this is tight for worst-case $\mathcal{F}$ despite the sum $\mathbb{E}_{t \subset s}[t \in \mathcal{F}]$ involving ${d \choose k}$ indicators.

In this work, we prove this barrier may be side-stepped if $\mathcal{F}$ is \emph{pseudorandom}: if every intersection of co-dimension two links of $\mathcal{F}$ has no significant density bump over rectangles of exponentially small measure, then the tail instead decays as
\[
\Pr_{s \sim X(d)}[\mathbb{E}_{t \subset s}[t \in \mathcal{F}] > \mu(\mathcal{F}) + \alpha ] \leq \exp\left(-\Omega\left(\alpha^2 {d \choose k}\right)\right).
\]
 We show a link-intersection condition of this type is necessary to achieve such a bound.

The technical core of our bound is a new \emph{counting lemma} for pseudorandom $\mathcal{F}$ in the spirit of the classic theory of quasirandom graphs of Chung, Graham, and Wilson (Combinatorica '89) and recent hypergraph analogs. In particular, for any sufficiently strong partite local-spectral expander $X(d) \subseteq [N]^d$, family $\mathcal{H} \subset {[d] \choose k}$, and pseudorandom $\mathcal{F} \subseteq X(k)$, the probability a random $s \in X(d)$ is homomorphic to $\mathcal{H}$ is at most
\[
\Pr_{s \sim X(d)}[\forall I \in \mathcal{H}: s_I \in \mathcal{F}] \leq (1+o(1))\prod\limits_{I \in \mathcal H} \mu(\mathcal{F}_I),
\]
approaching the independent product of its (coordinate-wise) densities.

\end{abstract}

\pagenumbering{gobble}

\clearpage
 \microtypesetup{protrusion=false}
 \setcounter{tocdepth}{2}
\renewcommand{\baselinestretch}{1.0}\normalsize
\renewcommand{\baselinestretch}{1.1}\normalsize
  \microtypesetup{protrusion=true}
\thispagestyle{empty}
\setcounter{page}{0}

\pagestyle{plain}
\pagenumbering{arabic}

\tableofcontents
\newpage
\section{Introduction}

High dimensional expansion is a nascent but rapidly growing theory of expanding hypergraphs that has driven a wide variety of breakthroughs across approximate sampling \cite{ALGV19}, quantum computation \cite{PK22,anshu2023nlts}, coding theory \cite{DELLM22}, complexity \cite{BMVY25stoc}, and pseudorandomness \cite{hsieh2025explicit}. While there are by now several non-equivalent notions of high dimensional expansion, among the most broadly used is the foundational notion of \textit{local-spectral expanders} \cite{kaufman2016isoperimetric,Opp18}, which controls the expansion of local neighborhoods (links) of the hypergraph.

One of the central properties of spectral HDX, used, e.g., in agreement testing and quasi-linear size PCPs \cite{DK17,DD19,DD24a,BM24,DDL24,BLM24,BMVY25stoc}, codes \cite{AJQST20,dinur2021list,doron2022high}, and hardness amplification \cite{Dikstein2026HighRate}, is their strong \textit{concentration of measure} properties. Given a hypergraph $X(d) \subset {[N] \choose d}$, let $X(k)$ denote the family of $k$-sets that appear as a subset of some $d$-set of $X(d)$. Building on \cite{KM17,DK17,KO20,DDFH18,alev2020improved}, Dikstein and Hopkins \cite{dikstein2024chernoff} recently proved that for any $\mathcal{F} \subset X(k)$ of a sufficiently strong local-spectral HDX $X$, the probability a random $s \sim X(d)$ over-samples $\mathcal{F}$ admits a Chernoff-type tail of the form
\begin{equation}\label{intro:eq-DH}
\Pr_{s \sim X(d)}[\mathbb{E}_{t \subset s}[t \in \mathcal{F}] > \mu(\mathcal{F}) + \alpha ] \leq \exp\left(-\Omega\left(\alpha^2 \frac{d}{k}\right)\right).
\end{equation}

For $k=1$, \eqref{intro:eq-DH} generalizes the classic Chernoff-Hoeffding bound for sampling without replacement. For larger $k$, it generalizes Hoeffding's \cite{hoeffding1963probability} classic bound for U-statistics\footnote{This corresponds to the setting where $X$ is the complete multi-partite complex, i.e., $s=(v_1,\ldots,v_d)$ are i.i.d. In this case $\mathbb{E}_{t \subset s}[t \in \mathcal{F}]$ might measure, e.g., collision probability or other basic statistics for degree higher than $1$.} and the corresponding bound of Impagliazzo, Kabanets, and Wigderson \cite{impagliazzo2009new} for the complete complex used for combinatorial parallel repetition of PCPs.

While \eqref{intro:eq-DH} is tight for worst-case $\cF$ \cite{dikstein2024chernoff}, it is unsatisfactory that the resulting concentration \textit{decays} as the hypergraph uniformity $k$ increases --- since \eqref{intro:eq-DH} averages over the increasing ${d \choose k}$ variables as $k$ increases, one might naively hope to achieve a much stronger bound scaling with $\exp(-\alpha^2 {d \choose k})$. Indeed the tightness of \eqref{intro:eq-DH} turns out to be a serious barrier in application. All known constructions of spectral HDX have degree at least $\exp(d^2)$.\footnote{Indeed there is some evidence suggesting this is necessary in general \cite{dikstein2024chernoff}, and is known to be necessary assuming $X$ satisfies \eqref{intro:eq-DH} in all links (and is sufficiently regular).} Since one pays in the degree when using HDX as a gadget, if the best achievable concentration is $\exp(-d)$, this results in a \textit{quasipolynomial} relation between the size blowup and resulting parameter amplification (e.g.\ distance amplification, soundness, error reduction etc), ruling out direct use of spectral HDX in many applications.\footnote{While this barrier may be partially side-stepped in some cases by, e.g., using neighborhoods rather than faces of the HDX, this comes at the cost of increasing other key parameters such as alphabet size. See, e.g., \cite{Dikstein2026HighRate}.}

The tight example for \eqref{intro:eq-DH} is a highly structured function: one fixes a subset $A \subset [N]$ of the vertices of $X$, and takes the family of $k$-sets that hit $A$. This form of obstruction is familiar in the study of hypergraphs (and in some sense corresponds to $\cF$ being a `degree 1' function, coming from vertices). Similar obstructions are well understood within the theory of Boolean function analysis and \textit{global hypercontractivity}, where a series of works \cite{friedgut1999sharp,hatami2012structure,keevash2019hypercontractivity,subhash2018pseudorandom,bafna2022hypercontractivity,gur2022hypercontractivity,keller2023sharp,hopkins2025hypercontractivity} have shown that such local functions are the \textit{only} obstructions to the powerful hypercontractive inequality, with deep applications in extremal, probabilistic, and algebraic combinatorics \cite{friedgut1999sharp,keevash2019hypercontractivity,keller2023sharp,keller2024t}, hardness of approximation and PCPs \cite{dinur2018towards,subhash2018pseudorandom,minzer2026near}, and even number theory \cite{green2024new}.

Inspired by this line of work, we ask whether it is possible to circumvent the singly exponential bound of \eqref{intro:eq-DH} by the development of an analogous theory of \textit{pseudorandom hypergraphs}. Our main contribution is the identification of an essentially necessary and sufficient condition such that any pseudorandom $\cF \subset X(k)$ of a sufficiently strong local-spectral HDX satisfies

\begin{equation}\label{intro:eq-main-result}
\Pr_{s \sim X(d)}[\mathbb{E}_{t \subset s}[t \in \mathcal{F}] > \mu(\mathcal{F}) + \alpha ] \leq \exp\left(-\Omega\left(\alpha^2\binom{d}{k}\right)\right),
\end{equation}
i.e., the ${d \choose k}$ indicators $\mathbf{1}[t \in \cF]$ indeed mimic independent variables despite their heavy correlation.

Our notion of pseudorandomness (cf., \Cref{def:container-pseudorandom-intro}) is inspired by the theory of local-spectral expansion in combination with the classic theory of quasirandom graphs of Chung, Graham, and Wilson \cite{ChungGW89}. Roughly speaking, we require that the \textit{intersections} of codimension-two links of $\cF$ satisfy a one-sided quasirandomness condition, in which all sufficiently large sub-rectangles have density close to the expected average. In particular, we call $\mathcal{F}$ $(\eps,\delta)$-pseudorandom, if every `test' sub-rectangle whose sides have density at least $\eps$ deviates from its expected average by at most $\delta$ (see \Cref{def:container-pseudorandom-intro}, and \Cref{sec:related} for discussion of prior hypergraph quasirandomness conditions).

The technical core of our result is a new \textit{hypergraph counting lemma} for pseudorandom hypergraphs. In particular, we show that for any fixed pattern $\cH \subset {[d] \choose k}$, $d$-partite local-spectral expander $X$, and ($\varepsilon,\delta$)-pseudorandom $\cF \subset X(k)$, the probability across a random $v=(v_1,\ldots,v_d) \sim X(d)$ that every $v_I \in \cF$ for each $I \in \cH$ is at most
\[
\Pr_{(v_1,\ldots,v_d) \sim X(d)}\left[\forall I \in \cH:v_I\in\cF_I\right] \leq (1+o_{\varepsilon}(1))\prod\limits_{I \in \cH} (\mu(\cF_I)+\delta),
\]
where, as we discuss in more detail below, $\cF_I$ is the part of $\cF$ depending on the coordinate set $I \in {[d] \choose k}$, and $\mu(\cF_I)$ is its corresponding density in the projection of $X(d)$ onto $I$.

Finally, we prove that bounding link intersections is necessary in some form for a counting bound of this strength, and that our quantitative dependencies on $(\varepsilon,\delta)$ are close to tight.

\subsection{Main Results}

\subsubsection{Preliminaries}
We start with a few brief preliminaries before stating our main results more formally. We refer the reader to \Cref{sec:prelims} for further preliminary details.

\parhead{Partite Simplicial Complexes (`$X$')} A pure simplicial $d$-dimensional complex $X$ on $[N]$ consists of a $d$-uniform hypergraph $X(d) \subset {[N] \choose d}$ and its downward closure, where $X(i) \subset {[N] \choose i}$ is the set of $i$-sets contained in some $s \in X(d)$. We call the sets $s\in X(d)$ the \emph{top faces} of $X$.

We will work with complexes whose top faces are equipped with a distribution $\pi_d$, which induces distributions $\pi_i$ over $X(i)$ by first sampling $s\sim \pi_d$, then choosing a uniformly random size-$i$ subset $t \subset s$. For notational simplicity, we will assume $\pi_d$ is uniform throughout, though our results hold for general distributions.\footnote{With all definitions suitably modified} Below we drop the notation $\pi_i$ and simply write $t \sim X(i)$ to denote a face drawn from the induced distribution.

A complex $X$ is called \textit{$d$-partite} if its vertices $X(1)\seq[N]$ can be partitioned into $d$ parts $V_1 \sqcup V_2\sqcup \cdots \sqcup V_d$ such that every top face $s=(v_1,\ldots,v_d) \in X(d)$ has exactly one vertex $v_i \in V_i$ from every part. In this case, we may think of $X(d) \subset V_1 \times \cdots \times V_d$ as a subset of $d$-tuples of the associated cartesian product. Furthermore, we may think of sampling a top face tuple $(v_1,\ldots,v_d) \sim X(d)$ \textit{sequentially}, where at each step we draw $v_i$ conditioned on the \textit{prefix} $v_{<i}=(v_1,\ldots,v_{i-1})$. A prefix $v_{<i}$ is called \textit{valid} if there exists an extension of $v_{< i}$ to a full tuple $(v_1,\ldots,v_d) \in X(d)$. We will use this notation throughout.

Note if $X(d)=V_1 \times \cdots \times V_d$ (endowed with the uniform distribution), then each $v_i$ is drawn independently and uniformly from $V_i$ in this process as there is no dependence on the prefix.

\parhead{Sub-Hypergraphs (`$\cF$')} Let $d\geq k\geq 1$ be integers, and consider a $d$-partite complex $X$ with parts $V_1,\ldots,V_d$. A $k$-dimensional \emph{sub-hypergraph} of $X$ is a subset of $k$-faces $\cF \subset X(k)$.

In a partite complex, each face $t \in X(k)$ has a natural associated `color' $I \in {[d] \choose k}$ corresponding to the coordinates (parts) $t$ contains. We write $X[I]$ to denote the projection of $X$ to color set $I$, i.e., the top faces of the $|I|$-partite complex on vertex parts $\{V_i\}_{i \in I}$ given by drawing $(v_1,\ldots,v_d) \sim X(d)$ and projecting onto the coordinates indexed by $I$ (we'll denote the projection by $v_I$). In other words, $X[I]$ consists of $k$-tuples of the form
\[
X[I] \coloneqq \left\{ v_I \in \bigtimes_{i \in I} V_i: v=(v_1,\ldots,v_d) \in X(d)\right\}.
\]

Correspondingly, each sub-hypergraph $\cF \subset X(k)$ should really be thought of as a collection of ${[d] \choose k}$ $k$-partite hypergraphs $\cF_I = \cF \cap X[I]$, consisting of the hyperedges of color $I$ sitting on the $k$-partite product $\bigtimes_{i \in I} V_i$. For instance, for $k=2$ and $X(d)=V_1 \times \cdots \times V_d$, any $\cF \subset X(2)$ corresponds to ${[d] \choose 2}$ bipartite graphs, one for each $V_i \times V_j$ pair. The higher dimensional case is analogous.

Each of these component hypergraphs $\cF_I$ carries their own measure within the projection $X[I]$. In particular, we define the global and component-wise densities of $\cF$ as
\[
\mu(\cF):= \Pr_{t\sim X(k)}(t\in\cF),\qquad\mu(\cF_I):= \Pr_{t\sim X[I]}(t\in\cF_I).
\]
Below, if we introduce a sub-hypergraph $\cF$ without explicitly mentioning the ambient parent complex $X$, then the ambient complex $X$ is assumed to be the (downward closure of) the product space $V_1 \times \cdots \times V_d$, also called the \textit{complete $d$-partite complex}. We remark our results are new even for this setting.

\parhead{Pattern Hypergraphs (`$\cH$')} Finally, a `pattern' is a subset $\cH \subset {[d] \choose k}$ of the $k$-wise coordinate components $I$ discussed above. In particular, given a $d$-dimensional parent complex $X$, a sub-hypergraph $\cF \subset X(k)$, and a pattern $\mathcal{H} \subset {[d] \choose k}$, our goal is to analyze the probability that when we draw a $d$-tuple $(v_1,\ldots,v_d)$ from the parent complex $X(d)$, the projection $v_I$ lies in $\cF_I$ for every $I \in \cH$. We call $v= (v_1, \ldots, v_d)\in X(d)$ \emph{homomorphic} to $\cH$ if this holds.

\parhead{Links and High-Dimensional Expansion} Our counting and concentration results will hold when the parent complex $X$ is a \textit{local-spectral expander}, which we now briefly define. Given a complex $X$ and a face $t \in X(i)$, the \textit{link} of $t$ is the sub-complex $X_t=\{s \setminus t: t \subset s \in X\}$. The measure on the top faces of $X_t$ is the natural measure induced by $X$, namely, the weight of $\pi_t(s)$ is proportional to $\pi(t \cup s)$. For partite $X$, the links correspond to the \textit{conditionings} discussed above. In particular, drawing $v_i$ conditioned on the prefix $v_{<i}$ exactly corresponds to drawing a color $i$ vertex from the link $X_{v_{<i}}[i]$, and we will use this notation below.

When $i=d-2$ (co-dimension two), the link is a \textit{graph}. Informally, $X$ is called a $\lambda$-local-spectral HDX if all co-dimension two links are $\lambda$-expander graphs, and the base graph of every link is connected.\footnote{The base graph of a link is the graph given by the edge set $X_t(2)$.} Similarly, it is called a \textit{$\lambda$-product} if for every $i,j$ and face $s \in X$ excluding colors $\{i,j\}$, the pairwise projection $X_s[i,j]$ is a $\lambda$-spectral expander. These notions are equivalent up to minor quantitative factors.

\subsubsection{Pseudorandom Hypergraphs}

We now introduce our notion of pseudorandom hypergraphs $\cF \subset X(k)$ with respect to a parent complex $X$. Toward this end, let's start by recalling a standard notion of quasirandomness for bipartite graphs. A bi-partite graph $G_{1,2} \subset V_1 \times V_2$ is called \textit{quasirandom} if no sub-rectangle in the graph has a \textit{density bump}, i.e., for every $A_1 \subset V_1$ and $A_2 \subset V_2$ each of fractional size at least $\varepsilon$, the fraction of edges in $G_{1,2}$ within $A_1 \times A_2$ is no more than $\delta$ over the global edge-density of $G_{1,2}$:
\[
\frac{|G_{1,2} \cap (A_1 \times A_2)|}{|A_1 \times A_2|} \leq \frac{|G_{1,2}|}{|V_1 \times V_2|}+\delta = \mu(G_{1,2}) + \delta.
\]
Likewise, when $X(d)$ is the product $V_1 \times \cdots \times V_d$, an arbitrary sub-graph $\cF \subset X(2)$ splits into ${[d] \choose 2}$ bipartite graphs $G_{i,j}=\cF_{i,j}$ by color, and one requires that for every $i \neq j$, $A_i \subset V_i$ and $A_j \subset V_j$ of fractional size at least $\varepsilon$
\[
\frac{|G_{i,j} \cap (A_i \times A_j)|}{|A_i \times A_j|} \leq \frac{|G_{i,j}|}{|V_i \times V_j|}+\delta = \mu(G_{i,j}) + \delta.
\]
For sufficiently small $\varepsilon$,\footnote{While we are not aware of any exact statement of this sort in the literature, the below can reasonably be considered folklore for $\varepsilon$ on the order of $\prod_{\{i,j\} \in \cH}(\mu(G_{i,j})+\delta)$. E.g., for all $\mu_{i,j}=1/2$ and $\cH={[d] \choose 2}$, this would require $\varepsilon=\exp(-d^2)$. We will improve this bound to $\exp(-d)$, and show such dependence is also necessary.} it is well known that a \textit{counting lemma} holds for such pseudorandom graphs: for any pattern $\cH \subset {[d] \choose 2}$, the probability over a random $(v_1,\ldots,v_d) \sim V_1 \times \cdots \times V_d$ that each $(v_i,v_j) \in G_{i,j}$ is at most
\[
\Pr_{(v_1,\ldots,v_d)}[\forall \{i,j\} \in \cH: (v_i,v_j) \in G_{i,j}] \leq 2\prod_{\{i,j\} \in \cH}(\mu(G_{i,j})+\delta).
\]
In other words, the probability this occurs is, up to a constant, at most the probability $(v_i,v_j) \in G_{i,j}$ if all such pairs were drawn \textit{independently}, rather than as the projections of a single random $d$-tuple $(v_1,\ldots,v_d)$ where the $(v_i,v_j)$ pairs are highly correlated.

A priori, it is not so clear how one should extend this notion of pseudorandomness to hypergraphs $\cF \subset X(k)$ for $k>2$. For clarity, let's first do this again for the simpler case where $X(d)=V_1 \times \cdots \times V_d$ is the independent product, then see how to generalize the definition to sub-hypergraphs of a general parent complex $X$.

To start, it is instructive to first see what sort of hypergraphs $\cF \subset X(k)$ canonically \textit{fail} to admit a counting lemma. A simple example is to take a hypergraph defined by `lifting' some base graph $G \subset X(2)$. For instance, take $k=3$ and $\cH=\{\{1,2,j\}\}_{j \in \{3,\ldots,d\}}$. Let $G_{1,2} \subset V_1 \times V_2$ be a graph on the first two components, and define $\cF_{\{1,2,j\}}$ on color set $\{1,2,j\}$ simply to be the indicator of hitting $G_{1,2}$, i.e., all $(v_1,v_2,v_j)$ such that $(v_1,v_2) \in G_{1,2}$. Clearly the probability we sample a tuple $(v_1,\ldots,v_d)$ homomorphic to $\cH$ is simply $\mu(G_{1,2})$, the probability we sample the first pair $(v_1,v_2)$ in $G_{1,2}$, whereas the counting lemma would predict this should occur with probability $\mu^{|\cH|}=\mu^{d-2}$.

Informally, our main result may be thought of as saying that (a localized version of) such functions are the only obstruction. In particular, the following definition of pseudorandomness formalizes that, within each prefix, the correlation of $\cF$ with such a graph lift should be no more than expected for a random hypergraph of the appropriate density. For indices $i<j$ and a family $\cT\subseteq\binom{[i-1]}{k-2}$, define the `link intersection graph' of $\cF$ at prefix $v_{<i}$ with respect to $\cT$ as
\begin{equation*}
G^{\cT}_{i,j}(v_{<i}) \coloneqq \{(v_i,v_j) \in V_i \times V_j: \forall T \in \cT,  (v_T,v_i,v_{j}) \in \cF \}
\end{equation*}
We note that the name `link intersection graph' comes from the fact that if we view (the downward closure of) $\cF$ as a simplicial complex, $G_{i,j}^{\cT}$ is exactly the intersection of the links of each $v_T$, $T\in\cT$, projected to color set $\{i,j\}$.

We call $\cF$ pseudorandom if $G^{\cT}_{i,j}(v_{<i})$ has no density bump above the expected density of a random hypergraph. That is for all $A_i \subset V_i$ and $A_j \subset V_j$ of measure at least $\varepsilon$, families $\cT\subseteq\binom{[i-1]}{k-2}$, and prefixes $v_{<i}=(v_1,\ldots,v_{i-1})$ we have
\begin{equation*}
\frac{\Pr\left[G^\cT_{i,j}(v_{<i})\cap(A_i\times A_j)\right]}
{\Pr[A_i\times A_j]}
\leq\prod_{T\in\cT}
(\mu(\cF_{T\cup\{i,j\}})+\delta).
\end{equation*}
Note that failure of this condition need not imply that \(\cF\) is \textit{globally} correlated with the lift of a single graph, but rather that this occurs within some prefix \(v_{<i}\). We will see this finer-grained type of obstruction really does arise, albeit under fewer intersections than we require.

\paragraph{General Parent Complexes.}

When working over a parent complex $X$ that is not simply the product $V_1 \times \cdots \times V_d$, we must describe the above notions a bit more carefully. In particular, the measure of each graph $G^{\cT}_{i,j}(v_{<i})$ should be measured not with respect to $V_i \times V_j$, but \textit{with respect to the link of $v_{<i}$ in the parent complex}, i.e., with respect to the set of pairs $(v_i,v_j)$ which actually occur together with the prefix $v_{<i}$ in $X$.

For instance, in the graph case, our notion of pseudorandomness becomes the promise that for every valid prefix $v_{<i}$, and sets $A_i \subset X_{v_{<i}}[i]$, $A_j \subset X_{v_{<i}}[j]$ of measure at least $\varepsilon$
\[
\frac{\Pr\left[G_{i,j}\cap(A_i\times A_j)~\Big |~ v_{<i}\right]}
{\Pr[A_i\times A_j~|~v_{<i}]}
\leq \mu(G_{i,j})+\delta,
\]
i.e., there is no significant density bump within the link of any prefix $v_{<i}$. Note that when $X=V_1 \times \cdots \times V_d$, this reduces to the same definition as before, since conditioning on the prefix $v_{<i}$ has no effect.

Similarly, in the hypergraph case, we define the link intersection graphs now within $X_{v_{<i}}$ as
\begin{equation}\label{def:link-intersection-intro}
G^{\cT}_{i,j}(v_{<i}) \coloneqq \{(v_i,v_j) \in X_{v_{<i}}[i,j]: \forall T \in \cT,  (v_T,v_i,v_{j}) \in \cF \},
\end{equation}
and call a sub-hypergraph pseudorandom if no $G^{\cT}_{i,j}(v_{<i})$ has a density bump above the expected density of a random hypergraph with respect to the appropriate measure in the link of $v_{<i}$.
\begin{definition}[Pseudorandom Hypergraphs]\label{def:container-pseudorandom-intro}
Let $X$ be a $d$-partite complex and $\eps,\delta\in(0,1)$.  We say
$\cF\subseteq X(k)$ is $(\eps,\delta)$-pseudorandom relative to $X$ if
the following holds. For every $i \in [d-1]$, valid prefix $v_{<i}=(v_1,\ldots,v_{i-1})$, index $j>i$, family $\cT\subseteq\binom{[i-1]}{k-2}$, and sets
$A_i\subseteq X_{v_{<i}}[i]$, $A_j\subseteq X_{v_{<i}}[j]$ with
\[
\Pr[A_i~|~v_{<i}],\Pr[A_j~|~v_{<i}]\geq\eps.
\]
Whenever $\Pr[A_i\times A_j~|~v_{<i}]>0$, we require
\begin{equation}\label{eq:conditional-link-pr}
\frac{\Pr\left[G^\cT_{i,j}(v_{<i})\cap(A_i\times A_j)~\Big |~ v_{<i}\right]}
{\Pr[A_i\times A_j~|~v_{<i}]}
\leq\prod_{T\in\cT}
(\mu(\cF_{T\cup\{i,j\}})+\delta).
\end{equation}
\end{definition}

\paragraph{Examples of Pseudorandom Hypergraphs.}

Before moving to the main results, it is instructive to see a few examples of pseudorandom hypergraphs. First, we argue that a \textit{random} choice of $\cF$ is pseudorandom with very high probability, so such hypergraphs are abundant.
\begin{example}
    Let $d\geq k\geq 2$ be fixed integers, and let $\eps, p\in(0, 1)$ be fixed real numbers. Let our parent complex be $X(d)=V_1\times\cdots\times V_d$, with $|V_1|=\cdots=|V_d|=n$, where $n$ grows to infinity. Now let $\cF$ be a random $k$-hypergraph, i.e. every $k$-tuple in $X(k)$ is independently included in $\cF$ with probability $p$. Then $\cF$ is $(\eps, O(1/\sqrt{n}))$-pseudorandom with probability $\geq 1 - \exp(-\Omega(n))$.

    Indeed, for any (valid) prefix $v_{<i}$ and family $\cT$, the probability that a tuple $(v_i,v_j)$ belongs to the link intersection graph $G^{\cT}_{i,j}(v_{<i})$ is $p^{|\cT|}$. Consequently, on a test sub-rectangle $A_i\times A_j\seq V_i\times V_j$ with
$|A_i|,|A_j|\geq\eps n$, the probability that the density exceeds $p^{|\cT|}(1+\delta)$ is $\leq\exp(-\Omega(p^{|\cT|}\delta^2\eps^2n^2))\leq\exp(-\Omega(\delta^2n^2))$ by a Chernoff bound. Now there are $\leq dn^{d} \leq n^{O(1)}$ choices for prefixes $v_{<i}$, $\leq d2^{d^{k-2}}\leq O(1)$ choices for the family $\cT$, and $\leq 4^n$ choices for the sub-rectangle $A_i\times A_j$. Consequently, by a union bound, with probability $\geq 1 - 4^n\cdot n^{O(1)}\cdot\exp(-\Omega(\delta^2n^2))$, we have
    \[\frac{\Pr\left[G^\cT_{i,j}(v_{<i})\cap(A_i\times A_j)~\Big |~ v_{<i}\right]}{\Pr[A_i\times A_j~|~v_{<i}]}\leq p^{|\cT|}\cdot(1+\delta).\]

Similarly, a Chernoff + union bound argument gives that with probability $\geq1-\binom{d}{k}\exp(-\Omega(\delta^2n^k))$, we have $\mu(\cF_I)\geq p-(1-p)\delta$ for every $I\in\binom{[d]}{k}$. On this event, for any non-empty family $\cT$,
\[
\prod_{T\in\cT}\bigl(\mu(\cF_{T\cup\{i,j\}})+\delta\bigr)\geq \bigl(p(1+\delta)\bigr)^{|\cT|}\geq p^{|\cT|}(1+\delta).
\]
Thus choosing $\delta:= C/\sqrt{n}$ for a sufficiently large constant $C$ yields that $\cF$ is $(\eps,\delta)$-pseudorandom with probability $\geq1-\exp(-\Omega(n))$, as desired.
\end{example}

As is a common theme in pseudorandomness, one often desires explicit examples of pseudorandom objects. We thus also provide a simple explicit construction of pseudorandom hypergraphs below, inspired by a similar construction (in a different context) by~\cite{KelleyL25}.
\begin{example}
   Fix any integer $k\geq 3$, take the parent complex $X(d)=V_1 \times \cdots \times V_{k+1}$ to be the complete $d=(k+1)$-partite complex where we identify each part $V_i$ with a copy of $\F_q^2$, where $q > 2$ is a prime power. Consider the $k$-dimensional sub-hypergraph $\cF$ defined as follows: for each $I \in {[k+1] \choose k}$, the tuple $v_I$ is in $\cF_I$ if and only if there exists $\alpha\in\F_q$ such that $\langle v_i,v_j\rangle=\alpha$ for all distinct $i,j\in I$, where $\langle\cdot, \cdot\rangle$ is the usual inner product on $\F_q^2$. Then $\cF$ is $(\eta,\eta)$-pseudorandom w.r.t. $X$ for $\eta:=(2/q)^{1/k}$.

   To see intuitively why $\cF$ is pseudorandom (see~\cref{thm:pseudorandomness-example}
for a formal argument), fix a valid prefix $v_{<i}$ and a nonempty family $\cT$.
Fix any $t\in T\in\cT$, and note that any tuple $(v_i,v_j)$ in the link intersection graph
$G^\cT_{i,j}(v_{<i})$ satisfies
$\langle v_i,v_j\rangle=\langle v_i,v_t\rangle$.
Thus, for each fixed $v_i\ne 0$, all possible $v_j$ lie on the affine line
$v_t+v_i^\perp$, which contains only $q$ points. Consequently, on any test
rectangle $A_i\times A_j$, the edge density is at most
\[
    \frac{q}{|A_j|}+\frac{1}{|A_i|},
\]
where the second term accounts for the exceptional choice $v_i=0$.
Since $|A_i|,|A_j|\geq\eta q^2$, this density is at most
$2/(\eta q)=\eta^{k-1}$. As at most $k-1$ links occur in the
intersection, this gives~\cref{eq:conditional-link-pr}, and thus pseudorandomness.
\end{example}

\subsubsection{Counting and Concentration}

We are now ready to state the key combinatorial property pseudorandom sub-hypergraphs $\cF$ enjoy --- a \emph{counting lemma}:
\begin{theorem}[Hypergraph Counting (Informal \Cref{thm:container-counting})]\label{thm:container-counting-intro}
Let $X$ be a $d$-partite $\lambda$-product and $\cF \subseteq X(k)$ an $(\eps,\delta)$-pseudorandom hypergraph. For any pattern $\cH\subseteq\binom{[d]}k$:
\[
\Pr_{v\sim X(d)}[v\text{ is homomorphic to }\cH]\leq 2\prod_{I\in\cH}(\mu(\cF_I)+\delta)
\]
so long as
\begin{equation}\label{eq:container-counting-parameters-hdx}
\eps\leq\frac{1}{8d^2}\cdot\mu^{\Theta\left({d-1 \choose k-1}\right)},
\qquad
\lambda\leq\frac{1}{8d^3}\cdot\mu^{\Theta\left({d \choose k}\right)},
\end{equation}
for $\mu \coloneqq \min_{I\in\cH}\mu(\cF_I)$.
\end{theorem}
In other words, the probability all the prescribed $v_I$ lands in $\cF_I$ when drawing a single $(v_1,\ldots,v_d)$ is upper bounded by the probability this occurs if each $v_I$ were to be drawn independently. We remark that even the graph version ($k=2$) of this result on the complete partite complex $X=V_1 \times \cdots \times V_d$ is new. In particular, while the bound is closely related to the original theory of quasi-random graphs \cite{ChungGW89} and its extensions, to the best of our knowledge prior methods in the graph case would require $\varepsilon$ to be on the order of $\mu^{d^2}$. Later, we will show our improved bound of order $\mu^{d}$ is essentially tight.

In \cite{ImpagliazzoK10}, the authors show that a counting lemma of this form (or more accurately, a hitting-set bound) suffices to derive a corresponding Chernoff-type bound (see \Cref{fact:conc-hitting-set}). As such, we immediately derive the following desired concentration bound.

\begin{corollary}[Hypergraph Concentration (Informal \Cref{cor:concentration-pseudorandom-hypergraphs-container})]\label{cor:intro-concentration}
    Let $X$ be a $\lambda$-product and $\cF \subset X(k)$ a $(\eps, \delta)$-pseudorandom sub-hypergraph, then
    \[
    \Pr_{v=(v_1,\ldots,v_d)\sim X(d)}\left[\mathbb{E}_{t \subset v}[t \in \cF] - \mu(\cF) > \alpha\right] \leq 2\cdot\exp\left(-\frac{\alpha^2}{2}\binom{d}{k}\right)
    \]
    so long as $\eps\leq \mu^{\Theta\left({d-1 \choose k-1}\right)}, \delta \leq \alpha/2$, and $\lambda \leq \mu^{\Theta\left({d \choose k}\right)}$, where $\mu:= \min_{I\in\binom{[d]}{k}}\mu(\cF_I)$.
\end{corollary}
We note an analogous lower tail follows whenever $\bar{\cF}$ is pseudorandom.
\subsubsection{Necessity of Link-Intersection Pseudorandomness}

We now present more formal lower bounds regarding the necessity of our basic notion of pseudorandomness, both quantitatively in terms of the dependence on $\varepsilon,\delta$, and qualitatively with respect to the notion of link intersections themselves. We start with the former, where we show our dependence on $\varepsilon$ is tight up to a linear factor in $k$ in the exponent.

\begin{theorem}[Necessity of exponentially small $\varepsilon$ (\Cref{thm:hypergraph-star-obstruction})]\label{thm:hypergraph-star-obstruction-intro}
Fix $k\geq 3$, $d\geq 2k^2$, $\eps\in(0,1)$, and $\delta\in(0,1/2)$. Suppose that every $(\eps,\delta)$-pseudorandom $\cF\seq X(k)$ of the complete $d$-partite complex satisfies\footnote{The constant $2$ here is arbitrary: the same argument works with any constant $C>1$ in place of $2$, replacing $128k$ by $64kC$ in the conclusion below.}
\[
    \Pr_{v\sim X(d)}[v\text{ is homomorphic to }\cH]\leq 2\prod_{I\in\cH}(\mu(\cF_I)+\delta)
\]
for every pattern hypergraph $\cH\seq\binom{[d]}{k}$. Then
\[
    \eps\leq\frac{128k}{\delta}\,(2\delta)^{\binom{d-1}{k-1}/(2k)}.
\]
\end{theorem}

Beyond quantitative dependence, it is natural to ask if the notion of link intersections is actually necessary, or whether one could simply require every co-dimension two link has no density bump, more akin to the standard notion of local-spectral expansion. Our second lower bound shows that taking intersections of at least up to $k-1$ links is indeed necessary.

\begin{theorem}[Necessity of link-intersections
(Informal \Cref{thm:link-intersection-obstruction})]
Fix $k\geq 3$, $\varepsilon<1/2$, and sufficiently small
$\delta>0$ depending only on $k$. For every $d\geq k+1$ and infinitely many $N \in \mathbb{N}$, there exists a $k$-dimensional sub-hypergraph $\cF$ of $[N]^d$ of marginal density $1/2+o(1)$ such that the pseudorandomness condition holds for every intersection of at most $k-2$ codimension-two links of $\cF$, yet for $\cH={[d] \choose k}$
\[
\Pr_{v\sim [N]^d}[v\text{ is homomorphic to $\cH$}]
\geq
\frac12\,2^{-\binom{d-1}{k-1}}.
\]
\end{theorem}
Thus controlling individual links, or even
all intersections of at most $k-2$ links, is insufficient for either
the counting lemma or binomial-scale concentration. We emphasize this does leave a significant gap with our requirement, which may take an intersection of up to ${d-2 \choose k-2}$ links, far more than the lower bound shows is necessary. It remains an interesting question to give a finer-grained lower bound matching the required intersections of \Cref{def:container-pseudorandom-intro}.

\subsection{Proof Overview}
Below we overview the main ideas in the proof of our counting lemma. We split the section into four parts. For the first two parts, we will assume that the parent complex $X(d)=V_1 \times \cdots \times V_d$ is a product over uniform parts, i.e., the vertices $(v_1,\ldots,v_d)$ are drawn independently. Under this assumption, we will show how to derive a counting lemma first for the simpler graph case $(k=2)$, then for the general hypergraph case using link intersections. In the third part, we overview how to generalize the argument to $X$ a sufficiently strong $\lambda$-product. Finally, in the fourth part, we overview our arguments regarding the necessity of link-pseudorandomness.

\subsubsection{The Graph Case}\label{subsec:tech-overview-graph-prod}

\paragraph{Notation.}
We briefly give some basic notation used in the overview. For \(I\subseteq[d]\), write $V_I:=\bigtimes_{i\in I}V_i$. For \(t\in[d]\), write \(v_{<t}:=(v_1,\ldots,v_{t-1})\) for the prefix up to coordinate $t-1$, \(v_{\leq t}:=(v_1,\ldots,v_t)\) for the prefix up to $t$, and \(V_{<t}:=V_{[t-1]}\) for the space of prefixes. Given a \(2\)-dimensional sub-hypergraph \(\cF\) of $V_1 \times \cdots \times V_d$ and distinct \(i,j\in[d]\), define

$$
N_j(v_i):=\{x_j\in V_j:(v_i,x_j)\in\cF_{\{i,j\}}\}.
$$
to be the neighbors of $v_i$ of $\cF_{i,j}$ in color $j$, and for \(\cH\subseteq\binom{[d]}2\) further define

$$
N_j^\cH(v_{<t})
:=
\bigcap_{\substack{i<t\\\{i,j\}\in\cH}}N_j(v_i),
\qquad
N_j^\cH(v_{\leq t})
:=
\bigcap_{\substack{i\leq t\\\{i,j\}\in\cH}}N_j(v_i),
$$
to be the intersection of neighborhoods over color $j$ of a full prefix across pairs in $\cH$. Note $N_j^\cH(v_{<t})$ is exactly the set of $v_j \in V_j$ such that appending $v_j$ to the prefix still ensures all relevant pairs in $\cH$ are inside $\cF$. We drop the superscript $\cH$ when clear from context.

Finally, write
$$
n_{\cF}(\cH)
:=
\Pr_{v\sim V_{[d]}}
\left[v_I\in\cF_I\text{ for every }I\in\cH\right].
$$
for the probability that $v$ is homomorphic to $\cH$.

\paragraph{Overview.} Fix any $\cH \subset {[d] \choose 2}$. We want to estimate $n_{\cF}(\cH)$ by sampling coordinates $v_1, v_2, \ldots, v_d$ uniformly at random from $V_1, V_2, \ldots, V_d$. We will do this by sampling each $v_t$ sequentially, and ensuring at each step that the current prefix tuple $v_{\leq t}:= (v_1, \ldots, v_t)$ is a \textit{partial embedding} of $\cH$ into $\cF$, that is for all $\{i, j\}\in\cH$ with $i, j\leq t$, we have $\{v_i, v_j\}\in\cF$. In other words, the prefix tuple we have sampled so far is a homomorphic copy of $\cH$ \emph{among the indices that we have seen so far}.

In slightly more detail, let $\cE_t$ denote the event that $v_{\leq t}$ is a partial embedding. These events are nested, $\cE_d\subseteq\cE_{d-1}\subseteq\cdots\subseteq\cE_2$, and $\cE_d$ is the event we'd like to bound. By the chain rule, we can then bound $n_\cF(\cH)$ as the product of conditional probabilities each $v_{\leq t}$ is a partial embedding, given the prefix $v_{<t}$ is a partial embedding:
\begin{equation}\label{eq:chain-rule-overview}
n_\cF(\cH) = \prod_{t=2}^d \Pr\left[\cE_t~\middle|~\cE_{t-1}\right]
\end{equation}
Roughly speaking, our goal will be to show that for sufficiently pseudorandom $\cF$, each of these terms is bounded by
\begin{equation}\label{eq:chain-rule-one-part}
 \Pr\left[\cE_t~\middle|~\cE_{t-1}\right] \leq \prod_{\underset{i < t}{\{i,t\} \in \cH:}}\mu(\cF_{i,t}).
\end{equation}
If this is the case we are done, as each edge in $\cH$ is covered by exactly one term in the chain in \eqref{eq:chain-rule-overview} so
\[
n_{\cF}(\cH) \leq \prod\limits_{\{i,j\} \in \cH}\mu(\cF_{i,j}).
\]
Why do we expect this to hold? Fix a prefix $v_{<t}$ that is a partial embedding. Since each term $\Pr[\cE_t\mid\cE_{t-1}]$ in \eqref{eq:chain-rule-overview} is the average probability of $\cE_t$ over prefixes $v_{<t}$ which are themselves partial embeddings, it suffices to prove a corresponding \textit{pointwise} bound for each prefix.

For $v_{\leq t}$ to remain a partial embedding when we sample $v_t$, by definition we need $v_t$ to land in the intersection of the $\cF$-neighborhoods of the prefix with respect to edges in $\cH$, i.e.,
\[
v_t \in \bigcap_{\{i,t\} \in \cH}N_t(v_i) = N_t(v_{<t})
\]
Thus, for a fixed $v_{<t}$, the probability this occurs is exactly
\[
p_t(v_{<t}) \coloneqq \frac{| N_t(v_{<t})|}{|V_t|}
\]
If $\cF$ were a \textit{random} graph, i.e. for all $I = \{i, j\}\in\binom{[d]}{2}$ we include each edge in $\cF_I$ with probability $\mu_I\in[0.01, 0.99]$, each $N_t(v_i) \subset V_t$ is an independent random set where each $v_t$ is included with probability $\mu_{i,t}$, so the expected measure of their intersection, $p_t(v_{<t})$ is indeed this desired product of the measures.

Of course, $\cF$ is not truly a random graph in our case, it is only pseudorandom. To bound $n_\cF(\cH)$, we'd like to argue nevertheless that
$p_t(v_{< t})\lesssim\prod_{i\in[t - 1]:\{i, t\}\in\cH}\mu(\cF_{\{i, t\}})$. Unfortunately, such a statement can't be true for all prefixes $v_{< t}\in V_{< t}$. To see why, let $\cF$ be any $(\eps, \delta)$-pseudorandom sub-hypergraph, and suppose $\cH = \binom{[d]}{2}$ for simplicity. Now fix a special tuple $v^* = (v^*_i)_{i\in[d]}\in V_{[d]}$, and add all edges $(v^*_i, v_j)$ for all $i\neq j\in[d], v_j\in V_j$. When $n\to\infty$, adding these edges will only affect the pseudorandomness parameters of $\cF$ by an (additive) $o_n(1)$ factor, yet $p_t(v^*_{< t}) = 1$ for all $2\leq t\leq d$.

The key will be to argue that when $\cF$ is pseudorandom, \textit{most} prefixes $v_{<t}$ do satisfy such a bound. In particular, we will separate ``typical'' prefixes $v_{< t}$ from ``atypical'' prefixes where $p_t(v_{<t})$ is too large. Thus given prefix $v_{< t}$, when we sample $v_t\sim V_t$ we must both ensure that $v_t\in N_t(v_{<t})$, \emph{and} track whether appending $v_t$ to $v_{< t}$ makes $v_{\leq t}:= (v_{< t}, v_t)$ an atypical prefix.

When would appending $v_t$ to $v_{< t}$ make it atypical? We say that that happens when there exists $j > t$ for which $\{t, j\}\in\cH$, and
\begin{align}\label{eq:bad-vt}
    |N^\cH_j(v_{ \leq t})| > (\mu(\cF_{\{t, j\}}) + \delta)\cdot |N^\cH_j(v_{ < t})|,
\end{align}
where we recall that $N^\cH_j(v_{ \leq t})$ is exactly the set of vertices in $V_j$ which maintain the partial embeddability of $v_{\leq t}$ (similarly for $v_{ < t}$). The intuition behind this condition is that had $\cF$ been a random hypergraph, $|N^\cH_j(v_{ \leq t})|$ would have been $\approx \mu(\cF_{\{t, j\}})\cdot |N^\cH_j(v_{ < t})|$, and thus $v_t$ makes $v_{\leq t}$ atypical by contributing a more than usual amount of density.

At this point, we set up a win-win argument: Suppose appending $v_t$ to $v_{< t}$ keeps $v_{\leq t} = (v_{< t}, v_t)$ ``typical''. Then the probability of being a partial embedding is close to the fully random setting, and we may proceed iteratively as above. Otherwise, we may use the pseudorandomness condition to argue that the probability a random $v_t$ causes $v_{\leq t}$ to become atypical is so small that whatever ``decay'' we hoped to gain by appending $v_t$ to $v_{ < t}$ we instead get from the rarity of the event that $v_t$ makes $v_{\leq t}$ atypical (see \cref{claim:no-bad-index}). Indeed, the precise bound we require on the pseudorandomness parameter $\eps$ in \cref{thm:container-counting-intro} is exactly what is needed to balance this win-win argument, and \cref{thm:hypergraph-star-obstruction-intro} shows pseudorandomness of this scale, roughly $\mu^d$ to make up for the potential $d$ missed edges of $\cH$, is essentially necessary.

\subsubsection{The Hypergraph Case}

The hypergraph case, where $\cF$ is a $k$-dimensional sub-hypergraph for $k>2$, follows the same sequential ``win--win'' argument as the graph case, with one essential modification. In the graph setting, after exposing a prefix \(v_{<t}\), sampling \(v_t\) creates at most one new constraint on each future coordinate \(v_j\), namely \((v_t,v_j)\in\cF_{\{t,j\}}\). For a \(k\)-uniform hypergraph, sampling \(v_t\) may simultaneously create many constraints on \(v_j\), one for every

$$
\cT^\cH_{t,j}
:=
\left\{
T\in\binom{[t-1]}{k-2}:
T\cup\{t,j\}\in\cH
\right\}.
$$

These are precisely the hyperedges of \(\cH\) whose two largest indices are \(t<j\). Once the prefix \(v_{<t}\) is set, these hyperedges in $\cH$ form a simultaneous constraint on \(V_t\times V_j\) corresponding exactly to the link-intersection graph defined in \Cref{def:link-intersection-intro}:

$$
G^{\cT^\cH_{t,j}}_{\{t,j\}}(v_{<t})
=
\left\{
(x_t,x_j)\in V_t\times V_j:
(v_T,x_t,x_j)\in\cF
\text{ for every }T\in\cT^\cH_{t,j}
\right\}.
$$
The hypergraph analog of the graph density
\(\mu(\cF_{\{t,j\}})+\delta\) at this point becomes

$$
\prod_{T\in\cT^\cH_{t,j}}
\bigl(\mu(\cF_{T\cup\{t,j\}})+\delta\bigr),
$$
which for $\delta=0$ is again the expected density of this joint constraint for a random $\cF$. Since our pseudorandomness hypothesis requires this link-intersection $G^{\cT^\cH_{t,j}}_{\{t,j\}}(v_{<t})$ has no density bump above this benchmark on any sufficiently large rectangle, we may therefore proceed with the same win-win argument as in the graph case. The details are left to \Cref{sec:pseudorandom-hypergraphs}.

\subsubsection{From Products to Local-Spectral HDX}

It remains to argue the above can be modified to the setting where $v=(v_1,\ldots,v_d)$ are not independent, but may be drawn from a potentially highly correlated parent hypergraph $X(d)$ that is a $\lambda$-product. The basic argument is almost exactly the same: the main difficulty in this setting is that sampling $t$-th component $v_t$ now affects the possible set of future samples $v_j$ (indeed, in a bounded-degree complex, the set of possible $v_j$ goes from roughly $N$ to constant size, so these correlations may be quite extreme). The key is to argue that upon sampling $v_t$, the probability that we substantially \textit{increase} the relative measure of the current neighborhood at $j$, $N_j(v_{<t})$, is small.

Formally, the condition we really need to ensure this is that the link graph $X_{v_{<t}}[t,j]$, corresponding to the possible edges $(v_t,v_j)$ given the prefix $v_{<t}$, is a \textit{sampler graph}, meaning that for \textit{any} event on the right-hand side $X_{v_{<t}}[j]$, the probability that a random choice of $v_t$ over-samples the event is small. In a $\lambda$-product, the link graphs $X_{v_{<t}}[t,j]$ are $\lambda$-expanders by assumption, which bounds the probability of $\alpha$-oversampling by roughly $\frac{\lambda^2}{\alpha^2}$. Thus at any fixed point in our sequential sampling process, the probability that sampling $v_t$ substantially increases the relative weight of the neighborhood $N_j(v_{<t})$ remains small. At this point, beyond carefully bookkeeping of this bad over-sampling event, the proof exactly mimics the independent case discussed above. We give the formal details in \Cref{sec:containers}.

\subsubsection{Quantitative and Qualitative Lower Bounds}

We now overview our lower bounds showing that the required scale of pseudorandomness in our main counting lemma is essentially tight, and that bounding the pseudorandomness of link-intersections is necessary (at least in some weakened form).

\paragraph{Quantitative Optimality}
For simplicity of notation throughout this exposition assume $\mu(\cF_I) = \mu$ for all $I\in\binom{[d]}{k}$, and $1 - \mu>\delta\geq\Omega(1)$. We'll argue that the bound on $\eps$ we need for \cref{thm:container-counting-intro,cor:intro-concentration} is nearly optimal, in particular, that achieving a counting/concentration of this form requires $\eps\lesssim \mu^{\Omega(d^{k - 1})}$.

For simplicity let's begin with the graph case $k = 2$. In fact, in this case, the main idea is already present in the proof overview in \cref{subsec:tech-overview-graph-prod}. More specifically, suppose $\cF$ is a $(\eps, \delta)$-pseudorandom $2$-dimensional sub-graph. Since pseudorandomness (\Cref{def:container-pseudorandom-intro}) only looks at ``rectangles'' $A_i\times A_j$ with the measure of $A_i, A_j$ being $\geq\eps$, we can ``plant'' a small deterministic structure inside \emph{any} pseudorandom hypergraph without affecting its pseudorandomness. To wit, pick sets $A_i\seq V_i$ with the measure of $A_i$ being $\asymp\eps\delta$ in $V_i$. Now add all edges between all $a_i\in A_i$ and all $v_j\in V_j$ for all $i\neq j$. Since the measure of $A_i$ is $\eps\delta$ to begin with, adding all edges between $A_i$ and all other vertices can only increase the density of any `rectangle' $B_i\times B_j$ by $\delta$, and thus up to some minor change in parameters, the hypergraph remains as pseudorandom as it was before.

On the other hand, these planted complete graphs lead to an appreciable increase in the probability $v$ is homomorphic to $\cH$: Indeed, consider the ``star'' pattern $\cH := \left\{\{1, j\}:j\neq 1\right\}$. Ordinarily, we would expect to pay a $\mu$ factor for all the $d - 1$ edges $I = \{1, j\}$ in $\cH$, which would mean $\Pr_{v\sim X(d)}(v\text{ is homomorphic to }\cH)\lesssim \mu^{d - 1}$. On the other hand, writing $v = (v_1, \ldots, v_d)$, note that if $v_1\in A_1$, then $\{v_1, v_j\}\in\cF$ for all $j\neq 1$ by virtue of our planting, and thus $\Pr_{v\sim X(d)}(v\text{ is homomorphic to }\cH)\geq \Pr(v_1\in A_1)\asymp \eps\delta$, i.e., we need $\eps\delta\lesssim \mu^{\Omega(d)}$ for the desired counting lemma to hold. A similar analysis shows these planted pseudorandom hypergraphs have unusually heavy tails, and thus serve as tight examples for \cref{cor:intro-concentration} too.

Let's now extend this planted argument to $k\geq 3$, where some additional care is required in how we plant our hyperedges/faces. Once again fix $A_i\seq V_i$ of measure $\asymp\eps\delta\mu^{d^{k - 2}}$ (we will explain shortly the reason behind this choice). Now we need to add hyperedges to $\cF$ coming from these planted sets $A_i$. In analogy to the graph case, one might first think we should simply add all $k$-faces that touch any $a_i\in A_i$. However, for any non-empty $\cT$ and $a = (a_1, \ldots, a_{k - 2})$, the link graph $G^\cT_{k - 1, k}(a_1, \ldots, a_{k - 2})$ (defined in \cref{def:link-intersection-intro}) then becomes the complete bipartite graph, violating pseudorandomness.

Instead, the correct generalization is to stipulate that a $k$-hyperedge is included in $\cF$ only if it contains $\geq k - 1$ planted vertices $a_i\in A_i$. In this case, the graph $G^\cT_{i,j}(a_{<i})$ does not automatically become density $1$ since it is codimension $2$ (i.e., fixes only $k-2$ vertices of the hyperedge), while we need at least $\geq k - 1$ to bump the density. As for the choice of $\eps\delta\mu^{d^{k - 2}}$, note that the expected density of $G^\cT_{i,j}(v_{<i})$ is roughly $\mu^{|\cT|}$. Since $|\cT|$ can be as large as $\binom{d - 2}{k - 2}$, we multiply the density of our planted sets by $\mu^{d^{k - 2}}\leq\mu^{\binom{d - 2}{k - 2}}$ on top of the usual $\eps\delta$. From this point we can proceed as in the $k = 2$ case.

\paragraph{Necessity of Link-Intersections}

Beyond quantitative tightness, qualitatively, one might reasonably wonder if it is really necessary to consider the \textit{intersection} of codimension $2$ links as we do in $G^\cT_{i,j}(v_{<i})$, where recall that $\cT$ specifies the links to be intersected. Might it not be possible to just consider $G^{\cT}_I(v_{I'})$ for singleton sets $\cT$? This would more closely match the original notion of local-spectral expansion, which just requires expansion of co-dimension two links.

We argue (see \cref{sec:link-intersection-lower-bound} for formal arguments) that it is in fact necessary to consider at least some intersections of links. Roughly speaking, our example subhypergraph illustrating this necessity will be (the complement of) a \textit{random $\mathbb{F}_2$-coboundary},\footnote{We will not need to go into the theory of topological high dimensional expansion here, but coboundaries as described below play a central role in the theory.} a subhypergraph $\cF$ that `comes from' level $k-1$ of the complex $X$, and therefore the complete pattern appears with roughly $2^{-{d-1 \choose k-1}}$ probability instead of $2^{-{d \choose k}}$, but for which intersections of up to $k-2$ links are fully random graphs of the appropriate density.

More formally, define the $k$-dimensional sub-hypergraph $\cF$ of $V_1 \times \cdots \times V_d$ by the following procedure: for every size $(k - 1)$-set of indices $J\subset[d]$, choose a random function $g_J: \bigtimes_{j\in J}V_j\to\F_2$. For every $k$-set $I$, we include $v_I$ in $\cF$ if and only if $\sum_{J\subset I}g_J(v_J) = 0$ in $\F_2$. Now note that with this definition, membership $(v_i,v_j)\in G^\cT_{i,j}(v_{<i})$ can be expressed as a system of $\F_2$-linear equations in the $g_J$. We show that when $|\cT| < k - 1$, this system is full rank, and that this implies the intersection is simply a random graph of the appropriate density $2^{-|\cT|}$. On the other hand, for some $|\cT| = k - 1$, the system loses rank introducing dependencies, which can be translated into a density increment and, similarly, an overall failure of concentration. Since this increment is invisible on the scale of $|\cT| < k - 1$, any successful notion of pseudorandomness must look at intersections of size at least $|\cT|\geq k - 1\geq 2$ links as claimed.

\subsection{Discussion and Related Work}\label{sec:related}

\subsubsection{Toward Uniform Hardness Amplification up to Exponential Error}
In recent work, \cite{Dikstein2026HighRate} showed how certain local-spectral HDX lead to size-efficient uniform hardness amplification. Given a function $f: \{0,1\}^n \to \{0,1\}$ that cannot be computed on more than (say), $99\%$ of its inputs by a size $S$ circuit, Goldreich, Nisan, and Wigderson \cite{goldreich2011yao} showed that the direct product $f^d(x_1,\ldots,x_d)=(f(x_1),\ldots,f(x_d))$ cannot be computed on more than an $\exp(-d)$ fraction of its inputs by any comparable size $S'$ circuit.

Writing $\{0,1\}^n=[N]$, the problem with this approach is that it blows up the domain from $[N]$ to $[N]^d$. A longstanding goal is to replace $[N]^d$ with a sparse collection of $d$-tuples that maintains this hardness. In the so-called `non-uniform' setting, this was achieved in \cite{impagliazzo1997p}, who gave a pseudorandom $X \subset [N]^d$ of polynomial size whose direct product encoding cannot be computed on more than an $\exp(-\Omega(n))$ fraction of the inputs.

In \cite{impagliazzo2008uniform}, using a sparse collection $X \subset [N]^d$ based on subspaces, the authors generalized this result to the `uniform' hardness amplification setting for complexity classes beyond circuits such as semi-uniform $\mathsf{BPTIME}$, but their construction hits an inherent wall at error $\exp(-\sqrt{n})$. While it is natural to hope one could do better than subspaces by using a $\lambda$-product, a direct approach hits the same barrier since the best possible amplification is $\exp(-d)$, while HDX typically have $\lambda^{-\Theta(d^2)}$ faces. This may be circumvented by encoding on neighborhoods of the HDX instead of faces \cite{Dikstein2026HighRate}, but this leads to a poor relation between $d$ and $\varepsilon$ which is critical in applications (indeed this is actually the same barrier hit in \cite{impagliazzo2008uniform}'s subspace-based construction), which again forces error at best $\exp(-\sqrt{n})$ after alphabet reduction.

One of the main motivations behind our work is the hope that by starting from a family of pseudorandom functions on higher faces, this gap (and similar gaps in the study of PCPs) may be closed. While our requirements on the expansion $\lambda$ in \Cref{cor:intro-concentration} are too strong to admit such a relation, we conjecture for special families of HDX the following stronger variant may hold.

\begin{conjecture}[Pseudorandom Concentration on `Weak' HDX]\label{conj-intro}
There exists an infinite family of bounded-degree $\lambda$-products $X$ of degree at most $\lambda^{-\Theta(d^2)}$ and $k \leq d$ such that \Cref{thm:container-counting-intro} holds for $\lambda = \exp(-O(d^{k-2}))$ when each $\mu(\cF_I)=\Theta(1)$ is constant.
\end{conjecture}

We remark \Cref{conj-intro} is almost certainly false for arbitrary HDXs, but seems plausible for strong notions such as the Ramanujan complexes \cite{LSV05} which have additional special properties such as stronger base graph expansion scaling like $\lambda^{\Theta(d)}$ (or even $\lambda^{\Theta(d^2)}$ in separated components) and strong conditional independence between parts.

Should \Cref{conj-intro} hold, we would achieve a \textit{polynomial} relation between the size of $X$ and its underlying concentration. While there are certainly other highly non-trivial steps required for hardness amplification (for instance, one must also embed the starting weakly hard function into a pseudorandom family within $X$, somewhat analogous to the embedding step in the recent breakthrough HDX-based PCPs \cite{BMVY25stoc}, and give a local decoding algorithm along the lines of that in \cite{Dikstein2026HighRate}), this at least gives hope of achieving uniform hardness amplification up to exponential error. To the best of our knowledge, there is no other known plausible route to such a result.

\subsubsection{Further Related Work}

\paragraph{High Dimensional Expanders and Global Functions} Local-spectral high dimensional expanders, introduced in \cite{kaufman2016isoperimetric,Opp18}, have seen extensive study in the past decade with major applications in approximate sampling \cite{ALGV19,ALG20,AJKPV22}, complexity theory \cite{dinur2020explicit,HL22,BMVY25stoc,Dikstein2026HighRate}, and fault-tolerant computing \cite{BM25}. Concentration on HDX in the sense we study was first considered implicitly under the name of double sampling in \cite{DK17,dinur2021list} following from spectral bounds, and explicitly in \cite{dikstein2024chernoff} who proved basic Chernoff-style bounds for HDX.

Our work is heavily inspired by the recent theory of global hypercontractivity for product spaces \cite{bourgain1992influence,talagrand1994russo,friedgut1996every,friedgut1999sharp,zhao2021generalizations,keevash2021global,keevash2023sharp} and spectral HDX \cite{DDFH18,BHKL22,GHKLZ22,gur2022hypercontractivity,bafna2022hypercontractivity,hopkins2025hypercontractivity}. In this literature, a function is typically called \textit{global} if its expectation in every link is close to the global expectation. It is relatively simple to see that this simpler link-based notion of globality is not appropriate for our setting. For instance, for the graph case over vertex set $[N]$, the disjoint union of two cliques, one on $[N/2]$, the other on $[N/2+1,N]$ are perfectly vertex-balanced, yet the probability of sampling a $d$-clique is clearly order $\exp(-d)$, not $\exp(-d^2)$.

\paragraph{Hypergraph Counting Lemmas}

Starting with the work of Thomason and Chung, Graham, and Wilson \cite{Thomason87,ChungGW89}, there is an extensive literature on graph and hypergraph counting lemmas and their connection to pseudorandomness and regularity \cite{FriedmanW95,ChungG02,KohayakawaRS02,KohayakawaR03,KohayakawaRS04,RodlS04,RodlNSSK05,NagleRS06,Tao06,Gowers07,ConlonFZ14,ConlonHPS12,LenzM15,Towsner17,Aigner-HorevCHPS18,FranklR02,ConlonFZ15,KohayakawaMST17,AllenBSS20,FilmusHHK24,KelleyLM24,KelleyL25,Conlon26}.

Most of these works take a more global approach to defining pseudorandomness, often either in controlling certain hypergraph counts such as via the box \cite{Gowers07} or more recent grid norm methods \cite{KelleyLM24}, or via controlling correlation with lower dimensional cylinders (\cite{KohayakawaRS02} and successors), and don't typically work with general complexes $X$ in the sense we handle. The most closely related notion of hypergraph pseudorandomness in the literature to our work is \cite{DementievaHNR02}, who prove a hypergraph regularity lemma via two-wise intersections of links for the $k=3$ setting. Like many other works in this line, their notion requires a stronger two-sided condition, and does not handle the case of general containers or higher uniformity hypergraphs.

Quite recently, advances in hypergraph regularity and counting based on the breakthrough of \cite{KelleyM23} for 3-term APs have led to major progress in combinatorial matrix multiplication \cite{AbboudFKLM24} and number-on-forehead communication complexity \cite{KelleyLM24,KelleyL25}. Due to the fact that our local notion measures density relative to the expected intersection of a random $\cF$ rather than a more standard class of test functions, it is not immediately clear whether our methods could lead to improvements in this line. We leave this as an interesting direction for future work.

\paragraph{AI Disclosure} The main proof ideas and primary results of the paper (\cref{thm:prod-thm-graphs,thm:prod-thm-hypergraphs}) are due entirely to the authors, following which multiple interactions with ChatGPT-5.5, 5.6-Plus, 5.6-Sol, and Astra, and Claude Opus 5.5 and Fable 5.1 were used to polish and refine the arguments to the final form presented in this paper, as well as to proofread the manuscript. The authors take full responsibility for the correctness of everything written in the paper.

\section{Notation and Preliminaries}\label{sec:prelims}

A pure $d$-dimensional simplicial complex on vertex set $V$ is the downward closure of a $d$-uniform hypergraph $X(d) \subseteq {V \choose d}$. Formally,
\begin{definition}[Simplicial Complex]
    Let $V$ be a ``ground set''. A set family $X\seq 2^V$ is called a (pure) $d$-dimensional simplicial complex on $V$ if:
    \begin{enumerate}[(1)]
        \item \parhead{Downward Closure} If $A\in X$, then $B\in X$ for any $B\seq A$.
        \item \parhead{All maximal faces have size $d$} For any $B\in X$, there exists $A\in X$ such that $B\seq A$ and $|A| = d$.
    \end{enumerate}
    For $i\leq d$, we write $X(i)$ for the faces of $X$ of size $i$. We say $X$ is $d$-partite if there exists a partition $V = V_1\sqcup\cdots\sqcup V_d$ such that for any $A\in X$, $\max_{i\in[d]}|A\cap V_i|\leq 1$, i.e. any face $A$ contains at most one vertex from any of the parts $V_1, \ldots, V_d$. For any subset $S \subseteq [d]$ of the coordinates, we write $X[S]$ for the projection onto $S$, that is the $|S|$-partite complex whose top level faces are given by drawing $s=(v_1,\ldots,v_d) \in X(d)$ and outputting the sub-tuple $v_S$, the proection of $v$ onto coordinates in $S$.
\end{definition}
\begin{remark}
    A few remarks are in order:
    \begin{enumerate}[(1)]
    \item In the topology literature on simplicial complexes, the dimension of a pure simplicial complex is defined to be one less than the size of the top faces. We adopt the current convention as it simplifies presentation.
    \item Throughout this paper we'll deal only with pure simplicial complexes, and thus we drop the modifier ``pure simplicial'' henceforth.
    \end{enumerate}
\end{remark}

Let $X$ be a $d$-dimensional $d$-partite complex on the parts $V_1, \ldots, V_d$. We will call $\cF\seq X(k)$, a subset of the $k$-faces of $X$, a \textit{$k$-dimensional sub-hypergraph} of $X$. For any $I\seq[d]$, write $V_I:= \bigtimes_{i\in I}V_i$.\footnote{When $I = \emptyset$, $V_I = \{()\}$ is a singleton set containing the empty tuple} For any $I\in\binom{[d]}{k}$, write $\cF_I:= \cF\cap X[I]$ for the hyperedges of $\cF$ of color $I$, and
\[
\mu(\cF_I):= \Pr_{t\sim X[I]}(t\in\cF_I)
\]
for the corresponding density. When $X$ is the complete $d$-partite complex $X(d) = V_1\times\cdots\times V_d$, as will be the case in \cref{sec:pseudorandom-graphs,sec:pseudorandom-hypergraphs}, this is simply $\mu(\cF_I) = |\cF_I|/|V_I|$. Finally, write
\[
\mu(\cF) = \frac{1}{{d \choose k}}\sum\limits_{I} \mu(\cF_I)
\]
to denote the global density of $\cF$. 
\begin{definition}[Neighborhoods]\label{def:neighborhoods}
Let $\cF\seq X(k)$ be a $k$-dimensional sub-hypergraph of a $d$-partite complex $X$ on parts $V_1, \ldots, V_d$. Let $I, I'\seq[d]$ be disjoint subsets of $[d]$ with $I$ non-empty and $|I| + |I'| = k$. Let $v_{I'}\in V_{I'}$ be a tuple. Define the neighborhood
\[N_I(v_{I'}):= \left\{x\in V_I: (x, v_{I'})\in \cF\right\},\]
i.e. the set of ways to complete $v_{I'}$ to a hyperedge of $\cF$. Note that when $I' = \emptyset$, i.e. $v_{I'}$ is the empty tuple, we simply have $N_I(v_{I'}) = \cF_I$.
\end{definition}

We now define the notion of homomorphisms and probabilities. Informally, given some pattern hypergraph $\cH\seq\binom{[d]}{k}$, every $I = \{i_1, \ldots, i_k\}\in\cH$ specifies a collection of indices that we would like some $v\in V_{[d]}$ to `hit', i.e. we would want $(v_i)_{i\in I}$ to be a hyperedge of $\cF$. When some $v\in V_{[d]}$ `hits' all $I\in\cH$, we say $v$ is \emph{homomorphic} to, or is a \emph{homomorphic copy} of, $\cH$. Then $n_\cF(\cH)$ is the probability that a randomly chosen $v\sim V_{[d]}$ is homomorphic to $\cH$.

\begin{definition}
    Let $\cF\seq X(k)$ be a $k$-dimensional sub-hypergraph of the complete $d$-partite complex $X(d) = V_1\times\cdots\times V_d$, and let $\cH\seq\binom{[d]}{k}$ be some fixed pattern hypergraph. For any $v:= (v_1, \ldots, v_d)\in V_{[d]}$, we say $v$ is \emph{homomorphic} to $\cH$ if $v_I:= (v_i)_{i\in I}\in\cF\text{ for all }I\in\cH$. The probability a random tuple is homomorphic to $\cH$ is
    \begin{align*}
        n_{\cF}(\cH) &:= \frac{1}{|V_{[d]}|}\cdot\#\left\{(v_1, \ldots, v_d)\in V_{[d]}:v_I\in\cF\text{ for all }I\in\cH\right\}\\
        &= \Pr_{v = (v_1, \ldots, v_d)\sim V_{[d]}}\left(v\text{ is homomorphic to }\cH\right)\mper
    \end{align*}
\end{definition}

We also define the notion of $\cH$-homomorphic neighborhoods. Informally, let $I, I'\seq[d]$ be two disjoint sets, and let $v_{I'}\in V_{I'}$ be a tuple sitting on $I'$. Then $N^\cH_I(v_{I'})$ is a subset of $V_I$, consisting of all tuples $v_I\in V_I$ such that $v_{I\cup I'} = (v_I, v_{I'})$ hits all pattern hyperedges $J\in\cH$ with $I\seq J\seq I\cup I'$. In particular, when $I = \{j\}$ is a singleton and $v_{I'}$ is already homomorphic to $\cH\cap\binom{I'}{k}$, $N^\cH_j(v_{I'})$ is exactly the set of $v_j\in V_j$ for which $v_{I'\cup\{j\}}$ is homomorphic to $\cH\cap\binom{I'\cup\{j\}}{k}$.

\begin{definition}[$\cH$-homomorphic neighborhoods]\label{def:homomorphic-neighborhoods}
    Let $\cF\seq X(k)$ be a $k$-dimensional sub-hypergraph of a $d$-partite complex $X$ on the parts $V_1, \ldots, V_d$. Let $I, I'\seq[d]$ be disjoint subsets of $[d]$, with $0 < |I|\leq k$. Let $\cH\seq\binom{[d]}{k}$ be a pattern hypergraph, and let $v_{I'}\in V_{I'}$ be a tuple. Define the neighborhood
    \[N^\cH_I(v_{I'}):= \bigcap_{T\in\binom{I'}{k - |I|}: T\cup I\in\cH}N_I(v_T).\]
    If the above intersection is over an empty set, define $N^\cH_I(v_{I'}):= V_I$.
\end{definition}

We also fix some notational conventions to make for easier reading.
\begin{enumerate}[(1)]
    \item In any of our notation, when a set $I\seq[d]$ appears as a subscript/argument, and $I = \{i\}$ is a singleton set, we write $I$ simply as the element $i$ contained in it. For instance, we write $v_{\{i\}}$ as $v_i$, $N_{\{i\}}(v_{I'})$ as $N_{i}(v_{I'})$, and so on.
    \item For any $t\geq 1$, $v_{\leq t}$ refers to the tuple $(v_1, \ldots, v_t)\in V_{[t]}$. Similarly, $v_{< t}$ refers to $(v_1, \ldots, v_{t - 1})$.
\end{enumerate}

Throughout the paper we adopt the convention that the empty sum evaluates to $0$, and the empty product evaluates to $1$.

We summarize the notation introduced in this section in a table for the reader's convenience:
\begin{center}
\begin{tabularx}{0.93\textwidth}{
    >{\raggedright\arraybackslash}p{0.20\textwidth}
    X
}
\toprule
Symbol & Meaning \\
\midrule
$V_I$, $v_I$
& product of coordinate parts and restriction of a tuple \\

$\mu(\cF_I)$
& density of the hyperedges of $\cF$ of color $I$ \\

$N_I(v_{I'})$
& completions of $v_{I'}$ to a hyperedge of $\cF$ in coordinates $I$ \\

$N_I^{\cH}(v_{I'})$
& choices completing all hyperedges $J$ with $I\seq J\seq I\cup I'$ \\

\bottomrule
\end{tabularx}
\end{center}

\subsection{Concentration from Hitting Set Estimates}
Let $\Omega$ be a set of size $N > 0$, and let $\{X_\omega\}_{\omega\in\Omega}$ be a collection of $\{0, 1\}$-valued random variables (not necessarily independent). For any $\Omega'\seq\Omega$ let $\cE_{\Omega'}$ denote the event $\bigcap_{\omega\in\Omega'}\{X_\omega = 1\}$. Write
\[X:= \E_{\omega\sim\Omega}X_\omega = \frac{1}{N}\sum_{\omega\in\Omega}X_\omega.\]
Also recall the notion of \emph{binary relative entropy} $D(\nu\|\mu)$, defined as $D(\nu\|\mu):= \nu\ln(\nu/\mu) + (1 - \nu)\ln((1 - \nu)/(1 - \mu))$ for any $\nu, \mu\in[0, 1]$, with $0\ln(0)$ being defined as $0$. By Pinsker's inequality we know that $D(\nu\|\mu)\geq 2(\nu - \mu)^2$ for $\mu,\nu\in[0, 1]$.

\begin{fact}[Concentration from Hitting Set Estimates, Theorem~3.1 in \cite{ImpagliazzoK10}]\label{fact:conc-hitting-set}
    Suppose there exist real numbers $\eta \geq 0$ and $\{p_\omega\}_{\omega\in\Omega}$ such that for any $\Omega'\seq\Omega$ we have
    \[\Pr(\cE_{\Omega'})\leq e^\eta\cdot\prod_{\omega\in\Omega'}p_\omega.\]
    Write $\mu:= \frac{1}{N}\cdot\sum_{\omega\in\Omega}p_\omega$. Then for any $1\geq\nu\geq\mu$ we have
    \[\Pr(X\geq\nu)\leq e^\eta\cdot \exp\left(-D(\nu\|\mu)N\right)\leq e^\eta\cdot \exp\left(-2(\nu - \mu)^2\cdot N\right).\]
\end{fact}

\cite[Theorem~3.1]{ImpagliazzoK10} is stated assuming $\eta = 0$, but tracking the extra multiplicative factor of $e^\eta$ through their proof yields the result above.

\subsection{High Dimensional Expanders}

Given a pure simplicial complex $X$, the \textit{link} of a face $\tau \in X$ is the sub-complex $X_\tau=\{s \setminus \tau:\tau \subset s \in X\}$. The base graph of $X$ is the distribution over edges induced by drawing a random face $s \in X(d)$, then sub-sampling a uniformly random edge from $s$. $X$ is called a $\lambda$-\textit{local-spectral expander} \cite{kaufman2016isoperimetric,Opp18} if the base graph of every link is a $\lambda$-spectral expander.

In this work, we focus on the case of partite simplicial complexes. In this setting there is a natural variant of local-spectral expanders called $\lambda$-products more convenient in our analysis, which enforce expansion of every bi-partite component of these base graphs.
\begin{definition}[$\lambda$-Product {\cite{gur2022hypercontractivity}}]
    A $d$-dimensional, $d$-partite complex $X$ is a $\lambda$-product if for every $\{i,j\} \in \binom{[d]}{2}$, every $S\seq[d] \setminus \{i,j\}$, and every $s \in X[S]$, the (weighted) graph $X_{s}[i,j]$ is a $\lambda$-spectral expander.
\end{definition}

It is a well known fact that, up to minor quantitative factors, $\lambda$-products and (partite) $\lambda$-local-spectral expanders are equivalent (see, e.g., \cite{DD19,hopkins2025hypercontractivity}).

\section{Warmup: Concentration on Pseudorandom Graphs}\label{sec:pseudorandom-graphs}
Note that a $d$-partite graph on parts $V_1, \ldots, V_d$ is exactly a $2$-dimensional sub-hypergraph $\cF\seq X(2)$ of the complete $d$-partite complex. Inspired by the classical quasi-random graph literature, we call a graph $G$ $(\varepsilon,\delta)$-\textit{pseudorandom} if no restriction to measure $\varepsilon$ sets increases the measure of $G$ by more than $\delta$:

\begin{definition}[Pseudorandom Graphs]\label{def:pseudorandom-graph}
    Let $\cF\seq X(2)$ be a $2$-dimensional sub-hypergraph (i.e. a $d$-partite graph) of the complete $d$-partite complex $X(d) = V_1\times\cdots\times V_d$. Let $\eps, \delta\in(0, 1)$ be real numbers. We say $\cF$ is $(\eps, \delta)$-pseudorandom if for any $I = \{i_1, i_2\}\in\binom{[d]}{2}, A_1\seq V_{i_1}, A_2\seq V_{i_2}$ with $\min_{t\in\{1, 2\}}|A_t|/|V_{i_t}|\geq\eps$ we have
    \[\frac{\left|\cF_I\cap \left(A_1\times A_2\right)\right|}{|A_1|\cdot|A_2|}\leq\mu(\cF_I) + \delta.\]
\end{definition}
Throughout this section the ambient parent complex of $\cF$ is just the complete $d$-partite complex $X$, i.e. $X(d)=V_1\times V_2\times\cdots\times V_d$.

The main result \cref{thm:prod-thm-graphs} of this section is an essentially optimal counting lemma for pseudorandom graphs.

\begin{theorem}\label{thm:prod-thm-graphs}
    Let $\cF$ be a $d$-partite $(\eps, \delta)$-pseudorandom graph on the parts $V_1, \ldots, V_d$. Let $\cH\seq\binom{[d]}{2}$ be a pattern graph, and suppose for some $\eta\in(0, 1]$ we have
    \begin{align}\label{eq:eps-assumption}
        \eps\leq\frac{\eta}{d^2}\min_{j\in[d]}\prod_{\substack{I\in\cH\\ j\in I}}\min\{\mu(\cF_I) + \delta, 1\}.
    \end{align}
    Then
    \[n_\cF(\cH) = \Pr_{v\sim V_{[d]}}\left(v\text{ is homomorphic to }\cH\right)\leq e^{\eta}\cdot\prod_{I\in\cH}(\mu(\cF_I) + \delta).\]
\end{theorem}

Combining \cref{thm:prod-thm-graphs} with \cref{fact:conc-hitting-set} immediately yields the desired concentration statement. More precisely,

\begin{corollary}\label{cor:concentration-pseudorandom-graphs}
    Let $\cF$ be a $d$-partite $(\eps, \delta)$-pseudorandom graph on the parts $V_1, \ldots, V_d$. Assume for simplicity that $\max_{I\in\binom{[d]}{2}}\mu(\cF_I)\leq 1 - \delta$. Suppose for some $\eta\in(0, 1]$ we have
    \begin{align}
        \eps\leq\frac{\eta}{d^2}\min_{j\in[d]}\prod_{\substack{I\in\binom{[d]}{2}\\ j\in I}}(\mu(\cF_I) + \delta).
    \end{align}
    Write $\mu:= \E_{I\sim\binom{[d]}{2}}\mu(\cF_I)$.
    Then for any $\tau > 0$ we have
    \[\Pr_{v\sim V_{[d]}}\left(\frac{1}{\binom{d}{2}}\#\left\{I\in\binom{[d]}{2}: v_I\in\cF\right\}\geq \mu+\delta+\tau\right)\leq e^\eta\cdot\exp\left(-2\tau^2\binom{d}{2}\right).\]
\end{corollary}
\begin{remark}
    The condition $\max_{I\in\binom{[d]}{2}}\mu(\cF_I)\leq 1 - \delta$ can be removed by replacing $\mu(\cF_I)$ everywhere with $\min\{\mu(\cF_I) + \delta, 1\}-\delta$.
\end{remark}
\cref{cor:concentration-pseudorandom-graphs} follows by taking $\Omega = \binom{[d]}{2}$ and $X_I:= \1(v_I\in\cF)$ for every $I\in\binom{[d]}{2}$ in \cref{fact:conc-hitting-set}, where $v\sim V_{[d]}$ is uniformly sampled as usual. The hitting set estimate required by \cref{fact:conc-hitting-set} is then supplied by \cref{thm:prod-thm-graphs}.

\subsection{Proof of \cref{thm:prod-thm-graphs}}

\begin{proof}[Proof of \Cref{thm:prod-thm-graphs}]
    For any $t\geq 1$, recall that for $v_{\leq t}$ to be a partial embedding given $v_{<t}$, we need $v_t$ to land in the $\cH$-homomorphic neighborhood
    \[ N^\cH_t(v_{<t}) = \bigcap_{i < t: \{i, t\}\in\cH}N_t(v_i).\]
    This is exactly the set of choices for $v_t\sim V_t$ which would make $v_{\leq t} = (v_{< t}, v_t)$ a \emph{partial embedding} given that $v_{< t}$ is already a partial embedding.\footnote{Recall from \cref{subsec:tech-overview-graph-prod} that we say $v_{\leq t}$ is a partial embedding if $\{v_i, v_j\}\in\cF$ for all $\{i, j\}\in\cH$ satisfying $i, j\leq t$.}

    For every $t\geq 1$, define the set
    \begin{align*}
        \operatorname{Bad}_t(v_{\leq t}) &:= \left\{j\in[d]\setminus[t]: \{t, j\}\in\cH\text{, }\frac{|N^\cH_j(v_{ \leq t})|}{|N^\cH_j(v_{ < t})|} > \mu(\cF_{\{t, j\}}) + \delta\text{, and }\frac{|N^\cH_j(v_{ < t})|}{|V_j|} \geq \eps\right\}.
    \end{align*}
    Note that if $\operatorname{Bad}_t(v_{\leq t})$ is non-empty, then $v_t$ causes $v_{\leq t}$ to become \emph{atypical} (recall discussion from \cref{subsec:tech-overview-graph-prod}) by causing an unusual amount of density at some $j > t$. As discussed in \cref{subsec:tech-overview-graph-prod}, we will argue (see \cref{claim:no-bad-index}) that $\operatorname{Bad}_t(v_{\leq t})$ being non-empty is a rare event. When $\operatorname{Bad}_t(v_{\leq t})$ is empty, we get a decay in the size of the neighborhoods $N^\cH_j(v_{\leq t})$ for $j > t$ by definition, and that allows us to proceed with our iteration (see \cref{claim:embedding-bound}). An instructive situation to keep in mind in a first reading of this proof is $\operatorname{Bad}_t(v_{\leq t}) = \emptyset$ for all $t\geq 1$; In that case, \cref{claim:embedding-bound} establishes \cref{thm:prod-thm-graphs} immediately. The whole proof is then centered around accounting for the rare event that $\operatorname{Bad}_t(v_{\leq t})\neq\emptyset$ for some $t\in[d]$, in which case we use \cref{claim:no-bad-index} to argue that that is a rare enough event to not cause us worry. This is the ``win-win'' argument outlined in \cref{subsec:tech-overview-graph-prod}.

    Note that given $\cF, \cH$, the neighborhood $N^\cH_t(v_{<t})$ is completely determined by $v_{ < t}$, and $\operatorname{Bad}_t(v_{\leq t})$ by $v_{\leq t}$. We will need the following elementary claims, whose proofs we defer to the end of the section.
    \begin{claim}\label{claim:no-bad-index}
    For any $t\geq 1$ and $v_{< t}\in V_{< t}$, we have
    \[
    \Pr_{v_{t}\sim V_{t}}(\operatorname{Bad}_t(v_{< t}, v_t) \neq \emptyset)\leq\eps d.
    \]
    \end{claim}

    \begin{claim}\label{claim:embedding-bound}
    Fix any $t\geq 1$ and $v_{< t}\in V_{< t}$, and write
    \[I(v_{< t}):= \{i\in[t - 1]: \{i, t\}\in\cH\text{ and }\operatorname{Bad}_i(v_{\leq i}) = \emptyset\}.\]
    Then
    \begin{align*}
    \Pr_{v_t\sim V_t}(v_t\in N^\cH_t(v_{ < t})) = \frac{|N^\cH_t(v_{ < t})|}{|V_t|}&\leq\max\left\{\eps, \prod_{i\in I(v_{< t})}(\mu(\cF_{\{i, t\}}) + \delta)\right\}\\
    &\overset{(\ast)}{\leq}\prod_{i\in I(v_{< t})}(\mu(\cF_{\{i, t\}}) + \delta).
    \end{align*}
    Here $(\ast)$ follows from the assumption \eqref{eq:eps-assumption} on $\eps$.
    \end{claim}
    Note that $I(v_{< t})$ simply retains the indices $i$ for which $|N^\cH_j(v_{\leq i})|/|N^\cH_j(v_{< i})|$ decayed by the appropriate amount for all $j > i$. Because the relevant neighborhoods shrank enough, \cref{claim:embedding-bound} only takes a product over those indices.

    Now, note that for any tuple $v = (v_1, v_2, \ldots, v_{d})\in V_{[d]}$ we have
    \[\Pr_{v\sim V_{[d]}}\left(v\text{ is homomorphic to }\cH\right) = \Pr_{v\sim V_{[d]}}\left(\bigcap_{t = 1}^dv_t\in N^\cH_t(v_{ < t})\right).\]
    Writing $B(v):= \{t\in[d]: \operatorname{Bad}_t(v_{\leq t})\neq\emptyset\}$ we obtain
    \[\Pr_{v\sim V_{[d]}}\left(v\text{ is homomorphic to }\cH\right) = \sum_{B\seq[d]}\Pr_{v\sim V_{[d]}}\left(\{B(v) = B\}\cap\bigcap_{t = 1}^d\{v_t\in N^\cH_t(v_{ < t})\}\right).\]
    We now set up some notation: For $B\seq[d], t\in[d]$ define the events
    \[\cA^B_t:= (v_t\in N^\cH_t(v_{<t}))\cap\begin{cases}
      \operatorname{Bad}_t(v_{\leq t})\neq\emptyset  & \text{if } t\in B\\
      \operatorname{Bad}_t(v_{\leq t})=\emptyset  & \text{if } t\notin B
    \end{cases},\]
    \[\cG^B_t:= \bigcap_{i\in[t]}\cA^B_i.\]
    Note that $\cG^B_d$ is the event $\{B(v) = B\}\cap\bigcap_{t = 1}^d\{v_t\in N^\cH_t(v_{ < t})\}$. Let $\cG^B_0$ denote the trivial event which occurs with probability $1$. Finally, define
    \[\alpha^B_t:= \begin{cases}
      \eps d  & \text{if } t\in B\\
      \prod_{\substack{i\in[t - 1]\setminus B:\{i, t\}\in\cH}}(\mu(\cF_{\{i, t\}}) + \delta)  & \text{if } t\notin B
    \end{cases}.\]
    We claim that
    \begin{equation}
    \label{eq:gb-prob-bound}
    \Pr(\cA_t^B|\cG_{t-1}^B) \leq \alpha_t^B.
    \end{equation}
    Assuming \eqref{eq:gb-prob-bound} we're done: Indeed, for any $t\in[d]$ we have
    \[\Pr(\cG^B_t) = \Pr(\cA^B_t\cap \cG^B_{t - 1}) = \Pr(\cA_t^B|\cG_{t-1}^B)\cdot\Pr(\cG_{t-1}^B) \leq \alpha_t^B\cdot\Pr(\cG^B_{t-1}),\]
    and thus
    \[\Pr(\cG^B_d) \leq \prod_{t = 1}^d\alpha^B_t \overset{(\dagger)}{=} (\eps d)^{|B|}\cdot\prod_{t\notin B}\prod_{\substack{i\in[t - 1]\setminus B\\\{i, t\}\in\cH}}(\mu(\cF_{\{i, t\}}) + \delta) = (\eps d)^{|B|}\cdot\prod_{\substack{I\in\cH\\I\cap B = \emptyset}}(\mu(\cF_I) + \delta),\]
    and thus
    \[\Pr_{v\sim V_{[d]}}\left(v\text{ is homomorphic to }\cH\right) \leq \sum_{B\seq[d]}(\eps d)^{|B|}\cdot\prod_{\substack{I\in\cH\\I\cap B = \emptyset}}(\mu(\cF_I) + \delta)\]
    \[\overset{(\ast), \text{ \cref{eq:eps-assumption}}}{\leq}\sum_{B\seq[d]}\left(\frac{\eta}{d}\right)^{|B|}\cdot\prod_{j\in B}\prod_{\substack{I\in\cH\\j\in I}}\min\{\mu(\cF_I) + \delta, 1\}\cdot\prod_{\substack{I\in\cH\\I\cap B = \emptyset}}(\mu(\cF_I) + \delta)\]
    \[\leq\sum_{B\seq[d]}\left(\frac{\eta}{d}\right)^{|B|}\cdot\prod_{\substack{I\in\cH}}(\mu(\cF_I) + \delta) = \left(1 + \frac{\eta}{d}\right)^{d}\cdot\prod_{\substack{I\in\cH}}(\mu(\cF_I) + \delta)\leq e^\eta\cdot\prod_{\substack{I\in\cH}}(\mu(\cF_I) + \delta),\]
    as desired. Note that $(\ast)$ is the ``win-win'' part of our argument: $(\dagger)$ shows that for $t\notin B$, we get the terms $\mu_I + \delta$ for $I$ which does not intersect $B$. For indices $t\in B$, \cref{eq:eps-assumption} chooses $\eps$ such that every term of $\eps d$ yields $\mu_I + \delta$ for all those $I$ which had some intersection with $B$.

    Thus it remains to show \eqref{eq:gb-prob-bound}. Note that when $t\in B$, \eqref{eq:gb-prob-bound} holds by \cref{claim:no-bad-index}. Now suppose $t\notin B$. Since $\cG^B_{t - 1}$ happens, for all $i\in[t - 1]$ we have $\operatorname{Bad}_i(v_{\leq i}) = \emptyset\iff i\notin B$. Consequently $I(v_{< t}) = \{i\in[t - 1]\setminus B: \{i, t\}\in\cH\}$ and by \cref{claim:embedding-bound}
    \[
    \Pr(\cA^B_t\mid\cG^B_{t - 1})\leq\prod_{i\in I(v_{< t})}(\mu(\cF_{\{i, t\}}) + \delta) = \prod_{i\in[t - 1]\setminus B: \{i, t\}\in\cH}(\mu(\cF_{\{i, t\}}) + \delta) = \alpha^B_t
    \]
    as desired.
\end{proof}

\paragraph{Proof of Claims}
It remains to prove the two claims.
    \begin{proof}[Proof of \Cref{claim:no-bad-index}]
        Fix an arbitrary $v_{< t}\in V_{< t}$. Note that
        \[\Pr_{v_{t}\sim V_{t}}(\operatorname{Bad}_t(v_{< t}, v_t) \neq \emptyset)\leq\sum_{j\in[d]\setminus[t]}\Pr_{v_{t}\sim V_{t}}(j\in \operatorname{Bad}_t(v_{< t}, v_t)),\]
        and thus it suffices to show that $\Pr_{v_{t}\sim V_{t}}(j\in\operatorname{Bad}_t(v_{< t}, v_t))\leq\eps$ for all $j\in[d]\setminus[t]$. Note that if $j\in\operatorname{Bad}_t(v_{< t}, v_t)$ then $|N^\cH_j(v_{ < t})|\geq\eps|V_j|$, and $\{t, j\}\in\cH$. Consequently by the pseudorandomness of $\cF$ and an averaging argument we have that $|A_t|/|V_t| \leq \eps$, where
        \[A_t:= \left\{v_t\in V_t: \frac{\left|N_j(v_t)\cap N^\cH_j(v_{ < t})\right|}{|N^\cH_j(v_{ < t})|} > \mu(\cF_{\{t, j\}}) + \delta\right\}.\]
        However, since $\{t, j\}\in\cH$, we have that $N_j(v_t)\cap N^\cH_j(v_{ < t}) = N^\cH_j(v_{ \leq t})$, and thus we're done, since $\Pr_{v_{t}\sim V_{t}}(j\in\operatorname{Bad}_t(v_{< t}, v_t))\leq\Pr_{v_{t}\sim V_{t}}(v_t\in A_t) = |A_t|/|V_t|\leq\eps$.
    \end{proof}

    \begin{proof}[Proof of \Cref{claim:embedding-bound}]
        If $|N^\cH_t(v_{< t})|\leq\eps|V_t|$, then we're done. Thus assume $|N^\cH_t(v_{< t})| > \eps|V_t|$. Consequently, for any $i\in I(v_{< t})$ we have $|N^\cH_t(v_{< i})| > \eps|V_t|$ and $\{i, t\}\in\cH$. But then we must have
        \[\frac{|N^\cH_t(v_{ \leq i})|}{|N^\cH_t(v_{ < i})|} \leq \mu(\cF_{\{i, t\}}) + \delta\]
        since otherwise we would have $t\in\operatorname{Bad}_i(v_{\leq i})$, which can't be, as $i\in I(v_{<t})$. Consequently we have
        \[\frac{|N^\cH_t(v_{ < t})|}{|V_t|} = \prod_{i = 1}^{t - 1}\frac{|N^\cH_t(v_{ \leq i})|}{|N^\cH_t(v_{ < i})|}\leq\prod_{i\in I(v_{ < t})}\frac{|N^\cH_t(v_{ \leq i})|}{|N^\cH_t(v_{ < i})|}\leq\prod_{i\in I(v_{< t})}(\mu(\cF_{\{i, t\}}) + \delta),\]
        as desired.
    \end{proof}

\subsection{Optimality of \cref{thm:prod-thm-graphs,cor:concentration-pseudorandom-graphs}}\label{sec:graph-optimality}
We now prove that the choice of $\eps$ in \cref{thm:prod-thm-graphs,cor:concentration-pseudorandom-graphs} is optimal up to low order terms. Toward this end, we first argue that random bipartite graphs are pseudorandom. We will then ``plant'' a sub-structure within a random graph that significantly raises the probability of being homomorphic to the star pattern $\{\{1,j\}:j\neq 1\}$, but is not detectable at the scale of $(\varepsilon,\delta)$-pseudorandomness unless $\varepsilon$ is exponentially small in $d$.

\begin{lemma}[Random bipartite graphs are pseudorandom]\label{lem:random-pr}
Fix $\rho,\gamma,\xi\in(0,1)$. Let $G \subset [N] \times [N]$ be a random bipartite graph where each edge is included independently with probability $\rho$. Then with probability $\geq 1 - \exp(-\Omega_{\rho,\gamma,\xi}(N))$ we have
\begin{enumerate}[(1)]
\item $|\mu(G)-\rho| \leq N^{-1/4}$;
\item $G$ is $(\gamma,\xi)$-pseudorandom, i.e. for every $X,Y\subseteq [N]$ with $|X|,|Y|\geq\gamma N$,
\[
\frac{|G\cap(X\times Y)|}{|X||Y|}\leq \mu(G)+\xi.
\]
\end{enumerate}
\end{lemma}

\begin{proof}
Fix an arbitrary $\zeta\in(0, \xi/2)$. By Hoeffding's inequality we have
\begin{align}
\Pr\bigl[|\mu(G)-\rho|>\zeta\bigr]
\leq 2\exp\bigl(-\Omega_{\zeta}(N^2)\bigr).
\label{eq:global-conc}
\end{align}
Now fix $X,Y \subset [N]$ of size at least $\gamma N$. The random variable $|G\cap(X\times Y)|$ is binomial with parameters $|X|\cdot|Y|$ and $\rho$. Hence
\[
\Pr\left[
\frac{|G\cap(X\times Y)|}{|X|\cdot|Y|}>\rho+\frac\xi2
\right]
\leq \exp\left(-\frac{\xi^2|X|\cdot |Y|}{2}\right)\leq \exp\left(-\frac{\xi^2\gamma^2N^2}{2}\right),\]
Since there are at most $4^N$ pairs $(X,Y)$, a union bound shows that, with probability $1-o_N(1)$,
\begin{align}
    \frac{|G\cap(X\times Y)|}{|X||Y|}
\leq \rho+\frac\xi2
\label{eq:rect-conc}
\end{align}
for every $X,Y$ of measure at least $\gamma$. On the event that both \eqref{eq:global-conc} and \eqref{eq:rect-conc} hold, we have $\rho+\frac\xi2\leq \mu(G)+\xi$ and therefore $G$ is $(\gamma,\xi)$-pseudorandom. Taking $\zeta := N^{-1/4}$ gives the claimed statement.
\end{proof}

Let's now see how to plant a substructure within a random graph without significantly affecting its pseudorandomness. For a hypergraph $\cF$ with parts $V_1, \ldots, V_d$, we will ``plant'' sets $A_i\seq V_i$, and add all edges in $A_i\times V_j$ for all $i\neq j$. Consequently, for any $v = (v_1, \ldots, v_d)\in V_{[d]}$, if $v_i\in A_i$ for any $i$, then $(v_i, v_j)\in\cF$ regardless of what $v_j$ is. This leads to an unusual increase in the value of $n_\cF(\cH)$ and to large deviations in the expected value of $\binom{d}{2}^{-1}\cdot\#\{I\in\binom{[d]}{2}: v_I\in\cF\}$. The below lemma records the planted instance of this type we need to prove tightness of \cref{thm:prod-thm-graphs,cor:concentration-pseudorandom-graphs}.

\begin{lemma}[Planting while preserving pseudorandomness]\label{thm:planting}
Fix $0 < \varepsilon, \delta, \mu < 1$ and $d \ge 2$, and let
$\alpha := \frac{1}{4}\min\{\varepsilon\delta, \mu\}$. For infinitely many $n$,
there is an $(\varepsilon,\delta)$-pseudorandom sub-hypergraph $\cF \subseteq X(2)$ of
the complete $d$-partite complex $X(d) = V_1 \times \cdots \times V_d$ with
$|V_i| = n$, together with sets $A_i \subseteq V_i$, such that
\begin{enumerate}
  \item $|A_i|/n = \alpha$ for every $i \in [d]$;
  \item Every pair $(v_i, v_j) \in V_i \times V_j$ with $v_i \in A_i$ or
        $v_j \in A_j$ lies in $\cF$;
  \item $|\mu(\cF_{i,j}) - \mu| \le o_n(1)$ for every $i < j$.
\end{enumerate}
\end{lemma}

\begin{proof}
\leavevmode
\paragraph{Construction.}

Take $n$ sufficiently large and $\alpha n \in \mathbb{N}$ integral. In each part choose a planted set $A_i \subseteq V_i$ with
$|A_i| = \alpha n$. For
every $i < j$, the \emph{planted edges}
\[
  P_{i,j} := (A_i \times V_j) \cup (V_i \times A_j)
\]
are exactly the pairs touching a planted vertex, and they make up a
$1 - (1-\alpha)^2 = 2\alpha - \alpha^2$ fraction of $V_i \times V_j$. We fill in the rest of
$\cF_{i,j}$ randomly, at the density needed to bring the total up to $\mu$. Namely, set
\begin{equation}\label{eq:planting-rho}
  \rho := \frac{\mu - (2\alpha - \alpha^2)}{(1-\alpha)^2}.
\end{equation}
Let $G_{i,j} \subseteq V_i \times V_j$ be a random bipartite graph including each pair
independently with probability $\rho$, and define
\[
  \cF_{i,j} := P_{i,j} \cup G_{i,j}.
\]
Items~(1) and~(2) hold by construction, so it remains to check that, for some choice
of the $G_{i,j}$, the densities are correct and $\cF$ is pseudorandom.

\paragraph{Density.}
Write $B_i=V_i \setminus A_i$ for the unplanted vertices in each part, and
$m_{i,j} := |G_{i,j} \cap (B_i \times B_j)| / |B_i \times B_j|$ for the density of
$G_{i,j}$ in these parts. By construction we have
\[
  \mu(\cF_{i,j}) = (2\alpha - \alpha^2) + (1-\alpha)^2\, m_{i,j}
  = \mu + (1-\alpha)^2 (m_{i,j} - \rho),
\]
where the second equality is~\eqref{eq:planting-rho}. Since $m_{i,j}$ is an average
of $(1-\alpha)^2 n^2$ independent $\mathrm{Bernoulli}(\rho)$ variables, Hoeffding's
inequality gives $|m_{i,j} - \rho| \le n^{-1/2}$ with probability
$1 - \exp(-\Omega(n))$. On this event $\mu(\cF_{i,j}) = \mu + o_n(1)$, which is
item~(3).

\paragraph{Pseudorandomness.}
By \Cref{lem:random-pr} (applied with $\gamma := \varepsilon$ and $\xi := \delta/2$), with probability $1 - o_n(1)$ the random graph $G_{i,j}$ satisfies
\begin{equation}\label{eq:planting-G-pr}
  \frac{|G_{i,j} \cap (X \times Y)|}{|X||Y|} \le \mu(G_{i,j}) + \frac{\delta}{2}
  \qquad \text{for all } X \subseteq V_i,\ Y \subseteq V_j \text{ with }
  |X|, |Y| \ge \varepsilon n.
\end{equation}
Since $d$ is fixed, for all sufficiently large $n$ a union bound over the
$\binom{d}{2}$ pairs shows that, with positive probability, both the density estimate
above and~\eqref{eq:planting-G-pr} hold for every $i < j$. Fix such a choice of the
$G_{i,j}$.

We now argue that adding the planted edges costs at most an additional $\delta/2$.
Fix $i < j$ and a test rectangle $X \times Y$ with $|X|, |Y| \ge \varepsilon n$.
Every edge of $\cF_{i,j}$ inside $X \times Y$ either lies in $G_{i,j}$ or touches a
planted vertex. By assumption, the planted sets only make up an $O(\delta)$ fraction of $X$, and $Y$, namely
\[
\frac{|A_i|}{|X|},\frac{|A_j|}{|Y|} \leq \frac{\delta}{4},
\]
so the additional density to $\cF$ coming from $P_{i,j}$ is at most $\delta/2$. Since the density from $G_{i,j}$ on $X \times Y$ is at most $\mu(G_{i,j})+\delta/2$ by assumption, we then have
\[
  \frac{|\cF_{i,j} \cap (X \times Y)|}{|X||Y|}
  \le \mu(G_{i,j}) + \frac{\delta}{2} + \frac{|A_i|}{|X|}+\frac{|A_j|}{|Y|}
  \le \mu(\cF_{i,j}) + \delta,
\]
as desired. In particular, $\cF$ is $(\varepsilon,\delta)$-pseudorandom.
\end{proof}
We are now ready to prove that the scale of $\varepsilon$-dependence of \cref{thm:prod-thm-graphs} is essentially tight.

\begin{corollary}\label{thm:star}
Fix $\varepsilon, \delta \in (0,1)$. Suppose that every
$(\varepsilon,\delta)$-pseudorandom $\cF \subseteq X(2)$ of the complete $d$-partite
complex satisfies\footnote{The constant $2$ here is arbitrary: the same argument
works with any constant $C > 1$ in place of $2$, replacing $16$ by $8C$ in the
conclusion below.}
\[
n_\cF(\cH) \le 2 \prod_{I \in \cH} (\mu(\cF_I) + \delta)
\]
for every pattern graph
$\cH \subseteq \binom{[d]}{2}$. Then
\[
  \varepsilon \le 16\,(2\delta)^{d-2}.
\]
\end{corollary}

\begin{proof}
Let $\cH := \{\{1,j\} : j \neq 1\}$ be the star pattern graph centered at $1$, and take $\cF$ and sets
$A_1, \ldots, A_d$ from \Cref{thm:planting} with $\mu := \varepsilon\delta$. Since $v_1 \in A_1$ forces every edge of $\cH$, the probability of being homomorphic to $\cH$ is at least the probability $v_1 \in A_1$, in particular\footnote{Technically, we assume below that $\frac{\varepsilon\delta n}{4}$ is integral for notational simplicity.}
\[
  n_\cF(\cH) \ge \frac{|A_1|}{n} = \frac{\varepsilon\delta}{4}.
\]
On the other hand, every $\mu(\cF_I)$ is at most $\varepsilon\delta + o_n(1)$, so
\[
  \prod_{I \in \cH} (\mu(\cF_I) + \delta) = \bigl(\delta(1+\varepsilon) + o_n(1)\bigr)^{d-1}
  \le (\mu+\delta + o_n(1))^{d-1} \leq (2\delta)^{d-1}
\]
for large enough $n$. Applying the assumed counting bound to $\cH$ gives
$\varepsilon\delta/4 \le 2(2\delta)^{d-1}$, i.e., $\varepsilon \le 16(2\delta)^{d-2}$.
\end{proof}

We now show that the same hypergraph $\cF$ also obstructs $\exp(-\Theta(d^2))$ concentration.
\begin{corollary}
\label{cor:exp-necessary}
Fix $c, \delta, \tau > 0$ with $2\delta + \tau < 1$. For every sufficiently large $d \in \mathbb{N}$, if every
$(\eps,\delta)$-pseudorandom $\cF \subseteq X(2)$ satisfies
\begin{align}
    \Pr_{v\sim V_{[d]}}\!\left[\frac1{\binom{d}{2}}
\#\bigl\{I\in\tbinom{[d]}2:v_I\in \cF\bigr\} \geq \mu(\cF)+\delta+\tau\right]
    \leq \exp(-cd^2),
    \label{eq:gaussian}
\end{align}
then
\[
    \eps \leq \frac{4}{\delta}\exp\!\left(-\frac{cd}{2(2\delta+\tau)}\right).
\]
\end{corollary}

\begin{proof}
Let $s := 2\delta + \tau < 1$ and $r := \lceil sd \rceil$, and take $\cF$ and
$A_1, \ldots, A_d$ from \cref{thm:planting} with $\mu := \eps\delta$ such that each $A_i$ has measure $\alpha = \eps\delta/4$. Fix any $R \in \binom{[d]}{r}$. On the event
$\cE_R := \{v_i \in A_i \text{ for every } i \in R\}$, we have by construction
\begin{align*}
\frac1{\binom{d}{2}}
\#\bigl\{I\in\tbinom{[d]}2:v_I\in \cF\bigr\}
    \geq 1 - \frac{\binom{d-r}{2}}{\binom{d}{2}}
    \geq 1 - (1-s)^2
    > s
    > \mu + \delta + \tau,
\end{align*}
since every $(v_i,v_j)$ with $i$ or $j$ in $R$ lies in $\cF$.
Since $\mu(\cF) = \mu + o_n(1)$, for all sufficiently large $n$ the event
$\cE_R$ therefore implies $\frac1{\binom{d}{2}}
\#\bigl\{I\in\tbinom{[d]}2:v_I\in \cF\bigr\} \geq \mu(\cF) + \delta + \tau$.

On the other hand, the probability each $v_i \in A_i$ for $i \in R$ is simply $\prod_{i \in R}\mu(A_i)=\left(\frac{\eps\delta}{4}\right)^r$, so
\begin{align*}
    \Pr\!\left[\frac1{\binom{d}{2}}
\#\bigl\{I\in\tbinom{[d]}2:v_I\in \cF\bigr\}\geq \mu(\cF)+\delta+\tau\right]
    \geq \Pr(\cE_R)
    = \left(\frac{\eps\delta}{4}\right)^r.
\end{align*}
Applying \eqref{eq:gaussian} gives
$(\eps\delta/4)^r \leq e^{-cd^2}$, which rearranges to the claimed bound.
\end{proof}

\section{Concentration on Pseudorandom Hypergraphs}\label{sec:pseudorandom-hypergraphs}

Our goal is now to extend the counting lemma in \cref{sec:pseudorandom-graphs} to hypergraphs. Toward this end, we will need high-dimensional analogs of \cref{def:homomorphic-neighborhoods} (homomorphic neighborhoods) and \cref{def:pseudorandom-graph} (pseudorandomness). We start with the former which generalizes naturally.

Informally, \cref{def:codim2-link-intersections} is doing the following: Consider any particular $T\in\binom{I'}{k - 2}$. Then to complete $v_T$ to a hyperedge of $\cF$, we need two more indices, which are supplied by $I$. Furthermore, the collection of these $2$-tuples which complete $v_T$ describe a bipartite graph on $V_I$. $G^{\cT}_{I}(v_{I'})$ then simply takes the intersection of these bipartite graphs for a given collection $\cT$ of $(k - 2)$-sized index sets from $I'$.
\begin{definition}\label{def:codim2-link-intersections}
Let $\cF\seq X(k)$ be a $k$-dimensional sub-hypergraph of a $d$-partite complex $X$. Let $I, I'\seq[d]$ be disjoint sets with $|I'|\geq k - 2, |I| = 2$. For any $\cT\seq\binom{I'}{k - 2}$ and $v_{I'}\in V_{I'}$, write
\[G^{\cT}_{I}(v_{I'}):= \bigcap_{T\in\cT}N_I(v_T)\seq V_I.\]
If $\cT = \emptyset$, we set $G^{\cT}_{I}(v_{I'}) = V_I$. Note that $G^{\cT}_{I}(v_{I'})$ is a bipartite graph supported on $V_I$.
\end{definition}
The reader familiar with the literature on high-dimensional expanders (HDXs) will recognize that, viewing (the downward closure of) $\cF$ as a simplicial complex, $G^{\cT}_{I}(v_{I'})$ is exactly the intersection of the codimension $2$ links of the faces $v_T$, $T\in\cT$, projected to color set $I$. Note that thanks to `trickling-down' theorems, one can define local spectral HDXs as complexes whose codimension $2$ links are sufficiently good expanders. Our pseudorandomness condition requires that even the intersections of codimension $2$ links are pseudorandom.

Another way to view \cref{def:pseudorandom-hypergraph} is the following: Defining pseudorandomness for graphs (or $2$-dimensional sub-hypergraphs) via ``regularity'' (i.e. no rectangle $A_1\times A_2$ sees a density increase of more than $\delta$) is relatively standard. Defining ``regularity''/pseudorandomness for higher dimensional sub-hypergraphs becomes much trickier. One way out is to somehow ``flatten'' the hypergraph to obtain a graph, and then apply the usual definition. In fact, to prove a higher-dimensional analog of \cref{thm:prod-thm-graphs}, we try to mimic the proof of \cref{thm:prod-thm-graphs} as far as possible, and require the pseudorandomness of all ``flattened'' graphs that arise in the proof.

\begin{definition}[Pseudorandom Hypergraphs]\label{def:pseudorandom-hypergraph}
    Let $\cF\seq X(k)$ be a $k$-dimensional sub-hypergraph of the complete $d$-partite complex $X(d) = V_1\times\cdots\times V_d$. Let $\eps, \delta\in(0, 1)$ be real numbers. We say $\cF$ is $(\eps, \delta)$-pseudorandom if for any $\{i_1 < i_2\}\in\binom{[d]}{2}, A_1\seq V_{i_1}, A_2\seq V_{i_2}$ with $|A_1|/|V_{i_1}|, |A_2|/|V_{i_2}|\geq\eps$ we have
    \[\frac{\left|G^{\cT}_{\{i_1, i_2\}}(v_1, \ldots, v_{i_1 - 1})\cap \left(A_1\times A_2\right)\right|}{|A_1|\cdot|A_2|}\leq\prod_{T\in\cT}\min\{\mu(\cF_{T\cup \{i_1, i_2\}}) + \delta, 1\}\]
    for all $(v_1, \ldots, v_{i_1 - 1})\in V_{[i_1 - 1]}$ and $\cT\seq\binom{[i_1 - 1]}{k - 2}$.
\end{definition}

Throughout this section the ambient parent complex of $\cF$ is just the complete $d$-partite complex $X$, i.e. $X(d)=V_1\times V_2\times\cdots\times V_d$.

While this definition may seem strong, we remark it is relatively simple to construct explicit examples of such hypergraphs. In \Cref{app:explicit}, we give an inner-product based construction inspired by \cite[Theorem~V.2]{KelleyL25}.

\subsection{Product Theorem for Pseudorandom Hypergraphs}

For any set $\{i_1 < i_2\}\seq[d]$ and any pattern hypergraph $\cH\seq\binom{[d]}{k}$ write
\begin{equation}\label{eq:pij-def}
\cT^\cH_{i_1, i_2}:= \left\{T\subset[i_1 - 1]: T\cup\{i_1, i_2\}\in\cH\right\},\;\; p^\cH_{i_1, i_2}:= \prod_{T\in\cT_{i_1, i_2}}\min\{\mu(\cF_{T\cup\{i_1, i_2\}}) + \delta, 1\}.
\end{equation}

Looking a bit ahead into the proof of \cref{thm:prod-thm-hypergraphs}, $p^\cH_{i_1, i_2}$ should be viewed as the hypergraph analog of $\mu(\cF_{\{i_1, i_2\}}) + \delta$. Indeed, consider the sequential sampling process in the proof of \cref{thm:prod-thm-graphs}, and suppose we have sampled $v_1, \ldots, v_{i_1 - 1}$ already. Assume $i_2 > i_1$. Now, every pattern hyperedge $T\cup\{i_1, i_2\}\in\cH$ with $T\subset[i_1 - 1]$ imposes a constraint on $(v_{i_1}, v_{i_2})\in V_{i_1}\times V_{i_2}$, since $v_1, \ldots, v_{i_1 - 1}$ have already been revealed. The collection of all $T\subset[i_1 - 1]$ such that $T\cup\{i_1, i_2\}\in\cH$ is precisely $\cT^\cH_{i_1, i_2}$, the set of permissible tuples in $V_{i_1}\times V_{i_2}$ (given the constraints imposed by $\cT^\cH_{i_1, i_2}$) is precisely $G^{\cT^\cH_{i_1, i_2}}_{i_1, i_2}(v_{< i_1})$, and \cref{def:pseudorandom-hypergraph} demands the pseudorandomness of this graph; more precisely, saying that for sets $A_1\seq V_{i_1}, A_2\seq V_{i_2}$ which are large enough, i.e. $|A_1|/|V_{i_1}|, |A_2|/|V_{i_2}|\geq\eps$, the density of the graph $G^{\cT^\cH_{i_1, i_2}}_{i_1, i_2}(v_{< i_1})$ restricted to $A_1\times A_2$ is $\leq p^\cH_{i_1, i_2}$. Intuitively, $p^\cH_{i_1, i_2}$ is roughly the fraction of choices we have for $v_{i_2}$ once we sample $v_{i_1}$, \emph{conditioned} on the fact that we have already sampled $v_1, \ldots, v_{i_1 - 1}$. Since we demand the pseudorandomness of $G^{\cT^\cH_{i_1, i_2}}_{i_1, i_2}(v_{< i_1})$ for \emph{all} choices of $v_{< i_1}$, we can ultimately define $p^\cH_{i_1, i_2}$ agnostic of what $v_{< i_1}$ actually is.

We summarize the notation introduced above in a table for the reader's convenience:
\begin{center}
\begin{tabularx}{0.93\textwidth}{
    >{\raggedright\arraybackslash}p{0.20\textwidth}
    X
}
\toprule
Symbol & Meaning \\
\midrule
$G_I^{\mathcal T}$
& intersection of codimension-$2$ link graphs \\

$\mathcal T_{i,j}^{\cH}$
& already-revealed $(k-2)$-sets forming pattern hyperedges with $i,j$ \\

$p_{i,j}$
& product upper bound for the resulting flattened bipartite constraint \\
\bottomrule
\end{tabularx}
\end{center}

\begin{theorem}\label{thm:prod-thm-hypergraphs}
    Let $\cF\seq X(k)$ be an $(\eps, \delta)$-pseudorandom $k$-dimensional sub-hypergraph of the complete $d$-partite complex $X(d) = V_1\times\cdots\times V_d$. Let $\cH\seq\binom{[d]}{k}$ be a pattern hypergraph, and suppose for some $\eta\in(0, 1]$ we have
    \begin{align}\label{eq:eps-assumption-hypergraph}
        \eps\leq\frac{\eta}{d^2}\min_{t\in[d]}\prod_{i < t}p_{i, t}\cdot\prod_{t < j}p_{t, j} = \frac{\eta}{d^2}\min_{t\in[d]}\prod_{\substack{I\in\cH\\t\text{ is the largest/second-largest element of }I}}(\mu(\cF_I) + \delta).
    \end{align}
    Then
    \[\Pr_{v\sim V_{[d]}}\left(v\text{ is homomorphic to }\cH\right)\leq e^{\eta}\cdot\prod_{I\in\cH}(\mu(\cF_I) + \delta).\]
\end{theorem}
\begin{proof}
    The proof follows the same framework as the graph case \cref{thm:prod-thm-graphs}. For every $t\geq 1$, define the set
    \begin{align*}
        \operatorname{Bad}_t(v_{\leq t}) &:= \left\{j\in[d]\setminus[t]: \frac{|N^\cH_j(v_{ \leq t})|}{|N^\cH_j(v_{ < t})|} > p_{t, j}\text{, and }\frac{|N^\cH_j(v_{ < t})|}{|V_j|} \geq \eps\right\}.
    \end{align*}
    Note that the neighborhood $N^\cH_t(v_{<t})$ is completely determined by $v_{ < t}$, and $\operatorname{Bad}_t(v_{\leq t})$ by $v_{\leq t}$. The proof now proceeds similarly to the proof of \cref{thm:prod-thm-graphs}. As usual, $N^\cH_j(v_{ < t})$ is the set of $v_j\in V_j$ which maintains that $(v_{< t}, v_j)$ is a partial embedding given that $v_{< t}$ is a partial embedding. When $v_t$ is sampled, we expect that $|N^\cH_j(v_{ \leq t})|/|N^\cH_j(v_{ < t})|\leq p_{t, j}$. If this holds for all $j > t$, $v_{\leq t}$ is a ``typical'' prefix. Otherwise, if for some $j > t$ we have $|N^\cH_j(v_{ \leq t})|/|N^\cH_j(v_{ < t})| > p_{t, j}$, then $\operatorname{Bad}_t(v_{\leq t})$ is non-empty. As in the proof of \cref{thm:prod-thm-graphs}, we will argue that this happens with small probability (see \cref{claim:no-bad-index-hypergraph}), enabling us to execute a ``win-win'' argument as in the proof of \cref{thm:prod-thm-graphs}.

    The thing which is genuinely new about hypergraphs (more specifically, for $k\geq 3$) is that $p_{t, j}$ accounts for all pattern hyperedges $I\in\cH$ whose two largest elements are $t, j$. Since we invoke $p_{t, j}$ only when $v_{< t}$ has already been sampled, we manage to ``flatten'' the hypergraph constraint into a bipartite graph constraint on $V_t\times V_j$.

    We now prove the analog of \cref{claim:no-bad-index}:
    \begin{claim}\label{claim:no-bad-index-hypergraph}
    For any $t\geq 1$ and $v_{< t}\in V_{< t}$, we have $\Pr_{v_{t}\sim V_{t}}(\operatorname{Bad}_t(v_{< t}, v_t) \neq \emptyset)\leq\eps d$.
    \end{claim}
    \cref{claim:no-bad-index-hypergraph} establishes that $v_{\leq t}$ being ``atypical'' is a rare phenomenon.

    We now prove the hypergraph analog of \cref{claim:embedding-bound}. As with \cref{claim:embedding-bound}, \cref{claim:embedding-bound-hypergraph} establishes the suitable decay obtained by the ``good'' indices in $I(v_{< t}):= \{i\in[t - 1]: \operatorname{Bad}_i(v_{\leq i}) = \emptyset\}$, which is defined exactly as in \cref{claim:embedding-bound}.
    \begin{claim}\label{claim:embedding-bound-hypergraph}
    Fix any $t\geq 1$ and $v_{< t}\in V_{< t}$, and write
    \[I(v_{< t}):= \{i\in[t - 1]: \operatorname{Bad}_i(v_{\leq i}) = \emptyset\}.\]
    Then
    \[\Pr_{v_t\sim V_t}(v_t\in N^\cH_t(v_{ < t})) = \frac{|N^\cH_t(v_{ < t})|}{|V_t|}\leq\max\left\{\eps, \prod_{i\in I(v_{< t})}p_{i, t}\right\}\overset{(\ast)}{\leq}\prod_{i\in I(v_{< t})}p_{i, t}.\]
    Here $(\ast)$ follows from the assumption \eqref{eq:eps-assumption-hypergraph} on $\eps$.
    \end{claim}
    Now, note that for any tuple $v = (v_1, v_2, \ldots, v_{d})\in V_{[d]}$ we have
    \[\Pr_{v\sim V_{[d]}}\left(v\text{ is homomorphic to }\cH\right) = \Pr_{v\sim V_{[d]}}\left(\bigcap_{t = 1}^dv_t\in N^\cH_t(v_{ < t})\right).\]
    Writing $B(v):= \{t\in[d]: \operatorname{Bad}_t(v_{\leq t})\neq\emptyset\}$ we obtain
    \[\Pr_{v\sim V_{[d]}}\left(v\text{ is homomorphic to }\cH\right) = \sum_{B\seq[d]}\Pr_{v\sim V_{[d]}}\left(\{B(v) = B\}\cap\bigcap_{t = 1}^d\{v_t\in N^\cH_t(v_{ < t})\}\right).\]
    We now set up some notation: For $B\seq[d], t\in[d]$ define the events
    \[\cA^B_t:= (v_t\in N^\cH_t(v_{<t}))\cap\begin{cases}
      \operatorname{Bad}_t(v_{\leq t})\neq\emptyset  & \text{if } t\in B\\
      \operatorname{Bad}_t(v_{\leq t})=\emptyset  & \text{if } t\notin B
    \end{cases},\]
    \[\cG^B_t:= \bigcap_{i\in[t]}\cA^B_i.\]
    Note that $\cG^B_d$ is the event $\{B(v) = B\}\cap\bigcap_{t = 1}^d\{v_t\in N^\cH_t(v_{ < t})\}$. Let $\cG^B_0$ denote the trivial event which occurs with probability $1$. Finally, define
    \[\alpha^B_t:= \begin{cases}
      \eps d  & \text{if } t\in B\\
      \prod_{\substack{i\in[t - 1]\setminus B}}p_{i, t}  & \text{if } t\notin B
    \end{cases}.\]
    We claim that
    \begin{equation}
    \label{eq:gb-prob-bound-hypergraph}
        \Pr(\cA^B_t\mid\cG^B_{t - 1})\leq\alpha^B_t.
    \end{equation}
    Assuming \eqref{eq:gb-prob-bound-hypergraph} we're done: Indeed, for any $t\in[d]$ we have
    \[\Pr(\cG^B_t) = \Pr(\cA^B_t\cap \cG^B_{t - 1}) = \Pr(\cA_t^B|\cG_{t-1}^B)\cdot\Pr(\cG_{t-1}^B) \leq \alpha_t^B\cdot\Pr(\cG^B_{t-1}),\]
    and thus
    \[
    \Pr(\cG^B_d) \leq \prod_{t = 1}^d\alpha^B_t = \prod_{t\in B}(\eps d)\cdot\prod_{\substack{t\notin B\\i\in[t - 1]\setminus B}}p_{i, t}\overset{\text{\eqref{eq:eps-assumption-hypergraph}}}{\leq}\left(\frac{\eta}{d}\right)^{|B|}\cdot\left(\underbrace{\prod_{t\in B}\prod_{i < t}p_{i, t}}_{\text{(I)}}\right)\cdot\left(\underbrace{\prod_{t\in B}\prod_{t < j}p_{t, j}}_{\text{(II)}}\right)\cdot\underbrace{\prod_{\substack{t\notin B\\i\in[t - 1]\setminus B}}p_{i, t}}_{\text{(III)}}.
    \]
    Now it suffices to check that (I), (II), and (III) combined have all the terms $\mu(\cF_I) + \delta$. Note that if the two largest elements of $I$ are $i_1 > i_2$, i.e. $I = \{i_1 > i_2 > \cdots\}\in\cH$, then $\mu(\cF_I) + \delta$ occurs in $p_{i_2, i_1}$. Thus, if $i_1\in B$, then the term $\mu(\cF_I) + \delta$ appears in (I). If $i_2\in B$, then the term $\mu(\cF_I) + \delta$ appears in (II). Finally, if $i_1\notin B, i_2\notin B$, then the term $\mu(\cF_I) + \delta$ appears in (III).\footnote{Note that some term $\mu(\cF_I) + \delta$ may appear multiple times; for instance if $i_1, i_2\in B, I = \{i_1 > i_2 > \cdots\}$. In that case we are implicitly using the inequality $(\mu(\cF_I) + \delta)^2\leq \mu(\cF_I) + \delta$. This inequality is of course not true if $\mu(\cF_I) + \delta\geq 1$; but in that case note the argument goes through verbatim if we replace $\mu(\cF_I) + \delta$ with $\min\{\mu(\cF_I) + \delta, 1\}$: Indeed, all the hypotheses in \cref{thm:prod-thm-hypergraphs} are stated with the $\min\{\cdot, 1\}$ convention in mind. However, writing $\min\{\cdot, 1\}$ everywhere clutters notation, so we have chosen not to do that}

    Consequently,
    \[\Pr(\cG^B_d) \leq \left(\frac{\eta}{d}\right)^{|B|}\cdot\prod_{I\in\cH}(\mu(\cF_I) + \delta),\]
    and thus
    \[\Pr_{v\sim V_{[d]}}\left(v\text{ is homomorphic to }\cH\right) = \sum_{B\seq[d]}\Pr(\cG^B_d) \leq \sum_{B\seq[d]}\left(\frac{\eta}{d}\right)^{|B|}\cdot\prod_{I\in\cH}(\mu(\cF_I) + \delta)\]
    \[= \left(1 + \frac{\eta}{d}\right)^{d}\cdot\prod_{\substack{I\in\cH}}(\mu(\cF_I) + \delta)\leq e^\eta\cdot\prod_{\substack{I\in\cH}}(\mu(\cF_I) + \delta),\]
    as desired.

    Thus it remains to show \eqref{eq:gb-prob-bound-hypergraph}. Note that when $t\in B$, \eqref{eq:gb-prob-bound-hypergraph} holds by \cref{claim:no-bad-index-hypergraph}. Now suppose $t\notin B$. Since $\cG^B_{t - 1}$ happens, $\operatorname{Bad}_i(v_{\leq i}) = \emptyset\iff i\notin B$ for all $i\in[t - 1]$. Consequently $I(v_{< t}) = [t - 1]\setminus B$, and thus by \cref{claim:embedding-bound-hypergraph} we have
    \[\Pr(\cA^B_t\mid\cG^B_{t - 1})\leq\prod_{i\in I(v_{< t})}p_{i, t} = \prod_{i\in[t - 1]\setminus B}p_{i, t} = \alpha^B_t, \]
    as desired.
\end{proof}

\paragraph{Proof of Claims}

    \begin{proof}[Proof of \Cref{claim:no-bad-index-hypergraph}]
        It suffices to show that $\Pr_{v_{t}\sim V_{t}}(j\in\operatorname{Bad}_t(v_{< t}, v_t))\leq\eps$ for all $j\in[d]\setminus[t]$. Note that if $j\in\operatorname{Bad}_t(v_{< t}, v_t)$ then $|N^\cH_j(v_{ < t})|\geq\eps|V_j|$. Also note that $\cT_{t, j}\neq\emptyset$: Indeed, otherwise we'd have $p_{t, j} = 1$, implying $|N^\cH_j(v_{ \leq t})| > |N^\cH_j(v_{ < t})|$, a contradiction.

        Thus fix any $j\in\operatorname{Bad}_t(v_{< t}, v_t)$ and write $S:= N^\cH_j(v_{ < t})$. Note that $|S| \geq \eps|V_j|$. Consider the graph $G:= G^{\cT_{t, j}}_{\{t, j\}}(v_{< t})$ on $V_t\times V_j$. For any $v_t\in V_t$, its neighborhood in $S\seq V_j$ is $N^\cH_j(v_{\leq t})$. Since $j\in\operatorname{Bad}_t(v_{< t}, v_t)$, $v_t$ has $> p_{t, j}|S|$ neighbors in $S$. Consequently by the pseudorandomness of $G^{\cT_{t, j}}_{\{t, j\}}(v_{[t - 1]})$ and an averaging argument we have that $|A_t|/|V_t| \leq \eps$, where
        \[A_t:= \left\{v_t\in V_t: \left|N^\cH_j(v_{ < t})\cap\bigcap_{T\in\cT_{t, j}}N_j(v_T, v_t)\right| > p_{t, j}|N^\cH_j(v_{ < t})|\right\}.\]

        But note that
        \[N^\cH_j(v_{ < t})\cap\bigcap_{T\in\cT_{t, j}}N_j(v_T, v_t) = N^\cH_j(v_{\leq t}),\]
        and thus
        \[\Pr_{v_{t}\sim V_{t}}(j\in\operatorname{Bad}_t(v_{< t}, v_t))\leq\Pr_{v_{t}\sim V_{t}}(v_t\in A_t) = |A_t|/|V_t|\leq\eps,\]
        as desired.
    \end{proof}

        \begin{proof}[Proof of \Cref{claim:embedding-bound-hypergraph}]
        If $|N^\cH_t(v_{< t})|\leq\eps|V_t|$, then we're done. Thus assume $|N^\cH_t(v_{< t})| > \eps|V_t|$. Consequently, for any $i\in I(v_{< t})$ we have $|N^\cH_t(v_{< i})| > \eps|V_t|$, and
        \[\frac{|N^\cH_t(v_{ \leq i})|}{|N^\cH_t(v_{ < i})|} \leq p_{i, t}\]
        since $\operatorname{Bad}_i(v_{\leq i}) = \emptyset$. Consequently we have
        \[\frac{|N^\cH_t(v_{ < t})|}{|V_t|} = \prod_{i = 1}^{t - 1}\frac{|N^\cH_t(v_{ \leq i})|}{|N^\cH_t(v_{ < i})|}\leq\prod_{i\in I(v_{ < t})}\frac{|N^\cH_t(v_{ \leq i})|}{|N^\cH_t(v_{ < i})|}\leq\prod_{i\in I(v_{< t})}p_{i, t},\]
        as desired.
    \end{proof}

As with \cref{cor:concentration-pseudorandom-graphs} we can obtain a concentration statement for hypergraphs by combining \cref{fact:conc-hitting-set,thm:prod-thm-hypergraphs} too:
\begin{corollary}\label{cor:concentration-pseudorandom-hypergraphs}
    Let $\cF\seq X(k)$ be an $(\eps, \delta)$-pseudorandom $k$-dimensional sub-hypergraph of the complete $d$-partite complex $X(d) = V_1\times\cdots\times V_d$. Assume for simplicity $\max_{I\in\binom{[d]}{k}}\mu(\cF_I)\leq 1 -\delta$. Suppose for some $\eta\in(0, 1]$ we have
    \begin{align}
        \eps\leq\frac{\eta}{d^2}\min_{t\in[d]}\prod_{\substack{I\\t\text{ is the largest/second-largest element of }I}}(\mu(\cF_I) + \delta).
    \end{align}
    Write $\mu:= \E_{I\sim\binom{[d]}{k}}\mu(\cF_I)$. Then for any $\tau>0$ we have
    \[\Pr_{v\sim V_{[d]}}\left(\#\left\{I\in\binom{[d]}{k}: v_I\in\cF\right\}\geq (\mu+\delta+\tau)\cdot\binom{d}{k}\right)\leq e^\eta\cdot\exp\left(-2\tau^2\binom{d}{k}\right).\]
\end{corollary}
\begin{remark}
    We can remove the condition $\max_{I\in\binom{[d]}{k}}\mu(\cF_I)\leq 1 -\delta$ by simply replacing $\mu(\cF_I)$ with $\bar{\mu(\cF_I)}:= \min\{\mu(\cF_I) + \delta, 1\} - \delta$ everywhere.
\end{remark}

\subsection{Optimality of \cref{thm:prod-thm-hypergraphs,cor:concentration-pseudorandom-hypergraphs}}\label{sec:hypergraph-optimality}

We now give a hypergraph analog of the construction in \cref{sec:graph-optimality}. In the graph case, we planted sets $A_i\subseteq V_i$ on each vertex set and added all edges hitting any $v_i\in A_i$. The literal analog can't work for $k\geq 3$ under \cref{def:pseudorandom-hypergraph}: If a vertex $v_i\in A_i$ forced $\cF$ to contain every $k$-face containing it, then after fixing $v_i$ as part of a $(k-2)$-tuple, the appropriate codimension-$2$ link would become complete, violating pseudorandomness.

Instead, the appropriate analog is to include a $k$-face when at least $k-1$ of its vertices are planted. A link intersection $G^{\cT}_I(v_{I'})$ only conditions on $k-2$ vertices of each face, so it never sees a face that is forced by the conditioning alone, and the planted structure remains invisible to test rectangles as long as the planted sets are small enough.

How small is small enough? In the graph case, the planted sets only had to be small compared to $\eps\delta$, since each test rectangle could absorb a density increase of $\delta$. For hypergraphs, the benchmark in \cref{def:pseudorandom-hypergraph} is the product $\prod_{T\in\cT}(\mu(\cF_{T\cup I})+\delta)$, which may involve up to
\[
M:=\binom{d-2}{k-2}
\]
factors, and the slack between this product and the corresponding density of a random hypergraph can be as small as $\delta(\mu+\delta)^{M-1}$. The planted sets must therefore be small compared to $\eps\delta(\mu+\delta)^{M-1}$. Throughout this section we fix $d\geq k\geq 3$, and write $G^{\cT}_I(v_{I'};\cF)$ for the graph in \cref{def:codim2-link-intersections} when the ambient hypergraph matters.

We begin with the higher-dimensional analog of \cref{lem:random-pr}: random hypergraphs are pseudorandom in the sense of \cref{def:pseudorandom-hypergraph}.

\begin{lemma}[Random hypergraphs have pseudorandom link intersections]
\label{lem:random-pr-hypergraphs}
Fix $d\geq k\geq 2$ and $\rho,\gamma,\xi\in(0,1)$. Let $\cG\seq X(k)$ be a random sub-hypergraph of the complete $d$-partite complex with parts $V_1,\ldots,V_d$ of size $N$, including each $k$-face independently with probability $\rho$. Then with probability at least $1-\exp(-\Omega_{d,k,\gamma,\xi}(N))$:
\begin{enumerate}[(1)]
    \item $|\mu(\cG_J)-\rho|\leq N^{-1/4}$ for every $J\in\binom{[d]}{k}$;
    \item for every $I=\{i_1,i_2\}\in\binom{[d]}{2}$, every $v_{[d]\setminus I}\in V_{[d]\setminus I}$, every $\cT\seq\binom{[d]\setminus I}{k-2}$, and every $X\seq V_{i_1}$, $Y\seq V_{i_2}$ with $|X|,|Y|\geq\gamma N$,
    \[
        \frac{|G_I^{\cT}(v_{[d]\setminus I};\cG)\cap(X\times Y)|}{|X||Y|}
        \leq \rho^{|\cT|}+\xi.
    \]
\end{enumerate}
\end{lemma}

\begin{proof}
Item~(1) follows from a simple application of Chernoff-Hoeffding: each fixed $J$, Hoeffding's inequality gives $\Pr[|\mu(\cG_J)-\rho|>N^{-1/4}]\leq 2\exp(-2N^{k-1/2})$, and a union bound over the $\binom{d}{k}$ choices of $J$ proves item~(1).

Item~(2) follows from the fact that a link intersection of a random hypergraph is itself a random bipartite graph. Fix $I$, $v_{[d]\setminus I}$, $\cT$, $X$, and $Y$, and write $s:=|\cT|$. A pair $(x,y)\in X\times Y$ lies in $G_I^{\cT}(v_{[d]\setminus I};\cG)$ exactly when the $s$ distinct faces $(x,y,v_T)$, $T\in\cT$, all lie in $\cG$, which happens with probability $\rho^s$. Moreover, distinct pairs $(x,y)$ involve disjoint collections of faces, so $|G_I^{\cT}(v_{[d]\setminus I};\cG)\cap(X\times Y)|$ is binomial with parameters $|X||Y|$ and $\rho^s$, and Hoeffding's inequality gives
\[
    \Pr\left[
        \frac{|G_I^{\cT}(v_{[d]\setminus I};\cG)\cap(X\times Y)|}{|X||Y|}
        >\rho^s+\xi
    \right]
    \leq \exp(-2\xi^2|X||Y|)
    \leq \exp(-2\xi^2\gamma^2N^2).
\]
There are at most $\binom{d}{2}N^{d-2}2^M4^N=\exp(O_{d,k}(N))$ choices of $I,v_{[d]\setminus I},\cT,X,Y$, so a union bound completes the proof.
\end{proof}

In particular, taking $\xi$ sufficiently small compared to $\delta\rho^{M-1}$ and then $N$ sufficiently large shows that a random sub-hypergraph of constant density is $(\gamma,\delta)$-pseudorandom. Let's now see how to plant a substructure inside a random hypergraph without significantly affecting its pseudorandomness.

\begin{lemma}[Planting while preserving hypergraph pseudorandomness]
\label{lem:planting-hypergraphs}
Fix $d\geq k\geq 3$ and $\eps,\delta,\mu\in(0,1)$ with $\mu+\delta<1$, and let
\[
    \alpha:=\frac{1}{64k}\min\left\{\eps\delta (\mu+\delta)^{M-1},\mu^{1/(k-1)}\right\}.
\]
For infinitely many $n$, there is an $(\eps,\delta)$-pseudorandom sub-hypergraph $\cF\seq X(k)$ of the complete $d$-partite complex $X(d)=V_1\times\cdots\times V_d$ with $|V_i|=n$, together with sets $A_i\seq V_i$, such that
\begin{enumerate}[(1)]
    \item $|A_i|/n=\alpha$ for every $i\in[d]$;
    \item every $k$-face $v_J$ with at least $k-1$ planted coordinates (i.e., $v_i\in A_i$) lies in $\cF$;
    \item $|\mu(\cF_J)-\mu|\leq o_n(1)$ for every $J\in\binom{[d]}{k}$.
\end{enumerate}
\end{lemma}

\begin{proof}
\leavevmode
\paragraph{Construction.}
Take $n$ sufficiently large with $\alpha n$ integral, and in each part choose a planted set $A_i\seq V_i$ with $|A_i|=\alpha n$. For every $J\in\binom{[d]}{k}$, the \emph{planted faces} $P_J\seq V_J$ are the tuples with at least $k-1$ planted coordinates. They make up a
\[
    q:=k\alpha^{k-1}(1-\alpha)+\alpha^k\leq k\alpha^{k-1}\leq\frac{\mu}{2}
\]
fraction of $V_J$, where the last inequality uses $\alpha\leq\mu^{1/(k-1)}/(64k)$. As in the graph case, we fill in the rest of $\cF_J$ randomly at the density needed to bring the total up to $\mu$. Namely, set
\[
    \rho:=\frac{\mu-q}{1-q},
\]
which lies in $[0,1]$ since $q\leq\mu/2$, and satisfies $\rho\leq\mu$. Let $\cG\seq X(k)$ be a random sub-hypergraph including each $k$-face independently with probability $\rho$, and define
\[
    \cF_J:=P_J\cup\cG_J\qquad\text{for every }J\in\binom{[d]}{k}.
\]
Items~(1) and~(2) hold by construction, so it remains to check that, for some choice of $\cG$, the densities are correct and $\cF$ is pseudorandom.

\paragraph{Densities.}
Faces of $\cG_J$ inside $P_J$ are redundant, so $\cF_J$ and $\cG_J$ agree exactly on the unplanted faces $V_J\setminus P_J$. Writing $m_J$ for the density of $\cG_J$ there, we have
\[
    \mu(\cF_J)=q+(1-q)m_J=\mu+(1-q)(m_J-\rho).
\]
Since $m_J$ is an average of $(1-q)n^k$ independent $\mathrm{Bernoulli}(\rho)$ variables, Hoeffding's inequality gives $|m_J-\rho|\leq n^{-1/2}$ for every $J$ with probability $1-o_n(1)$. On this event $\mu(\cF_J)=\mu+o_n(1)$, which is item~(3).

\paragraph{Pseudorandomness.}
Write $g:=\delta p^{M-1}$ for $p:=\mu+\delta$. By \cref{lem:random-pr-hypergraphs} (applied with $\gamma:=\eps$ and error $\xi:=g/16$), with probability $1-o_n(1)$ every link intersection of $\cG$ has density at most $\rho^{|\cT|}+g/16$ on every test rectangle. Taking $n$ larger if necessary, a union bound shows that with positive probability this holds together with the density estimate above, and moreover
\begin{equation}\label{eq:muj-conc}
    |\mu(\cF_J)-\mu|\leq\frac{g}{8M}
    \qquad\text{for every }J\in\binom{[d]}{k}.
\end{equation}
Fix such a choice of $\cG$. We now argue that the planted faces only enter a link intersection through a planted vertex of the test rectangle. Since only a tiny fraction of vertices are planted, we will see this does not noticeably affect the pseudorandomness of the original random sub-hypergraph.

Fix $I=\{i_1,i_2\}$, $v_{[d]\setminus I}$, a non-empty $\cT\seq\binom{[d]\setminus I}{k-2}$ with $s:=|\cT|$ (the case $\cT=\emptyset$ is trivial), and $X\seq V_{i_1}$, $Y\seq V_{i_2}$ with $|X|,|Y|\geq\eps n$. If $x\notin A_{i_1}$ and $y\notin A_{i_2}$, then each face $(x,y,v_T)$ has at most $k-2$ planted coordinates, so it lies in $\cF$ if and only if it lies in $\cG$. Hence every pair in $G^{\cT}_I(v_{[d]\setminus I};\cF)\cap(X\times Y)$ either lies in $G^{\cT}_I(v_{[d]\setminus I};\cG)$ or touches a planted vertex. Since the planted sets are tiny compared to the test sets, the latter pairs make up at most a
\[
    \frac{|A_{i_1}|}{|X|}+\frac{|A_{i_2}|}{|Y|}\leq\frac{2\alpha}{\eps}\leq\frac{2g}{64k}\leq\frac{g}{16}
\]
fraction of $X\times Y$, and therefore
\begin{equation}\label{eq:codim-graph-regularity}
    \frac{|G_I^{\cT}(v_{[d]\setminus I};\cF)\cap(X\times Y)|}{|X||Y|}
    \leq\rho^s+\frac{g}{8}.
\end{equation}
It remains to compare this with the benchmark of \cref{def:pseudorandom-hypergraph}. On one hand, since $\rho\leq\mu$, $s\leq M$, and $p<1$,
\[
    p^s-\rho^s\geq p^s-\mu^s=\delta\sum_{r=0}^{s-1}p^{s-1-r}\mu^r\geq\delta p^{s-1}\geq g,
\]
so the right-hand side of~\eqref{eq:codim-graph-regularity} is at most $p^s-7g/8$. On the other hand, by~\eqref{eq:muj-conc},
\[
    \prod_{T\in\cT}\min\{\mu(\cF_{T\cup I})+\delta,1\}\geq\left(p-\frac{g}{8M}\right)^s\geq p^s-\frac{sg}{8M}\geq p^s-\frac{g}{8}.
\]
Combining the two shows that the density in~\eqref{eq:codim-graph-regularity} is at most $\prod_{T\in\cT}\min\{\mu(\cF_{T\cup I})+\delta,1\}$. Thus $\cF$ is $(\eps,\delta)$-pseudorandom.
\end{proof}

We are now ready to prove that the scale of $\eps$-dependence in \cref{thm:prod-thm-hypergraphs} is necessary.

\begin{corollary}\label{thm:hypergraph-star-obstruction}
Fix $k\geq 3$, $d\geq 2k^2$, $\eps\in(0,1)$, and $\delta\in(0,1/2)$. Suppose that every $(\eps,\delta)$-pseudorandom $\cF\seq X(k)$ of the complete $d$-partite complex satisfies\footnote{As in \Cref{thm:star}, the constant $2$ here is arbitrary: the same argument works with any constant $C>1$ in place of $2$, replacing $128k$ by $64kC$ in the conclusion below.}
\[
    n_{\cF}(\cH)\leq 2\prod_{I\in\cH}(\mu(\cF_I)+\delta)
\]
for every pattern hypergraph $\cH\seq\binom{[d]}{k}$. Then
\[
    \eps\leq\frac{128k}{\delta}\,(2\delta)^{\binom{d-1}{k-1}/(2k)}.
\]
\end{corollary}

\begin{proof}
Let $\cH:=\binom{[d]}{k}$ be the complete pattern, and take $\cF$ and $A_1,\ldots,A_d$ from \cref{lem:planting-hypergraphs} with $\mu:=\eps\delta$. Then $\mu+\delta=\delta(1+\eps)<2\delta<1$, and since $\eps\delta (\mu+\delta)^{M-1}\leq\eps\delta\leq(\eps\delta)^{1/(k-1)}$, each planted set has measure
\[
    \alpha=\frac{\eps\delta (\mu+\delta)^{M-1}}{64k}.
\]
Every $k$-set contains at least $k-1$ indices from $[d-1]$, so on the event $\cE:=\{v_i\in A_i\text{ for every }i\leq d-1\}$ every face $v_I$, $I\in\cH$, is forced into $\cF$. In particular
\[
    n_{\cF}(\cH)\geq\Pr(\cE)=\alpha^{d-1}.
\]
On the other hand, every $\mu(\cF_I)$ is $\mu+o_n(1)$, so $\prod_{I\in\cH}(\mu(\cF_I)+\delta)=(\mu+\delta+o_n(1))^{\binom{d}{k}}$. Applying the assumed counting bound and letting $n\to\infty$ gives $\alpha^{d-1}\leq 2(\mu+\delta)^{\binom{d}{k}}$, which rearranges to the claimed bound.
\end{proof}

\begin{remark}\label{rem:hypergraph-product-gap}
As in the graph case, \cref{thm:prod-thm-hypergraphs} gives a matching upper bound up to the constant in the exponent. For each $t\in[d]$, the number of $k$-sets in which $t$ is one of the two largest elements is
\[
    m_t=\binom{t-1}{k-1}+(d-t)\binom{t-1}{k-2}\leq\binom{d-1}{k-1}.
\]
Since every factor $\mu(\cF_I)+\delta$ is at least $\delta$, the right-hand side of~\eqref{eq:eps-assumption-hypergraph} is always at least $\frac{\eta}{d^2}\delta^{\binom{d-1}{k-1}}$, so \cref{thm:prod-thm-hypergraphs} with $\eta=\ln 2$ gives the hypothesis of \cref{thm:hypergraph-star-obstruction} whenever $\eps\leq\frac{\ln 2}{d^2}\delta^{\binom{d-1}{k-1}}$. In other words, a counting lemma holding uniformly over all densities requires, and is achieved by, $\eps=\delta^{\Theta_k\left(\binom{d-1}{k-1}\right)}=\exp(-\Theta_k(d^{k-1}))$. Unlike the graph case, the two exponents differ by a factor of order $k$: since a face is only forced once $k-1$ of its vertices are planted, the cheapest event forcing the complete pattern involves $d-1$ planted vertices, each of which only pays for about $\frac{1}{k}\binom{d-1}{k-1}$ faces. It remains a natural open question to close this gap.
\end{remark}

We finally show that the same hypergraph $\cF$ also obstructs $\exp(-\Theta(\binom{d}{k}))$ concentration.

\begin{corollary}[Exponential smallness of $\eps$ is necessary for hypergraph concentration]
Fix $k\geq 3$ and $c,\delta,\tau>0$ with $2\delta+\tau<1$. For every large enough $d$, if every $(\eps,\delta)$-pseudorandom $\cF\seq X(k)$ satisfies
\begin{equation*}
    \Pr_{v\sim V_{[d]}}\!\left[\frac{1}{\binom{d}{k}}\#\left\{I\in\tbinom{[d]}{k}:v_I\in\cF\right\}\geq\mu(\cF)+\delta+\tau\right]
    \leq\exp\left(-c\binom{d}{k}\right),
\end{equation*}
then
\[
    \eps\leq\frac{64k}{\delta}\exp\left(-\frac{c}{2k}\binom{d-1}{k-1}\right).
\]
\end{corollary}

\begin{proof}
Take $\cF$ and $A_1,\ldots,A_d$ from \cref{lem:planting-hypergraphs} with $\mu:=\eps\delta$, so that, as in the proof of \cref{thm:hypergraph-star-obstruction}, $(\mu+\delta)=\delta(1+\eps)$ and each planted set has measure $\alpha=\eps\delta (\mu+\delta)^{M-1}/(64k)$. On the event $\cE:=\{v_i\in A_i\text{ for every }i\leq d-1\}$, every face $v_I$ is forced into $\cF$, so
\[
    \frac{1}{\binom{d}{k}}\#\left\{I\in\tbinom{[d]}{k}:v_I\in\cF\right\}=1>\mu+\delta+\tau,
\]
Since $\mu(\cF)=\mu+o_n(1)$, for all sufficiently large $n$ the event $\cE$ therefore implies the deviation event in the assumed concentration bound. On the other hand, the $v_i$ are independent, so $\Pr(\cE)=\alpha^{d-1}$, and the assumed concentration bound gives
\[
    \log\frac{1}{\alpha}\geq\frac{c}{d-1}\binom{d}{k}\geq\frac{c}{k}\binom{d-1}{k-1}.
\]
It remains to unpack $\alpha$. We have $\log\frac{1}{\alpha}=\log\frac{1}{\eps}+\log\frac{64k}{\delta}+(M-1)\log\frac{1}{\mu+\delta}$, where $M-1<\frac{k-1}{d-1}\binom{d-1}{k-1}$. For large enough $d$, the last term is at most $\frac{c}{2k}\binom{d-1}{k-1}$, and rearranging gives the claimed bound.
\end{proof}

\subsection{Necessity of controlling link intersections}
\label{sec:link-intersection-lower-bound}

We now move to showing the qualitative necessity of link-intersections: bounding the pseudorandom behavior of singular co-dimension two links does not suffice for a counting lemma.
Our example, as sketched in the proof overview, is (the complement of) a random $\F_2$-coboundary: we assign an independent random bit to every $(k-1)$-face, and include a $k$-face in $\cF$ exactly when the bits on its $k$ boundary faces sum to zero. Two features make this the right example. First, membership of every $k$-face is decided by data on level $k-1$, so whether a random $v$ is homomorphic to the complete pattern is governed by only $\binom{d-1}{k-1}$ independent bits rather than the $\binom{d}{k}$ predicted by the counting lemma. Second, conditioning on a few vertices leaves so much fresh randomness that every intersection of at most $k-2$ links is a genuinely random bipartite graph. The hidden structure only surfaces once $k-1$ links are intersected, at which point the linear constraints they impose become dependent.

\begin{theorem}[Link-intersection obstruction]
\label{thm:link-intersection-obstruction}
Fix $k\geq 3$, $d\geq k+1$, and $\eps,\xi>0$. For infinitely many $n \in \mathbb{N}$, there is a sub-hypergraph $\cF\seq X(k)$ of the complete $d$-partite complex with $|V_1|=\cdots=|V_d|=n$ such that the following hold.
\begin{enumerate}
\item \emph{Every component has density close to $1/2$:} $\left|\mu(\cF_K)-\frac12\right|\leq\xi$ for every $K\in\binom{[d]}{k}$.
\item \emph{Every link intersection has the correct global density:} for every $I=\{i_1,i_2\}\in\binom{[d]}{2}$, writing $I':=[d]\setminus I$, every $v_{I'}\in V_{I'}$, and every $\cT\seq\binom{I'}{k-2}$,
\begin{equation}
    \left|\frac{|G^{\cT}_I(v_{I'})|}{|V_{i_1}||V_{i_2}|}-2^{-|\cT|}\right|\leq\xi.
    \label{eq:global-link-intersection-density}
\end{equation}
\item \emph{Intersections of at most $k-2$ links are pseudorandom:} if $|\cT|\leq k-2$, then for every $A_1\seq V_{i_1}$, $A_2\seq V_{i_2}$ with $|A_1|,|A_2|\geq\eps n$,
\begin{equation}
    \left|\frac{|G^{\cT}_I(v_{I'})\cap(A_1\times A_2)|}{|A_1||A_2|}-2^{-|\cT|}\right|\leq\xi.
    \label{eq:small-link-intersection}
\end{equation}
\item \emph{Some intersection of $k-1$ links has a density bump:} there are $I=\{i_1,i_2\}$, $v_{I'}$, a family $\cT\seq\binom{I'}{k-2}$ with $|\cT|=k-1$, and sets $A_j\seq V_{i_j}$ with $\left||A_j|/n-\frac12\right|\leq\xi$, such that
\begin{equation}
    \frac{|G^{\cT}_I(v_{I'})\cap(A_1\times A_2)|}{|A_1||A_2|}\geq 2^{-(k-2)}-\xi,
    \label{eq:link-intersection-bump}
\end{equation}
roughly twice the random benchmark $2^{-(k-1)}$.
\item \emph{The pattern $\cH={[d] \choose k}$ occurs too often:}
\begin{equation}
    n_{\cF}\left(\binom{[d]}{k}\right)\geq\frac12\,2^{-\binom{d-1}{k-1}}.
    \label{eq:coboundary-clique-lower-bound}
\end{equation}
\end{enumerate}
\end{theorem}

In words, from the point of view of any intersection of at most $k-2$ links, $\cF$ is indistinguishable from a random hypergraph of density $1/2$, yet a random $v$ is homomorphic to $\binom{[d]}{k}$ with probability about $2^{-\binom{d-1}{k-1}}$, rather than the $2^{-\binom{d}{k}}$ that the counting lemma would predict.

\begin{proof}
\leavevmode
\paragraph{Construction.}
For every $J\in\binom{[d]}{k-1}$, choose an independent uniformly random function $g_J:V_J\to\F_2$, and for every $K\in\binom{[d]}{k}$ let $\cF_K$ consist of all $v_K\in V_K$ with
\begin{equation}
    \sum_{J\in\binom{K}{k-1}}g_J(v_J)=0,
    \label{eq:coboundary-construction}
\end{equation}
where the sum is taken over $\mathbb{F}_2$. We will show by the probabilistic method there exists a choice of $g_J$ satisfying all the desired properties.

\paragraph{The complete pattern (item 5).}
Let's start by showing that with good probability over the choice of $g$, this construction indeed has too many copies of the complete pattern $\cH={[d] \choose k}$. In particular, we will argue the \textit{expected} fraction of homomorphic tuples over the choices of $g$ is exactly
\[
\mathbb{E}[n_{\cF}(\cH)] = 2^{-{d-1 \choose k-1}}
\]
This suffices, as we will show Items (1-4) occur with probability $1-o_n(1)$. Writing the indicator that these events occur as $1_E$, we therefore have for large enough $n$ that
\[
\mathbb{E}[n_{\cF}(\cH)1_E] \geq  2^{-{d-1 \choose k-1}} - o_n(1) \geq \frac{1}{2}2^{-{d-1 \choose k-1}},
\]
so by averaging there exists a choice of $g$ satisfying all the desired properties.

To compute the expected value, observe by linearity of expectation it is enough to compute the probability a fixed $v \in V_{[d]}$ is homomorphic to $\cH$. The bits $g_J(v_J)$, $J\in\binom{[d]}{k-1}$, are independent and uniform, and $v$ is homomorphic to $\binom{[d]}{k}$ exactly when they satisfy the homogeneous linear system
\begin{equation}
    \sum_{J\in\binom{K}{k-1}}g_J(v_J)=0,\qquad K\in\binom{[d]}{k}.
    \label{eq:coboundary-clique-system}
\end{equation}
We claim this system has rank exactly $\binom{d-1}{k-1}$, so a random choice of $g$ satisfies the equations with probability exactly $2^{-\binom{d-1}{k-1}}$ as desired. To see this, observe that the equations indexed by $K\ni d$ are independent, since among them the variable indexed by $K\setminus\{d\}$ appears only in the equation for $K$. On the other hand, if $K\not\ni d$, its equation is the sum of the equations indexed by $(K\setminus\{j\})\cup\{d\}$ over $j\in K$: each variable $K\setminus\{j\}$ appears once in this sum, and each variable $J'\cup\{d\}$ with $J'\subset K$ of size $k-2$ appears exactly twice.

\paragraph{The link intersection graph.}

Toward analyzing Items (1-4), we take a look at the structure of link intersections. In particular, the key insight is that every link intersection of $\cF$ is a random graph supported on a union of rectangles, whose structure is governed by a small linear system.

Fix $I=\{i_1,i_2\}$, $I'=[d] \setminus I$, $v_{I'}$, and $\cT\seq\binom{I'}{k-2}$. For a $k$-set $I\cup T$ with $T\in\cT$, the sub-faces in the sum in~\eqref{eq:coboundary-construction} are of three types: $T\cup\{i_1\}$ and $T\cup\{i_2\}$, which depend on only one of the two free coordinates, and $I\cup S$ for $S\subset T$ of size $k-3$, which depend on both. Accordingly, for $x\in V_{i_1}$, $y\in V_{i_2}$ write
\[
\begin{split}
    u_T(x)&:=g_{T\cup\{i_1\}}(v_T,x),\qquad
    w_T(y):=g_{T\cup\{i_2\}}(v_T,y)\qquad(T\in\cT),\\
    h_S(x,y)&:=g_{I\cup S}(x,y,v_S)\qquad\qquad\qquad\qquad\qquad\ \ \left(S\in\tbinom{I'}{k-3}\right),
\end{split}
\]
so that $(x,y)\in G^{\cT}_I(v_{I'})$ if and only if, for every $T\in\cT$,
\begin{equation}
    u_T(x)+w_T(y)+\sum_{\substack{S\in\binom{I'}{k-3}\\S\subset T}}h_S(x,y)=0.
    \label{eq:coboundary-link-equation}
\end{equation}
Let $D_{\cT}$ be the $\F_2$-matrix with rows indexed by $T\in\cT$, columns indexed by $S\in\binom{I'}{k-3}$, and entries $(D_{\cT})_{T,S}=\mathbf 1[S\subset T]$. Writing $U(x):=(u_T(x))_{T\in\cT}$ and $W(y):=(w_T(y))_{T\in\cT}$, we see a pair $(x,y)$ is in the link intersection exactly when
\begin{equation}
    D_{\cT}h(x,y)=U(x)+W(y).
    \label{eq:coboundary-link-system}
\end{equation}
Let $r:=\rank_{\F_2}D_{\cT}$, $c:=|\cT|-r$ be the dimension of the cokernel, and let $\pi:\F_2^{\cT}\to\F_2^{\cT}/\operatorname{im}(D_{\cT})$ be the quotient map onto a space of size $2^c$. The system~\eqref{eq:coboundary-link-system} is solvable exactly when $U(x)+W(y)\in\operatorname{im}(D_{\cT})$, i.e., when $x$ and $y$ carry the same \emph{label} $\pi(U(x))=\pi(W(y))$; we call such pairs \emph{compatible}. Conditioned on the $U(x)$ and $W(y)$, the vectors $h(x,y)$ are independent and uniform across pairs, so each compatible pair is an edge independently with probability $2^{-r}$, and no other pair is an edge.

Equivalently, the link intersection graph is given by partitioning sides $V_{i_1}$ and $V_{i_2}$ into $2^c$ parts by their corresponding label $\pi(U(x))$ and $\pi(W(y))$, and placing between every two corresponding parts with the same label a random graph of density $2^{-r}$. The labels $\pi(U(x))$ are independent and uniform across $x\in V_{i_1}$, and likewise for $\pi(W(y))$ and $y \in V_{i_2}$.

\paragraph{Global densities (items 1 and 2).}
With probability $1-o_n(1)$, each of the $2^c$ labels occurs on a $(2^{-c}+o_n(1))$-fraction of each part, so a $(2^{-c}+o_n(1))$-fraction of all pairs are compatible, and Hoeffding's inequality gives
\[
    \frac{|G^{\cT}_I(v_{I'})|}{|V_{i_1}||V_{i_2}|}=2^{-c}\cdot2^{-r}+o_n(1)=2^{-|\cT|}+o_n(1).
\]
A union bound over all $I$, $v_{I'}$, and $\cT$ proves~\eqref{eq:global-link-intersection-density}. Taking $|\cT|=1$ and averaging over the conditioning tuple also gives $\mu(\cF_K)=\frac12+o_n(1)$ for every $K$, which is item~1.

\paragraph{Intersections of $(k-2)$ links are pseudorandom (item 3).}
We claim that any nonzero dependence among the rows of $D_{\cT}$ involves at least $k-1$ rows. Indeed, suppose a nonempty collection $\mathcal C$ of rows sums to zero, and fix $T\in\mathcal C$. For each $t\in T$, the column $T\setminus\{t\}$ is nonzero in row $T$, so it must be nonzero in some other row $T_t\in\mathcal C$. These $k-2$ rows are distinct, since a $(k-2)$-set other than $T$ cannot contain two distinct $(k-3)$-subsets of $T$. Hence $|\mathcal C|\geq k-1$.

Consequently, if $|\cT|\leq k-2$, then $D_{\cT}$ has full row rank, so $c=0$ and every pair is compatible. Conditioned on $U$ and $W$, the graph $G^{\cT}_I(v_{I'})$ is then simply a random bipartite graph of density $2^{-|\cT|}$, and Hoeffding's inequality together with a union bound over the at most $4^n$ rectangles and over $I$, $v_{I'}$, and $\cT$ proves~\eqref{eq:small-link-intersection} with probability $1-o_n(1)$.

\paragraph{Density bumps on $(k-1)$-wise intersection (item 4).}
The rank bound above is tight. Fix $I$ and a set $Q\seq I'$ of size $k-1$, and take $\cT:=\binom{Q}{k-2}$. Every $(k-3)$-subset of $Q$ lies in exactly two members of $\cT$, so the $k-1$ rows of $D_{\cT}$ sum to zero, while by the previous paragraph every proper subcollection is independent. Thus $r=k-2$ and $c=1$, and the label of a vector $z\in\F_2^{\cT}$ is simply the parity $\sum_{T\in\cT}z_T$. Define the two label classes
\[
    A_1:=\left\{x\in V_{i_1}:\sum_{T\in\cT}u_T(x)=0\right\},
    \qquad
    A_2:=\left\{y\in V_{i_2}:\sum_{T\in\cT}w_T(y)=0\right\}.
\]
Since the two defining functions are independent and uniformly random, $|A_j|=(\frac12+o_n(1))n$. Every pair in $A_1\times A_2$ is compatible, so $G^{\cT}_I(v_{I'})$ has density $2^{-r}=2^{-(k-2)}$ on this rectangle up to $o_n(1)$, which proves~\eqref{eq:link-intersection-bump} with probability $1-o_n(1)$ by Hoeffding's inequality.

\end{proof}

\Cref{thm:link-intersection-obstruction} shows that one cannot weaken \cref{def:pseudorandom-hypergraph} to intersections of at most $k-2$ links. Taking $\xi$ sufficiently small, items~1 and~3 show that the sub-hypergraph of \cref{thm:link-intersection-obstruction} satisfies the inequality of \cref{def:pseudorandom-hypergraph} for every family with $|\cT|\leq k-2$. On the other hand any $v$ homomorphic to $\binom{[d]}{k}$ has every $v_I$ in $\cF$, so taking $\delta,\xi<1/4$ in item~1 gives
\[
    \Pr_{v\sim V_{[d]}}\left[\frac{1}{\binom{d}{k}}\#\left\{I\in\tbinom{[d]}{k}:v_I\in\cF\right\}\geq\mu(\cF)+\frac14\right]
    \geq\frac12\,2^{-\binom{d-1}{k-1}}
    =\exp\bigl(-\Theta_k(d^{k-1})\bigr),
\]
far larger than the $\exp(-\Omega(\binom{d}{k}))$ tail of \cref{cor:concentration-pseudorandom-hypergraphs}. Thus neither the counting lemma nor binomial-scale concentration follows from pseudorandomness of individual codimension-two links, or even of all intersections of at most $k-2$ links.

\section{Concentration in Local-Spectral Containers}\label{sec:containers}

In the previous sections, we studied the setting in which the vertices $(v_1,\ldots,v_d)$ were drawn independently from the product space $\bigtimes V_i$. It is natural, and indeed in many applications necessary, to ask whether one can prove analogous counting and concentration statements when $v$ is instead drawn from a smaller `container' $X \subset \bigtimes_{i\in[d]} V_i$, i.e., even when the $v_i$ may be highly correlated. In this section, we argue that our main result may in fact be generalized to the substantially broader class of strong \textit{$\lambda$-products}, a standard variant of spectral high dimensional expanders. We recall the definition here for convenience.

\begin{definition}[$\lambda$-Product]
    A $d$-dimensional, $d$-partite complex $X$ is a $\lambda$-product if for every $\{i,j\} \in \binom{[d]}{2}$, every $S\seq[d] \setminus \{i,j\}$, and every $s \in X[S]$, the (weighted) graph $X_{s}[i,j]$ is a $\lambda$-spectral expander.
\end{definition}
We remark that technically our argument does not require that all links expand -- it suffices that there is some ordering of the parts such that all $X_s[i,j]$ expand where $\mathrm{col}(s)=[i-1]$, i.e., we only need the bipartite components of every valid prefix to expand.

To start, we need an appropriate generalization of our notion of hypergraph pseudorandomness with respect to a given container $X$. Let the neighborhoods $N_I$, $\cH$-homomorphic neighborhoods $N^\cH_I$, and link intersection graphs $G_I^{\cT}$ be defined as in \Cref{sec:prelims,sec:pseudorandom-hypergraphs}, and recall from \Cref{sec:prelims} that the density of the sub-hypergraph $\mathcal{F}$ on a particular color $S \in \binom{[d]}{k}$ is measured with respect to the projection $X[S]$:
\[
\mu(\cF_S) = \Pr_{s \sim X[S]}[s \in \cF].
\]
We call a $\cF \subset X(k)$ pseudorandom with respect to $X$ if it satisfies the same conditional pseudorandom guarantees as \Cref{def:pseudorandom-hypergraph} measured with respect to the appropriate prefix conditional distributions in $X$.

\begin{definition}[Pseudorandomness relative to a container]\label{def:container-pseudorandom}
Let $\eps,\delta\in(0,1)$.  We say that
$\cF\subseteq X(k)$ is $(\eps,\delta)$-pseudorandom relative to $X$ if
the following holds.  Fix a valid prefix $v_{<i}$, indices
$i<j$, a family $\cT\subseteq\binom{[i-1]}{k-2}$, and sets
$A_i\subseteq X_{v_{<i}}[i]$, $A_j\subseteq X_{v_{<i}}[j]$ with
\[
\Pr[A_i~|~v_{<i}],\Pr[A_j~|~v_{<i}]\geq\eps.
\]
Whenever $\Pr[A_i\times A_j~|~v_{<i}]>0$, we require
\begin{equation}\label{eq:conditional-link-pr-hdx}
\frac{\Pr\left[G^\cT_{\{i,j\}}(v_{<i})\cap(A_i\times A_j)~\Big |~ v_{<i}\right]}
{\Pr[A_i\times A_j~|~v_{<i}]}
\leq
\left(\prod_{T\in\cT}
\min\{\mu(\cF_{T\cup\{i,j\}})+\delta,1\}\right).
\end{equation}
\end{definition}
Note when the $v_i$ are independent, this indeed specializes back to \Cref{def:pseudorandom-hypergraph}.

For a pattern hypergraph $\cH\subseteq\binom{[d]}k$, let
$\cT_{i,j}$ and $p_{i,j}$ be as in
\eqref{eq:pij-def}. We may now state the most general version of our main result.

\begin{theorem}[Counting inside a $\lambda$-product]\label{thm:container-counting}
Let $2\leq k\leq d$, and let $X$ be a $d$-dimensional, $d$-partite $\lambda$-product.
Suppose that
$\cF\subseteq X(k)$ is $(\eps,\delta)$-pseudorandom relative to $X$.
Then for any pattern hypergraph $\cH\subseteq\binom{[d]}k$ and $\eta\in(0,1]$
\[
\Pr_{v\sim X(d)}[v\text{ is homomorphic to }\cH]\leq e^\eta \prod_{I\in\cH}(\mu(\cF_I)+\delta)
\]
so long as
\begin{equation}\label{eq:container-counting-parameters}
\eps\leq\frac{\eta}{4d^2}\min_{t\in[d]}
\left(\prod_{i<t}p_{i,t}\prod_{t<j}p_{t,j}\right),
\qquad
\lambda\leq\frac{\eta^{3/2}}{4d^3}\varepsilon \prod_{I\in\cH}\min\{1,\mu(\cF_I)+\delta\}.
\end{equation}
\end{theorem}
As in the previous section, as an immediate corollary we get the following concentration bound for pseudorandom hypergraphs. As with \cref{cor:concentration-pseudorandom-hypergraphs}, we can
combine \cref{fact:conc-hitting-set,thm:container-counting} to obtain
a concentration statement for $\lambda$-products:

\begin{corollary}
\label{cor:concentration-pseudorandom-hypergraphs-container}
Let $2\leq k\leq d$, let $X$ be a $d$-dimensional, $d$-partite
$\lambda$-product, and let $\cF\subseteq X(k)$ be
$(\eps,\delta)$-pseudorandom relative to $X$. Assume for simplicity that $\max_{I\in\binom{[d]}{k}}\mu(\cF_I)\leq 1-\delta$. Suppose for some $\eta\in(0,1]$ that
\begin{align}
\eps
&\leq
\frac{\eta}{4d^2}
\min_{t\in[d]}
\prod_{\substack{
I\in\binom{[d]}{k}\\
t\text{ is the largest or second-largest element of }I
}}
\bigl(\mu(\cF_I)+\delta\bigr),
\\
\lambda
&\leq
\frac{\eta^{3/2}}{4d^3}\eps
\prod_{I\in\binom{[d]}{k}}
\bigl(\mu(\cF_I)+\delta\bigr).
\end{align}
Write
\[
\mu:=\E_{I\sim\binom{[d]}{k}}\mu(\cF_I).
\]
Then, for any $\tau>0$,
\[
\Pr_{v\sim X(d)}
\left[
\#\left\{
I\in\binom{[d]}{k}:v_I\in\cF
\right\}
\geq
(\mu+\delta+\tau)\binom{d}{k}
\right]
\leq
e^\eta
\exp\left(
-2\tau^2\binom{d}{k}
\right).
\]
\end{corollary}
\begin{remark}
    As before, we can remove the condition $\max_{I\in\binom{[d]}{k}}\mu(\cF_I)\leq 1 -\delta$ by replacing $\mu(\cF_I)$ with $\bar{\mu(\cF_I)}:= \min\{\mu(\cF_I) + \delta, 1\} - \delta$ everywhere.
\end{remark}

We start with an overview of the changes required in the $\lambda$-product setting. The main use of independence in the proof of \Cref{thm:prod-thm-hypergraphs} actually lies in the fact that as we sample $v_t$, the measure of the neighborhood $N^\cH_j(v_{<t})$ at later indices $j > t$ remains the same. This ensures we can sequentially compute the size of the neighborhood $N^\cH_j$ and gain the appropriate factor upon eventually sampling $v_j$. In the $\lambda$-product setting, the possible choices of $v_j$ may be extremely correlated with $v_{t}$, and therefore there is danger that upon sampling $v_t$, we drastically increase the probability that $v_j$ later lands in its neighborhood. The key is to argue these correlations may be controlled by local expansion of the links, and can't be too large except with small probability.

Toward this end, we'll need to slightly generalize the various quantities we tracked in the product case, and understand how they change under conditioning. For indices $t < j \in [d]$, recall that the set of $v_j \in V_j$ which keep $(v_{<t}, v_j)$ a partial embedding (given that $v_{<t}$ is one) is exactly the $\cH$-homomorphic neighborhood $N^\cH_j(v_{ < t})$. We now need to track the probability of this neighborhood under the conditional distribution of the prefix $v_{\leq t}$. In particular, we will track for each $t<j \in [d]$ quantities:
\begin{align*}
r^{v_{<t}}_{t,j}(v_t)&:=\Pr[v_j \in N^\cH_j(v_{< t})\mid v_{\leq t}]\\
q^{v_{<t}}_{t,j}(v_t)&:=\Pr[v_j\in N^\cH_j(v_{\leq t})
\mid v_{\leq t}]
\end{align*}
where $r^{v_{<t}}_{t,j}(v_t)$ measures the effect of $v_t$ on the measure of the (color $j$) neighborhood $N^\cH_j(v_{<t})$ from step $t-1$, $q^{v_{<t}}_{t,j}$ measures the effect of $v_t$ after further restricting to the new neighborhood $N^\cH_j(v_{\leq t})$ at step $t$, and
\[
q^{v_{<t-1}}_{t-1,t}(v_{t-1}) =\Pr[v_t\in  N^\cH_t(v_{<t})
\mid v_{< t}]
\]
is exactly the probability that $v_t$ lands in its neighborhood when we draw $v_t$ conditioned on $v_{<t}$. Thus our eventual goal is to show that $q_{j-1,j}$ is appropriately small for every $j$ outside a set of bad events.

There are two main reasons $q_{j-1,j}$ may be large. First, and the main divergence from the product case, for some $t < j$ we may have drawn some $v_t$ which over-samples the neighborhood from the previous iteration, i.e., which significantly increases the measure of $N^\cH_j(v_{<t})$. Second, as in the product proof, we may have selected some $v_t$ which fails pseudorandomness, causing the neighborhood to fail to shrink appropriately upon intersecting with the constraints from the pattern hyperedges of $\cH$ containing $t$.

We now formalize these bad events. First, we look at those which substantially increase the weight of the previous iteration's neighborhood:
\[
\operatorname{Bad}^2_{t,j}:=\left\{v_t:r_{t,j}(v_t)>\left(1+\frac{\eta}{4d^2}\right)\max\left\{\eps,\Pr[v_j \in N^\cH_j(v_{<t}) ~ | ~v_{<t}]\right\}\right\}.
\]
Second, we look at those $v_t$ for which the neighborhood does not shrink sufficiently when intersecting with the new link intersection graph $G^{\cT_{t,j}}_{\{t,j\}}(v_{<t})$ at step $t$:
\[
\operatorname{Bad}^1_{t,j}:=
\begin{cases}
\{v_t:q_{t,j}(v_t)>p_{t,j}r_{t,j}(v_t)\,\},& \Pr[v_j \in N^\cH_j(v_{<t})~|~v_{<t}]\geq\eps,\\
\emptyset,& \text{otherwise}.
\end{cases}
\]
So long as we avoid these bad events, the proof we had in the product case should go through. In particular, by definition these give the recursive relations on the measure of the neighborhoods:
\begin{align}
q_{t,j}(v_t)&\leq\left(1+\frac{\eta}{4d^2}\right)\max\{\eps,q_{t-1,j}\}
&&\text{for }v_t\notin \mathrm{Bad}_{t,j}^2,\label{eq:container-ambient-q-step}\\
q_{t,j}(v_t)&\leq\left(1+\frac{\eta}{4d^2}\right)\max\{\eps,p_{t,j}q_{t-1,j}\}
&&\text{for }v_t\notin \mathrm{Bad}_{t,j}^1 \cup \mathrm{Bad}_{t,j}^2.
\label{eq:container-good-step}
\end{align}
Thus unless we hit the error cap $\varepsilon$ or some unlikely bad event occurs, in each good step not in $\operatorname{B}$ the measure of the neighborhood at $j$ shrinks by a factor of $(1+\frac{\eta}{4d^2})p_{t,j}$, and shrinks by $\varepsilon$ for each $t \in B$, giving the final $e^\eta\prod_{i < j}p_{i,j} \leq e^\eta\prod_{I \in \cH}(\mu(\cF_I)+\delta)$ for small enough $\varepsilon$. We proceed with the formal details.

\begin{proof}[Proof of \Cref{thm:container-counting}]
As in the proof of \Cref{thm:prod-thm-hypergraphs}, we draw the tuple $(v_1,\ldots,v_d)$ in order with $v_t$ now sampled from the appropriate conditional distribution on $v_{<t}$. Consider the analog bad events to the proof of \Cref{thm:prod-thm-hypergraphs}:

\[
\operatorname{Bad}^1_t(v_{\leq t}) :=\left\{j>t: v_t \in \operatorname{Bad}^1_{t,j} \right\},
\qquad
\operatorname{B}(v):=\{t:\operatorname{Bad}^1_t(v_{\leq t})\neq\emptyset\}.
\]
as well as the new bad events corresponding to over-sampling the neighborhoods
\[
\operatorname{Bad}_t^2(v_{\leq t}) \coloneqq \{i<t:  v_i \in \operatorname{Bad}^2_{i,t}\}, \quad \operatorname{Bad}_2\coloneqq \{v \in X(d): \exists t, \operatorname{Bad}_t^2(v_{\leq t}) \neq \emptyset \}
\]
We first argue these bad events are indeed rare.
\paragraph{Analog of \Cref{claim:no-bad-index-hypergraph}}

Our first step is to upper bound the probability of these bad events. In particular we claim the following analog of \Cref{claim:no-bad-index-hypergraph}:

\begin{claim}\label{claim:no-bad-index-hypergraph-container}
    For $X, \cF$ as in the statement:
    \begin{enumerate}[(1)]
        \item For any $t\geq 1$ and valid $v_{< t}$: $\Pr_{v}[\operatorname{Bad}^1_t(v_{\leq t}) \neq \emptyset ~ | ~v_{<t}]\leq\eps d$, and
        \item $\Pr_v[\operatorname{Bad}_2] \leq \binom{d}{2}\frac{16d^4}{\eta^2\varepsilon}\lambda^2 \leq \frac{\eta}{2}\prod\limits_{I \in \cH}(\mu(\cF_I) + \delta)$
    \end{enumerate}
\end{claim}
We defer the proof and for the moment simply note that the second item follows essentially immediately from the fact that the $X_{v_{<t}}[t,j]$ is a $\lambda$-expander (and therefore a `sampler' graph), while the first follows from the same pseudorandomness argument as in the product setting.

\paragraph{Analog of \Cref{claim:embedding-bound-hypergraph}}

Our second step is to argue that outside the set $\operatorname{B}$ of bad indices, the measure of the neighborhood $N^\cH_t(v_{<t})$ is upper bounded by the appropriate product of densities of $\cF$.
\begin{claim}\label{claim:embedding-bound-hypergraph-container}
Fix any $t\geq 1$ and valid
$v_{<t}\in X[[t-1]]$. Suppose that
\[
v_i\notin\operatorname{Bad}^2_{i,t}
\qquad\text{for every }i<t,
\]
and write
\[
I(v_{<t}):=
\{i\in[t-1]:\operatorname{Bad}^1_i(v_{\leq i})=\emptyset\} = [t-1] \setminus \operatorname{B}(v)
\]
Then
\[
\Pr_v[v_t\in N^\cH_t(v_{<t})\mid v_{<t}]
\leq
(1+\frac{\eta}{4d^2})^{t-1}
\max\left\{\eps,\prod_{i\in I(v_{<t})}p_{i,t}\right\}
\leq
(1+\frac{\eta}{4d^2})^{t-1}
\prod_{i\in I(v_{<t})}p_{i,t}.
\]
\end{claim}
We defer the proof, which is analogous to the product case using \Cref{eq:container-ambient-q-step} and \Cref{eq:container-good-step}.

\paragraph{Completing the Proof}

Let's complete the proof assuming these claims. Fix a potential $\operatorname{B} \subseteq[d]$. Analogous to the proof of \Cref{thm:prod-thm-hypergraphs}, for $t\in[d]$ define
\[
\cA_t^B:=
\{v_t\in N^\cH_t(v_{<t})\}
\cap \overline{\operatorname{Bad}_t^2}
\cap
\begin{cases}
\{\operatorname{Bad}^1_t(v_{\leq t})\neq\emptyset\},
& t\in B,\\
\{\operatorname{Bad}^1_t(v_{\leq t})=\emptyset\},
& t\notin B,
\end{cases}
\qquad
\cG_t^B:=\bigcap_{i\in[t]}\cA_i^B,
\]
Then
\[
\cG_d^B
=
\{v\text{ is homomorphic to }\cH\}
\cap\{B(v)=B\}\cap \overline{\operatorname{Bad}_2}.
\]
Finally, define
\[
\alpha_t^B:=
\begin{cases}
d\eps,&t\in B,\\[2mm]
(1+\frac{\eta}{4d^2})^{t-1}
\displaystyle\prod_{i\in[t-1]\setminus B}p_{i,t},
&t\notin B.
\end{cases}
\]
Then in direct analogy with
\eqref{eq:gb-prob-bound-hypergraph} we have
\begin{equation}\label{eq:gb-prob-bound-hypergraph-container}
\Pr(\cA_t^B\mid\cG_{t-1}^B)\leq\alpha_t^B
\end{equation}
and the proof essentially follows as in the product case. In particular, iterating the product we get
\[
\Pr(\cG_d^B)
\leq
(1+\frac{\eta}{4d^2})^{\binom d2}
\left(\frac{\eta}{4d}\right)^{|B|}\prod_{I \in \cH}(\mu(\cF_I)+\delta).
\]
Summing over $B\subseteq[d]$ yields
\begin{align*}
\Pr[v\text{ is homomorphic to }\cH, \overline{\operatorname{Bad}_2}]
&=\sum_{B\subseteq[d]}\Pr(\cG_d^B)\\
&\leq
(1+\frac{\eta}{4d^2})^{\binom d2}
\left(1+\frac{\eta}{4d}\right)^d\prod_{I \in \cH}(\mu(\cF_I)+\delta)\\
&\leq
\exp\left(\frac{\eta}{4d^2}\binom d2+\frac{\eta}{4}\right)\prod_{I \in \cH}(\mu(\cF_I)+\delta)\\
&\leq e^{\eta/2}\prod_{I \in \cH}(\mu(\cF_I)+\delta).
\end{align*}
Finally since by \Cref{claim:no-bad-index-hypergraph-container} $\Pr(\operatorname{Bad_2}) \leq \frac{\eta}{2}\prod_{I \in \cH}(\mu(\cF_I)+\delta)$, we get in total
\[
\Pr[v\text{ is homomorphic to }\cH]
\leq e^\eta \prod_{I \in \cH}(\mu(\cF_I)+\delta),
\]
as desired.
\end{proof}

\paragraph{Proof of Claims}

It is left to prove the two claims.
\begin{proof}[Proof of \Cref{claim:no-bad-index-hypergraph-container}]
Let $\gamma \coloneqq \frac{\eta}{4d^2}$. It suffices to prove the following two upper bounds on the probability of our individual bad events:
\begin{enumerate}[(1)]
    \item $\Pr_{v_t}[v_t \in \operatorname{Bad}^2_{t,j}~|~v_{<t}]\leq\frac{16d^4}{\eta^2\eps}\lambda^2$
    \item $\Pr_{v_t}[v_t \in \operatorname{Bad}^1_{t,j}~|~v_{<t}]\leq \eps$
\end{enumerate}
    The claim then follows from union bounding over the ${d \choose 2}$ events $\operatorname{Bad}_{t,j}^2$ and $d$ events $\operatorname{Bad}_{t,j}^1$  respectively.

The latter item follows exactly as in the proof of \Cref{claim:no-bad-index-hypergraph}, applying pseudorandomness with the appropriate conditioning. The former follows from the standard fact that any bipartite $\lambda$-expander $G=(L,R,E)$ satisfies that for any subset $S \subset R$ of measure at least $\varepsilon$:
\[
\Pr_{v \in L}(|\mu(S~|~v) - \mu(S)| > \gamma\mu(S)) \leq \frac{\lambda^2}{\gamma^2\varepsilon},
\]
where $\mu(S~|~v)$ is the fraction of neighbors of $v$ in $S$. Applying this to the neighborhood $N^\cH_j(v_{<t})$ inside the bipartite link $X_{v_{<t}}[t,j]$ proves the claim when this set has measure at least $\varepsilon$. Otherwise, writing its measure as $m<\varepsilon$, membership in $\operatorname{Bad}_{t,j}^2$ implies
\[
r_{t,j}(v_t)-m>(1+\gamma)\varepsilon-m>\gamma\varepsilon.
\]
Since spectral expansion gives $\E[(r_{t,j}(v_t)-m)^2]\leq\lambda^2m$, Chebyshev's inequality gives
\[
\Pr[v_t\in\operatorname{Bad}_{t,j}^2\mid v_{<t}]
\leq\frac{\lambda^2m}{\gamma^2\varepsilon^2}
\leq\frac{\lambda^2}{\gamma^2\varepsilon},
\]
as required.
\end{proof}
\begin{proof}[Proof of \Cref{claim:embedding-bound-hypergraph-container}]
Set $\gamma \coloneqq \frac{\eta}{4d^2}$. The proof follows the same iteration as
\Cref{claim:embedding-bound-hypergraph} and is essentially immediate from the recursive relations in \Cref{eq:container-ambient-q-step} and \Cref{eq:container-good-step}. In particular, since we are promised each $v_i\notin\operatorname{Bad}^2_{i,t}$, for every $q_{i,t}$ we have the relation
\[
q_{i,t}\leq(1+\gamma)
\begin{cases}
\max\{\eps,p_{i,t}q_{i-1,t}\},&i\in I(v_{<t}),\\
\max\{\eps,q_{i-1,t}\},&i\notin I(v_{<t}).
\end{cases}
\]
and $q_{0,t}=1$. Iterating this inequality gives
\[
q_{t-1,t}\leq
(1+\gamma)^{t-1}
\max\left\{\eps,\prod_{i\in I(v_{<t})}p_{i,t}\right\},
\]
and our assumed bound on $\varepsilon$ in \eqref{eq:container-counting-parameters} gives that the latter term always dominates.
\end{proof}

\subsection{Necessity of Local-Spectral Expansion}

$\lambda$-products are a fairly strong notion of pseudorandom container. It is natural to ask whether a similar counting lemma holds for weaker pseudorandom distributions such as \textit{splittable complexes}, which roughly ensure for any sufficiently large event over prefixes $v_{\leq t}$, the distribution of $v_t$ remains close to uniform. In this section we prove this is not the case by analyzing walks on a sufficiently high girth expander -- a standard example of a splittable complex \cite{AJQST20}.

Toward this end, for any $d \in \mathbb{N}$, let $G=([N],[N],E)$ be a $D$-regular $O(D^{-1/2})$-spectral expander with girth at least $2d-1$ (such graphs exist for all large enough $D$ and infinitely many $N$ \cite{lubotzky1988ramanujan}) for $D$ a sufficiently large function of $d$ to be set. Let $X_G(d)$ be the set of tuples generated by taking a length $d$ walk in $G$. The key to the construction is simply that for any $i$, whenever $(v_1,\ldots,v_i)$ is non-backtracking, $v_1$ and $v_i$ uniquely determine the path between them (as two paths would violate the girth). This will allow us to define a graph $\cF_{1,i}$ such that deciding if $(v_1,v_i) \in \cF$ depends only on the value of the unique $v_2$ connecting them, causing the total probability to be much larger than the product of the marginals.

\begin{proposition}
\label{prop:expander-walk-counterexample}
For every $d\geq3$, $\eps,\delta\in(0,1)$, and $\lambda>0$, there exists a $\lambda$-expander $G$, and a $(\eps,\delta)$-pseudorandom graph $\cF\subseteq X_G(2)$ relative to $X_G$ such that for
\[
\cH:=\{\{1,j\}:2\leq j\leq d\},
\]
\[
\mu(\cF_{1j}) \leq \frac12 \quad(2\leq j\leq d),
\qquad
\Pr_{v\sim X}[v\text{ is homomorphic to }\cH]
\geq \frac{1}{3}
\]
\end{proposition}

\begin{proof}
We will take $G$ to be any two-sided $D$-regular $\lambda$-expander with girth at least $2d-1$ and $D = \Omega(\lambda^{-2})$ a sufficiently large function of $d,\varepsilon,\delta$ (we may always take $\lambda$ as small as we want in the statement, since any $\lambda'$-expander is a $\lambda$-expander for $\lambda>\lambda'$). Pick a random subset $S \subset X_{G}[1,2]$ of half the edges of (the double cover of) $G$. For each $j>1$, define $\cF_{1j}$ on $X_G[1,j]$ as
\[
\cF_{1j}:=\{(v_1,v_j)\in X[1,j]:
\text{there is a non-backtracking path $v_1,\ldots,v_j$ with $(v_1,v_2) \in S$}\},
\]
where $v_2$ above is the second step in the unique non-backtracking $v_1 \to v_j$ path in $G$, and $\cF_{ij}:=\emptyset\quad(i>1)$ otherwise. The girth assumption similarly implies that a pair admitting such a path cannot be the endpoints of a backtracking walk of the same length.

Since a tuple $v=(v_1,\ldots,v_d)$ is homomorphic to $\cH$ exactly when it is non-backtracking and $(v_1,v_2) \in S$, it is immediate from the construction that
\[
\Pr_{v\sim X}[v\text{ is homomorphic to }\cH]
=\frac{1}{2}\left(1-\frac1D\right)^{d-2} \geq \frac{1}{3}
\]
for large enough $D$. In other words, it is exactly the probability of sampling the first edge in $S$, then not backtracking for the remainder of the walk. On the other hand, since each $(v_1,v_2)$ has $(D-1)^{j-2}$ non-backtracking extensions to $v_j$ out of $D^{j-2}$ extensions in the walk, each
\[
\mu(\cF_{1j})=\frac12(1-\frac1D)^{j-2} \leq \frac{1}{2}
\]
as well.

Thus it remains to argue $\cF$ is pseudorandom with high probability. Toward this end, first note that every index $j$, $X_G[1,j]$ remains an $O(1/\sqrt{D})$-expander. Now, for any subsets $A_1,A_2 \subseteq [N]$ of measure at least $\varepsilon$, the expander-mixing lemma applied to $X_{G}[1,j]$ implies there are at least $\Omega(\varepsilon^2 ND^{j-1})$ edges in $X_{G}[1,j]$ (counted with multiplicity) in the rectangle $R=A_1 \times A_2$. For an edge $(v_1,v_2) \in X_G[1,2]$, write $\operatorname{Ext}_j(v_1,v_2)$ to denote the set of $(v_1,v_j) \in V_1 \times V_j$ s.t. $v_j$ forms a $(j-1)$-step non-backtracking walk starting with $(v_1,v_2)$. The total number of edges of $\cF_{1j}$ in the rectangle $R$ is then the sum over all $(v_1,v_2) \in S$ of $\operatorname{Ext}_j(v_1,v_2) \cap R$. Since $S$ is a random half the edges, this is a negatively correlated sum with expectation at most half the number of edges of $X_G[1,j]$ in $R$. Moreover, $\mu(\cF_{1j})\geq\frac12-\frac{j-2}{2D}$, so for $D\geq d/\delta$, a Hoeffding bound gives that the probability the density exceeds $\mu(\cF_{1j})+\delta$ is at most $\exp(-\Omega(\delta^2\eps^4ND))$. Thus for $D$ a sufficiently large function of $\delta$ and $\varepsilon$, this suffices to union bound over all possible rectangles and coordinate pairs, and $\cF$ is $(\varepsilon,\delta)$-pseudorandom with high probability.
\end{proof}
\begingroup
\small
\bibliographystyle{alphaurl}
\bibliography{hdx-pseudorandom}

@misc{ImpagliazzoK10,
  author    = {Russell Impagliazzo and Valentine Kabanets},
  title     = {Constructive Proofs of Concentration Bounds},
  year      = {2010},
  institution = {Electronic Colloquium on Computational Complexity (ECCC)},
  url       = {https://eccc.weizmann.ac.il/report/2010/072/}
}

@inproceedings{doron2022high,
  title={High-probability list-recovery, and applications to heavy hitters},
  author={Doron, Dean and Wootters, Mary},
  booktitle={49th International Colloquium on Automata, Languages, and Programming (ICALP 2022)},
  series={LIPIcs},
  volume={229},
  year={2022}
}

@inproceedings {ALGV19,
    AUTHOR = {Anari, Nima and Liu, Kuikui and Gharan, Shayan Oveis and
              Vinzant, Cynthia},
     TITLE = {Log-concave polynomials {II}: {H}igh-dimensional walks and an
              {FPRAS} for counting bases of a matroid},
 BOOKTITLE = {S{TOC}'19---{P}roceedings of the 51st {A}nnual {ACM} {SIGACT}
              {S}ymposium on {T}heory of {C}omputing},
     PAGES = {1--12},
 PUBLISHER = {ACM, New York},
      YEAR = {2019},
   MRCLASS = {68W25 (68W20)},
  MRNUMBER = {4003314},
       DOI = {10.1145/3313276.3316385},
       URL = {https://doi.org/10.1145/3313276.3316385},
}

@incollection {ALG20,
    AUTHOR = {Anari, Nima and Liu, Kuikui and Gharan, Shayan Oveis},
     TITLE = {Spectral independence in high-dimensional expanders and
              applications to the hardcore model},
 BOOKTITLE = {2020 {IEEE} 61st {A}nnual {S}ymposium on {F}oundations of
              {C}omputer {S}cience},
     PAGES = {1319--1330},
 PUBLISHER = {IEEE Computer Soc., Los Alamitos, CA},
      YEAR = {[2020] \copyright 2020},
   MRCLASS = {68R10 (68Q87)},
  MRNUMBER = {4232133},
       DOI = {10.1109/FOCS46700.2020.00125},
       URL = {https://doi.org/10.1109/FOCS46700.2020.00125},
}

@incollection {KM17,
    AUTHOR = {Kaufman, Tali and Mass, David},
     TITLE = {High dimensional random walks and colorful expansion},
 BOOKTITLE = {8th {I}nnovations in {T}heoretical {C}omputer {S}cience
              {C}onference},
    SERIES = {LIPIcs. Leibniz Int. Proc. Inform.},
    VOLUME = {67},
     PAGES = {Art. No. 4, 27},
 PUBLISHER = {Schloss Dagstuhl. Leibniz-Zent. Inform., Wadern},
      YEAR = {2017},
   MRCLASS = {05C81 (60G50)},
  MRNUMBER = {3754928},
}

@incollection {DD19,
    AUTHOR = {Dikstein, Yotam and Dinur, Irit},
     TITLE = {Agreement testing theorems on layered set systems},
 BOOKTITLE = {2019 {IEEE} 60th {A}nnual {S}ymposium on {F}oundations of
              {C}omputer {S}cience},
     PAGES = {1495--1524},
 PUBLISHER = {IEEE Comput. Soc. Press, Los Alamitos, CA},
      YEAR = {[2019] \copyright 2019},
   MRCLASS = {68W20},
  MRNUMBER = {4228238},
       DOI = {10.1109/FOCS.2019.00088},
       URL = {https://doi.org/10.1109/FOCS.2019.00088},
}

@incollection {DK17,
    AUTHOR = {Dinur, Irit and Kaufman, Tali},
     TITLE = {High dimensional expanders imply agreement expanders},
 BOOKTITLE = {58th {A}nnual {IEEE} {S}ymposium on {F}oundations of
              {C}omputer {S}cience---{FOCS} 2017},
     PAGES = {974--985},
 PUBLISHER = {IEEE Computer Soc., Los Alamitos, CA},
      YEAR = {2017},
   MRCLASS = {05C75 (68W20)},
  MRNUMBER = {3734297},
       DOI = {10.1109/FOCS.2017.94},
       URL = {https://doi.org/10.1109/FOCS.2017.94},
}

@article{Opp18,
  title={Local spectral expansion approach to high dimensional expanders part {I}: Descent of spectral gaps},
  author={Oppenheim, Izhar},
  journal={Discrete \& Computational Geometry},
  volume={59},
  number={2},
  pages={293--330},
  year={2018},
  publisher={Springer}
}

@article{KO20,
  author       = {Tali Kaufman and
                  Izhar Oppenheim},
  title        = {High Order Random Walks: Beyond Spectral Gap},
  journal      = {Comb.},
  volume       = {40},
  number       = {2},
  pages        = {245--281},
  year         = {2020},
  url          = {https://doi.org/10.1007/s00493-019-3847-0},
  doi          = {10.1007/S00493-019-3847-0},
  bibsource    = {dblp computer science bibliography, https://dblp.org}
}

@inproceedings{BHKL22,
  author    = {Mitali Bafna and
               Max Hopkins and
               Tali Kaufman and
               Shachar Lovett},
  editor    = {Joseph (Seffi) Naor and
               Niv Buchbinder},
  title     = {High Dimensional Expanders: Eigenstripping, Pseudorandomness, and
               Unique Games},
  booktitle = {Proceedings of the 2022 {ACM-SIAM} Symposium on Discrete Algorithms,
               {SODA} 2022, Virtual Conference / Alexandria, VA, USA, January 9 -
               12, 2022},
  pages     = {1069--1128},
  publisher = {{SIAM}},
  year      = {2022},
  url       = {https://doi.org/10.1137/1.9781611977073.47},
  doi       = {10.1137/1.9781611977073.47},
  bibsource = {dblp computer science bibliography, https://dblp.org}
}

@incollection {DDFH18,
    AUTHOR = {Dikstein, Yotam and Dinur, Irit and Filmus, Yuval and Harsha,
              Prahladh},
     TITLE = {Boolean function analysis on high-dimensional expanders},
 BOOKTITLE = {Approximation, randomization, and combinatorial optimization.
              {A}lgorithms and techniques},
    SERIES = {LIPIcs. Leibniz Int. Proc. Inform.},
    VOLUME = {116},
     PAGES = {Art. No. 38, 20},
 PUBLISHER = {Schloss Dagstuhl. Leibniz-Zent. Inform., Wadern},
      YEAR = {2018},
   MRCLASS = {68W20 (06E30)},
  MRNUMBER = {3857276},
}

@article{kaufman2016isoperimetric,
  title={Isoperimetric inequalities for {R}amanujan complexes and topological expanders},
  author={Kaufman, Tali and Kazhdan, David and Lubotzky, Alexander},
  journal={Geometric and Functional Analysis},
  volume={26},
  number={1},
  pages={250--287},
  year={2016},
  publisher={Springer}
}

@inproceedings{anshu2023nlts,
  title={{NLTS} {H}amiltonians from good quantum codes},
  author={Anshu, Anurag and Breuckmann, Nikolas P and Nirkhe, Chinmay},
  booktitle={Proceedings of the 55th Annual ACM Symposium on Theory of Computing},
  pages={1090--1096},
  year={2023}
}

@article{green2024new,
  title={New bounds for the {F}urstenberg--{S}{\'a}rk{\"o}zy theorem},
  author={Green, Ben and Sawhney, Mehtaab},
  journal={arXiv preprint arXiv:2411.17448},
  year={2024}
}

@article{keller2024t,
  title={On t-intersecting families of permutations},
  author={Keller, Nathan and Lifshitz, Noam and Minzer, Dor and Sheinfeld, Ohad},
  journal={Advances in Mathematics},
  volume={445},
  pages={109650},
  year={2024},
  publisher={Elsevier}
}

@inproceedings{impagliazzo1997p,
  title={{P} = {BPP} if {E} requires exponential circuits: Derandomizing the {XOR} lemma},
  author={Impagliazzo, Russell and Wigderson, Avi},
  booktitle={Proceedings of the twenty-ninth annual ACM symposium on Theory of computing},
  pages={220--229},
  year={1997}
}

@inproceedings{impagliazzo2008uniform,
  title={Uniform direct product theorems: simplified, optimized, and derandomized},
  author={Impagliazzo, Russell and Jaiswal, Ragesh and Kabanets, Valentine and Wigderson, Avi},
  booktitle={Proceedings of the Fortieth Annual ACM Symposium on Theory of Computing},
  pages={579--588},
  year={2008}
}

@incollection{goldreich2011yao,
  title={On {Y}ao's {XOR}-lemma},
  author={Goldreich, Oded and Nisan, Noam and Wigderson, Avi},
  booktitle={Studies in Complexity and Cryptography. Miscellanea on the Interplay between Randomness and Computation: In Collaboration with Lidor Avigad, Mihir Bellare, Zvika Brakerski, Shafi Goldwasser, Shai Halevi, Tali Kaufman, Leonid Levin, Noam Nisan, Dana Ron, Madhu Sudan, Luca Trevisan, Salil Vadhan, Avi Wigderson, David Zuckerman},
  pages={273--301},
  year={2011},
  publisher={Springer}
}

@article{keller2023sharp,
  title={Sharp hypercontractivity for global functions},
  author={Keller, Nathan and Lifshitz, Noam and Marcus, Omri},
  journal={arXiv preprint arXiv:2307.01356},
  year={2023}
}

@inproceedings{dinur2018towards,
  title={Towards a proof of the 2-to-1 games conjecture?},
  author={Dinur, Irit and Khot, Subhash and Kindler, Guy and Minzer, Dor and Safra, Muli},
  booktitle={Proceedings of the 50th Annual ACM SIGACT Symposium on Theory of Computing},
  pages={376--389},
  year={2018}
}

@inproceedings{hopkins2025hypercontractivity,
  title={Hypercontractivity on {HDX} {II}: Symmetrization and $q$-Norms},
  author={Hopkins, Max},
  booktitle={Proceedings of the 57th Annual ACM Symposium on Theory of Computing},
  pages={96--103},
  year={2025}
}

@inproceedings{subhash2018pseudorandom,
  title={Pseudorandom sets in {G}rassmann graph have near-perfect expansion},
  author={Khot, Subhash and Minzer, Dor and Safra, Muli},
  booktitle={2018 IEEE 59th Annual Symposium on Foundations of Computer Science (FOCS)},
  pages={592--601},
  year={2018},
  organization={IEEE}
}

@inproceedings{AJQST20,
  author       = {Vedat Levi Alev and
                  Fernando Granha Jeronimo and
                  Dylan Quintana and
                  Shashank Srivastava and
                  Madhur Tulsiani},
  editor       = {Shuchi Chawla},
  title        = {List Decoding of Direct Sum Codes},
  booktitle    = {Proceedings of the 2020 {ACM-SIAM} Symposium on Discrete Algorithms,
                  {SODA} 2020, Salt Lake City, UT, USA, January 5-8, 2020},
  pages        = {1412--1425},
  publisher    = {{SIAM}},
  year         = {2020},
  url          = {https://doi.org/10.1137/1.9781611975994.85},
  doi          = {10.1137/1.9781611975994.85},
  bibsource    = {dblp computer science bibliography, https://dblp.org}
}

@inproceedings{BM24,
  author       = {Mitali Bafna and
                  Dor Minzer},
  editor       = {Bojan Mohar and
                  Igor Shinkar and
                  Ryan O'Donnell},
  title        = {Characterizing Direct Product Testing via Coboundary Expansion},
  booktitle    = {Proceedings of the 56th Annual {ACM} Symposium on Theory of Computing,
                  {STOC} 2024, Vancouver, BC, Canada, June 24-28, 2024},
  pages        = {1978--1989},
  publisher    = {{ACM}},
  year         = {2024},
  url          = {https://doi.org/10.1145/3618260.3649714},
  doi          = {10.1145/3618260.3649714},
  bibsource    = {dblp computer science bibliography, https://dblp.org}
}

@inproceedings{DD24a,
  author       = {Yotam Dikstein and
                  Irit Dinur},
  editor       = {Bojan Mohar and
                  Igor Shinkar and
                  Ryan O'Donnell},
  title        = {Agreement Theorems for High Dimensional Expanders in the Low Acceptance
                  Regime: The Role of Covers},
  booktitle    = {Proceedings of the 56th Annual {ACM} Symposium on Theory of Computing,
                  {STOC} 2024, Vancouver, BC, Canada, June 24-28, 2024},
  pages        = {1967--1977},
  publisher    = {{ACM}},
  year         = {2024},
  url          = {https://doi.org/10.1145/3618260.3649685},
  doi          = {10.1145/3618260.3649685},
  bibsource    = {dblp computer science bibliography, https://dblp.org}
}

@inproceedings{GHKLZ22,
  author       = {Jason Gaitonde and
                  Max Hopkins and
                  Tali Kaufman and
                  Shachar Lovett and
                  Ruizhe Zhang},
  editor       = {Amit Chakrabarti and
                  Chaitanya Swamy},
  title        = {Eigenstripping, Spectral Decay, and Edge-Expansion on Posets},
  booktitle    = {Approximation, Randomization, and Combinatorial Optimization. Algorithms
                  and Techniques, {APPROX/RANDOM} 2022, September 19-21, 2022, University
                  of Illinois, Urbana-Champaign, {USA} (Virtual Conference)},
  series       = {LIPIcs},
  volume       = {245},
  pages        = {16:1--16:24},
  publisher    = {Schloss Dagstuhl - Leibniz-Zentrum f{\"{u}}r Informatik},
  year         = {2022},
  url          = {https://doi.org/10.4230/LIPIcs.APPROX/RANDOM.2022.16},
  doi          = {10.4230/LIPICS.APPROX/RANDOM.2022.16},
  bibsource    = {dblp computer science bibliography, https://dblp.org}
}

@inproceedings{BMVY25stoc,
  author       = {Mitali Bafna and
                  Dor Minzer and
                  Nikhil Vyas and
                  Zhiwei Yun},
  editor       = {Michal Kouck{\'{y}} and
                  Nikhil Bansal},
  title        = {Quasi-Linear Size {PCP}s with Small Soundness from {HDX}},
  booktitle    = {Proceedings of the 57th Annual {ACM} Symposium on Theory of Computing,
                  {STOC} 2025, Prague, Czechia, June 23-27, 2025},
  pages        = {45--53},
  publisher    = {{ACM}},
  year         = {2025},
  url          = {https://doi.org/10.1145/3717823.3718197},
  doi          = {10.1145/3717823.3718197},
  bibsource    = {dblp computer science bibliography, https://dblp.org}
}

@inproceedings{BM25,
  author       = {Mitali Bafna and
                  Dor Minzer},
  editor       = {Michal Kouck{\'{y}} and
                  Nikhil Bansal},
  title        = {Constant Degree Networks for Almost-Everywhere Reliable Transmission},
  booktitle    = {Proceedings of the 57th Annual {ACM} Symposium on Theory of Computing,
                  {STOC} 2025, Prague, Czechia, June 23-27, 2025},
  pages        = {1319--1328},
  publisher    = {{ACM}},
  year         = {2025},
  url          = {https://doi.org/10.1145/3717823.3718170},
  doi          = {10.1145/3717823.3718170},
  bibsource    = {dblp computer science bibliography, https://dblp.org}
}

@inproceedings{PK22,
  author       = {Pavel Panteleev and
                  Gleb Kalachev},
  editor       = {Stefano Leonardi and
                  Anupam Gupta},
  title        = {Asymptotically good Quantum and locally testable classical {LDPC}
                  codes},
  booktitle    = {{STOC} '22: 54th Annual {ACM} {SIGACT} Symposium on Theory of Computing,
                  Rome, Italy, June 20 - 24, 2022},
  pages        = {375--388},
  publisher    = {{ACM}},
  year         = {2022},
  url          = {https://doi.org/10.1145/3519935.3520017},
  doi          = {10.1145/3519935.3520017},
  bibsource    = {dblp computer science bibliography, https://dblp.org}
}

@inproceedings{DELLM22,
  author       = {Irit Dinur and
                  Shai Evra and
                  Ron Livne and
                  Alexander Lubotzky and
                  Shahar Mozes},
  editor       = {Stefano Leonardi and
                  Anupam Gupta},
  title        = {Locally testable codes with constant rate, distance, and locality},
  booktitle    = {{STOC} '22: 54th Annual {ACM} {SIGACT} Symposium on Theory of Computing,
                  Rome, Italy, June 20 - 24, 2022},
  pages        = {357--374},
  publisher    = {{ACM}},
  year         = {2022},
  url          = {https://doi.org/10.1145/3519935.3520024},
  doi          = {10.1145/3519935.3520024},
  bibsource    = {dblp computer science bibliography, https://dblp.org}
}

@inproceedings{dikstein2024chernoff,
  title={{C}hernoff bounds and reverse hypercontractivity on {HDX}},
  author={Dikstein, Yotam and Hopkins, Max},
  booktitle={2024 IEEE 65th Annual Symposium on Foundations of Computer Science (FOCS)},
  pages={870--919},
  year={2024},
  organization={IEEE}
}

@inproceedings{DDL24,
  author       = {Yotam Dikstein and
                  Irit Dinur and
                  Alexander Lubotzky},
  title        = {Low Acceptance Agreement Tests via Bounded-Degree Symplectic {HDX}s},
  booktitle    = {65th {IEEE} Annual Symposium on Foundations of Computer Science, {FOCS}
                  2024, Chicago, IL, USA, October 27-30, 2024},
  pages        = {826--861},
  publisher    = {{IEEE}},
  year         = {2024},
  url          = {https://doi.org/10.1109/FOCS61266.2024.00058},
  doi          = {10.1109/FOCS61266.2024.00058},
  bibsource    = {dblp computer science bibliography, https://dblp.org}
}

@inproceedings{AJKPV22,
  author       = {Nima Anari and
                  Vishesh Jain and
                  Frederic Koehler and
                  Huy Tuan Pham and
                  Thuy{-}Duong Vuong},
  editor       = {Stefano Leonardi and
                  Anupam Gupta},
  title        = {Entropic independence: optimal mixing of down-up random walks},
  booktitle    = {{STOC} '22: 54th Annual {ACM} {SIGACT} Symposium on Theory of Computing,
                  Rome, Italy, June 20 - 24, 2022},
  pages        = {1418--1430},
  publisher    = {{ACM}},
  year         = {2022},
  url          = {https://doi.org/10.1145/3519935.3520048},
  doi          = {10.1145/3519935.3520048},
  bibsource    = {dblp computer science bibliography, https://dblp.org}
}

@article{hsieh2025explicit,
  title={Explicit lossless vertex expanders},
  author={Hsieh, Jun-Ting and Lubotzky, Alexander and Mohanty, Sidhanth and Reiner, Assaf and Zhang, Rachel Yun},
  journal={arXiv preprint arXiv:2504.15087},
  year={2025}
}

@article{Dikstein2026HighRate,
  title={High Rate Efficient Local List Decoding from {HDX}},
  author={Dikstein, Yotam and Hopkins, Max and Impagliazzo, Russell and Pitassi, Toniann},
  journal={arXiv preprint arXiv:2601.22535},
  year={2026}
}

@inproceedings{BLM24,
  title={Constant degree direct product testers with small soundness},
  author={Bafna, Mitali and Lifshitz, Noam and Minzer, Dor},
  booktitle={2024 IEEE 65th Annual Symposium on Foundations of Computer Science (FOCS)},
  pages={862--869},
  year={2024},
  organization={IEEE}
}

@article{bourgain1992influence,
  title={The influence of variables in product spaces},
  author={Bourgain, Jean and Kahn, Jeff and Kalai, Gil and Katznelson, Yitzhak and Linial, Nathan},
  journal={Israel Journal of Mathematics},
  volume={77},
  number={1},
  pages={55--64},
  year={1992},
  publisher={Springer}
}

@article{talagrand1994russo,
  title={On {R}usso's approximate zero-one law},
  author={Talagrand, Michel},
  journal={The Annals of Probability},
  pages={1576--1587},
  year={1994},
  publisher={JSTOR}
}

@article{friedgut1996every,
  title={Every monotone graph property has a sharp threshold},
  author={Friedgut, Ehud and Kalai, Gil},
  journal={Proceedings of the American mathematical Society},
  volume={124},
  number={10},
  pages={2993--3002},
  year={1996}
}

@phdthesis{zhao2021generalizations,
  title={Generalizations and Applications of Hypercontractivity and Small-Set Expansion},
  author={Zhao, Yu},
  year={2021},
  school={Columbia University}
}

@article{minzer2026near,
  title={Near optimal alphabet-soundness tradeoff {PCP}s},
  author={Minzer, Dor and Zheng, Kai Zhe},
  journal={Journal of the ACM},
  volume={73},
  number={4},
  pages={1--98},
  year={2026},
  publisher={ACM New York, NY}
}

@article{keevash2021global,
  title={Global hypercontractivity and its applications},
  author={Keevash, Peter and Lifshitz, Noam and Long, Eoin and Minzer, Dor},
  journal={arXiv preprint arXiv:2103.04604},
  year={2021}
}

@article{keevash2023sharp,
  title={Sharp hypercontractivity for symmetric groups and its applications},
  author={Keevash, Peter and Lifshitz, Noam},
  journal={arXiv preprint arXiv:2307.15030},
  year={2023}
}

@article{dinur2020explicit,
  title={Explicit {SoS} lower bounds from high-dimensional expanders},
  author={Dinur, Irit and Filmus, Yuval and Harsha, Prahladh and Tulsiani, Madhur},
  journal={arXiv preprint arXiv:2009.05218},
  year={2020}
}

@inproceedings{HL22,
  author       = {Max Hopkins and
                  Ting{-}Chun Lin},
  title        = {Explicit Lower Bounds Against {\(\Omega\)}(n)-Rounds of Sum-of-Squares},
  booktitle    = {63rd {IEEE} Annual Symposium on Foundations of Computer Science, {FOCS}
                  2022, Denver, CO, USA, October 31 - November 3, 2022},
  pages        = {662--673},
  publisher    = {{IEEE}},
  year         = {2022},
  url          = {https://doi.org/10.1109/FOCS54457.2022.00069},
  doi          = {10.1109/FOCS54457.2022.00069},
  bibsource    = {dblp computer science bibliography, https://dblp.org}
}

@article{LSV05,
  title={Explicit constructions of {R}amanujan complexes of type {$\tilde{A}_d$}},
  author={Lubotzky, Alexander and Samuels, Beth and Vishne, Uzi},
  journal={European Journal of Combinatorics},
  volume={26},
  number={6},
  pages={965--993},
  year={2005},
  publisher={Elsevier}
}

@inproceedings{impagliazzo2009new,
  title={New direct-product testers and 2-query {PCP}s},
  author={Impagliazzo, Russell and Kabanets, Valentine and Wigderson, Avi},
  booktitle={Proceedings of the forty-first annual ACM symposium on Theory of computing},
  pages={131--140},
  year={2009}
}

@article{lubotzky1988ramanujan,
  title={Ramanujan graphs},
  author={Lubotzky, Alexander and Phillips, Ralph and Sarnak, Peter},
  journal={Combinatorica},
  volume={8},
  number={3},
  pages={261--277},
  year={1988},
  publisher={Springer-Verlag Berlin/Heidelberg}
}

@INPROCEEDINGS{KelleyL25,
  author={Kelley, Zander and Lyu, Xin},
  booktitle={2025 IEEE 66th Annual Symposium on Foundations of Computer Science (FOCS)}, 
  title={More efficient sifting for grid norms, and applications to multiparty communication complexity}, 
  year={2025},
  volume={},
  number={},
  pages={1525-1536},
  doi={10.1109/FOCS63196.2025.00080}}

@inproceedings{KelleyLM24, author = {Kelley, Zander and Lovett, Shachar and Meka, Raghu}, title = {Explicit Separations between Randomized and Deterministic Number-on-Forehead Communication}, year = {2024}, isbn = {9798400703836}, publisher = {Association for Computing Machinery}, address = {New York, NY, USA}, url = {https://doi.org/10.1145/3618260.3649721}, doi = {10.1145/3618260.3649721}, booktitle = {Proceedings of the 56th Annual ACM Symposium on Theory of Computing}, pages = {1299–1310}, numpages = {12}, location = {Vancouver, BC, Canada}, series = {STOC 2024} }

@incollection{Thomason87,
title = {Pseudo-Random Graphs},
editor = {A. Barlotti and M. Biliotti and A. Cossu and G. Korchmaros and G. Tallini},
series = {North-Holland Mathematics Studies},
publisher = {North-Holland},
volume = {144},
pages = {307-331},
year = {1987},
booktitle = {Annals of Discrete Mathematics (33)},
issn = {0304-0208},
doi = {https://doi.org/10.1016/S0304-0208(08)73063-9},
url = {https://www.sciencedirect.com/science/article/pii/S0304020808730639},
author = {Andrew Thomason}
}

@article{ChungGW89,
  author  = {Chung, Fan R. K. and Graham, Ronald L. and Wilson, Richard M.},
  title   = {Quasi-Random Graphs},
  journal = {Combinatorica},
  volume  = {9},
  number  = {4},
  pages   = {345--362},
  year    = {1989},
  doi     = {10.1007/BF02125347}
}

@article{ChungG02,
  author  = {Chung, Fan R. K. and Graham, Ronald L.},
  title   = {Sparse Quasi-Random Graphs},
  journal = {Combinatorica},
  volume  = {22},
  pages   = {217--244},
  year    = {2002},
  doi     = {10.1007/s004930200010} 
}

@article{KohayakawaR03,
author = {Kohayakawa, Y. and Rödl, V.},
title = {Regular pairs in sparse random graphs {I}},
journal = {Random Structures \& Algorithms},
volume = {22},
number = {4},
pages = {359-434},
doi = {https://doi.org/10.1002/rsa.10081},
url = {https://onlinelibrary.wiley.com/doi/abs/10.1002/rsa.10081},
year = {2003}
}

@article{KohayakawaRS04,
  author  = {Kohayakawa, Yoshiharu and R\"odl, Vojt\v{e}ch and Sissokho, Papa},
  title   = {Embedding Graphs with Bounded Degree in Sparse Pseudorandom Graphs},
  journal = {Israel Journal of Mathematics},
  volume  = {139},
  pages   = {93--137},
  year    = {2004},
  doi     = {10.1007/BF02787543} 
}

@article{ConlonFZ14,
title = {Extremal results in sparse pseudorandom graphs},
journal = {Advances in Mathematics},
volume = {256},
pages = {206-290},
year = {2014},
issn = {0001-8708},
doi = {https://doi.org/10.1016/j.aim.2013.12.004},
url = {https://www.sciencedirect.com/science/article/pii/S0001870813004507},
author = {David Conlon and Jacob Fox and Yufei Zhao}
}

@article{AllenBSS20,
author = {Allen, Peter and Böttcher, Julia and Skokan, Jozef and Stein, Maya},
title = {Regularity inheritance in pseudorandom graphs},
journal = {Random Structures \& Algorithms},
volume = {56},
number = {2},
pages = {306-338},
doi = {https://doi.org/10.1002/rsa.20851},
url = {https://onlinelibrary.wiley.com/doi/abs/10.1002/rsa.20851},
year = {2020}
}

@INPROCEEDINGS{FilmusHHK24,
  author={Filmus, Yuval and Hatami, Hamed and Hosseini, Kaave and Kelman, Esty},
  booktitle={2024 IEEE 65th Annual Symposium on Foundations of Computer Science (FOCS)}, 
  title={Sparse Graph Counting and {K}elley--{M}eka Bounds for Binary Systems}, 
  year={2024},
  pages={1559-1578},
  doi={10.1109/FOCS61266.2024.00098}}

@article{LenzM15, title={EIGENVALUES AND LINEAR QUASIRANDOM HYPERGRAPHS}, volume={3}, DOI={10.1017/fms.2014.22}, journal={Forum of Mathematics, Sigma}, author={John Lenz and Dhruv Mubayi}, year={2015}, pages={e2}}

@article{FriedmanW95,
author = {Friedman, Joel and Wigderson, Avi},
title = {On the second eigenvalue of hypergraphs},
year = {1995},
issue_date = {Mar 1995},
publisher = {Springer-Verlag},
address = {Berlin, Heidelberg},
volume = {15},
number = {1},
issn = {0209-9683},
url = {https://doi.org/10.1007/BF01294459},
doi = {10.1007/BF01294459},
journal = {Combinatorica},
month = mar,
pages = {43–65},
numpages = {23}
}

@article{KohayakawaRS02,
title = {Hypergraphs, Quasi-randomness, and Conditions for Regularity},
journal = {Journal of Combinatorial Theory, Series A},
volume = {97},
number = {2},
pages = {307-352},
year = {2002},
issn = {0097-3165},
doi = {https://doi.org/10.1006/jcta.2001.3217},
url = {https://www.sciencedirect.com/science/article/pii/S0097316501932170},
author = {Yoshiharu Kohayakawa and Vojtěch Rödl and Jozef Skokan}
}

@article{ConlonHPS12,
author = {Conlon, David and Hàn, Hiêp and Person, Yury and Schacht, Mathias},
title = {Weak quasi-randomness for uniform hypergraphs},
journal = {Random Structures \& Algorithms},
volume = {40},
number = {1},
pages = {1-38},
doi = {https://doi.org/10.1002/rsa.20389},
url = {https://onlinelibrary.wiley.com/doi/abs/10.1002/rsa.20389},
year = {2012}
}

@article{Towsner17,
author = {Towsner, Henry},
title = {{$\sigma$}-algebras for quasirandom hypergraphs},
journal = {Random Structures \& Algorithms},
volume = {50},
number = {1},
pages = {114-139},
doi = {https://doi.org/10.1002/rsa.20641},
url = {https://onlinelibrary.wiley.com/doi/abs/10.1002/rsa.20641},
year = {2017}
}

@article{Aigner-HorevCHPS18, title={Quasirandomness in Hypergraphs}, journal={Electronic Journal of Combinatorics}, volume={25}, url={https://www.combinatorics.org/ojs/index.php/eljc/article/view/v25i3p34}, DOI={10.37236/7537}, author={Aigner-Horev, Elad and Conlon, David and Hàn, Hiêp and Person, Yury and Schacht, Mathias}, year={2018}, month={Aug.}, pages={P3.34} }

@article{RodlNSSK05,
author = {V. Rödl  and B. Nagle  and J. Skokan  and M. Schacht  and Y. Kohayakawa },
title = {The hypergraph regularity method and its applications},
journal = {Proceedings of the National Academy of Sciences},
volume = {102},
number = {23},
pages = {8109-8113},
year = {2005},
doi = {10.1073/pnas.0502771102},
URL = {https://www.pnas.org/doi/abs/10.1073/pnas.0502771102}}

@article{FranklR02,
author = {Frankl, Peter and Rödl, Vojtěch},
title = {Extremal problems on set systems},
journal = {Random Structures \& Algorithms},
volume = {20},
number = {2},
pages = {131-164},
doi = {https://doi.org/10.1002/rsa.10017},
url = {https://onlinelibrary.wiley.com/doi/abs/10.1002/rsa.10017},
year = {2002}
}

@article{RodlS04,
author = {Rödl, Vojtěch and Skokan, Jozef},
title = {Regularity Lemma for k-uniform hypergraphs},
journal = {Random Structures \& Algorithms},
volume = {25},
number = {1},
pages = {1-42},
doi = {https://doi.org/10.1002/rsa.20017},
url = {https://onlinelibrary.wiley.com/doi/abs/10.1002/rsa.20017},
year = {2004}
}

@article{NagleRS06,
author = {Nagle, Brendan and Rödl, Vojtěch and Schacht, Mathias},
title = {The counting lemma for regular k-uniform hypergraphs},
journal = {Random Structures \& Algorithms},
volume = {28},
number = {2},
pages = {113-179},
doi = {https://doi.org/10.1002/rsa.20117},
url = {https://onlinelibrary.wiley.com/doi/abs/10.1002/rsa.20117},
year = {2006}
}

@article{Gowers07,
 ISSN = {0003486X},
 URL = {http://www.jstor.org/stable/20160083},
 author = {W. T. Gowers},
 journal = {Annals of Mathematics},
 number = {3},
 pages = {897--946},
 publisher = {Annals of Mathematics},
 title = {Hypergraph Regularity and the Multidimensional {S}zemerédi Theorem},
 urldate = {2026-08-30},
 volume = {166},
 year = {2007}
}

@article{Tao06,
  author  = {Tao, Terence},
  title   = {A Variant of the Hypergraph Removal Lemma},
  journal = {Journal of Combinatorial Theory, Series A},
  volume  = {113},
  number  = {7},
  pages   = {1257--1280},
  year    = {2006},
  doi     = {10.1016/j.jcta.2005.11.006}
}

@article{DementievaHNR02,
author = {Dementieva, Y. and Haxell, P. E. and Nagle, B. and Rödl, V.},
title = {On characterizing hypergraph regularity},
journal = {Random Structures \& Algorithms},
volume = {21},
number = {3-4},
pages = {293-335},
doi = {https://doi.org/10.1002/rsa.10058},
url = {https://onlinelibrary.wiley.com/doi/abs/10.1002/rsa.10058},
year = {2002}
}

@inproceedings{gur2022hypercontractivity,
  title={Hypercontractivity on high dimensional expanders},
  author={Gur, Tom and Lifshitz, Noam and Liu, Siqi},
  booktitle={Proceedings of the 54th Annual ACM SIGACT Symposium on Theory of Computing},
  pages={176--184},
  year={2022}
}

@inproceedings{bafna2022hypercontractivity,
  title={Hypercontractivity on high dimensional expanders},
  author={Bafna, Mitali and Hopkins, Max and Kaufman, Tali and Lovett, Shachar},
  booktitle={Proceedings of the 54th Annual ACM SIGACT Symposium on Theory of Computing},
  pages={185--194},
  year={2022}
}

@article{keevash2019hypercontractivity,
  title={Hypercontractivity for global functions and sharp thresholds},
  author={Keevash, Peter and Lifshitz, Noam and Long, Eoin and Minzer, Dor},
  journal={arXiv preprint arXiv:1906.05568},
  year={2019}
}

@article{friedgut1999sharp,
  title={Sharp thresholds of graph properties, and the {$k$-SAT} problem},
  author={Friedgut, Ehud and Bourgain, Jean},
  journal={Journal of the American mathematical Society},
  volume={12},
  number={4},
  pages={1017--1054},
  year={1999}
}

@article{hatami2012structure,
  title={A structure theorem for {B}oolean functions with small total influences},
  author={Hatami, Hamed},
  journal={Annals of Mathematics},
  pages={509--533},
  year={2012},
  publisher={JSTOR}
}

@inproceedings{alev2020improved,
  title={Improved analysis of higher order random walks and applications},
  author={Alev, Vedat Levi and Lau, Lap Chi},
  booktitle={Proceedings of the 52nd annual ACM SIGACT symposium on theory of computing},
  pages={1198--1211},
  year={2020}
}

@article{hoeffding1963probability,
  title={Probability inequalities for sums of bounded random variables},
  author={Hoeffding, Wassily},
  journal={Journal of the American statistical association},
  volume={58},
  number={301},
  pages={13--30},
  year={1963},
  publisher={Taylor \& Francis}
}

@article{dinur2021list,
  title={List-decoding with double samplers},
  author={Dinur, Irit and Harsha, Prahladh and Kaufman, Tali and Navon, Inbal Livni and Ta-Shma, Amnon},
  journal={SIAM journal on computing},
  volume={50},
  number={2},
  pages={301--349},
  year={2021},
  publisher={SIAM}
}

@article{KohayakawaMST17,
  author  = {Kohayakawa, Yoshiharu and Mota, Guilherme Oliveira and Schacht, Mathias and Taraz, Anusch},
  title   = {Counting Results for Sparse Pseudorandom Hypergraphs {I}},
  journal = {European Journal of Combinatorics},
  volume  = {65},
  pages   = {276--287},
  year    = {2017},
  doi     = {10.1016/j.ejc.2017.04.008}
}

@misc{Conlon26,
      title={Combinatorial theorems relative to sparse sets}, 
      author={David Conlon},
      year={2026},
      eprint={2608.01525},
      archivePrefix={arXiv},
      primaryClass={math.CO},
      url={https://arxiv.org/abs/2608.01525}, 
}

@article{ConlonFZ15,
  author  = {Conlon, David and Fox, Jacob and Zhao, Yufei},
  title   = {A Relative {S}zemer\'{e}di Theorem},
  journal = {Geometric and Functional Analysis},
  volume  = {25},
  number  = {3},
  pages   = {733--762},
  year    = {2015},
  doi     = {10.1007/s00039-015-0324-9}
}

@inproceedings{AbboudFKLM24,
  title={New graph decompositions and combinatorial {B}oolean matrix multiplication algorithms},
  author={Abboud, Amir and Fischer, Nick and Kelley, Zander and Lovett, Shachar and Meka, Raghu},
  booktitle={Proceedings of the 56th Annual ACM Symposium on Theory of Computing},
  pages={935--943},
  year={2024}
}

@INPROCEEDINGS{KelleyM23,
  author={Kelley, Zander and Meka, Raghu},
  booktitle={2023 IEEE 64th Annual Symposium on Foundations of Computer Science (FOCS)}, 
  title={Strong Bounds for 3-Progressions}, 
  year={2023},
  pages={933-973},
  doi={10.1109/FOCS57990.2023.00059}}
\endgroup

\appendix
\section{An Explicit Construction of a Pseudorandom Hypergraph}\label{app:explicit}
Our example is motivated by \cite[Theorem~V.2]{KelleyL25} which in turn builds on results from \cite{KelleyLM24}.

\begin{example}[Pseudorandom $k$-dimensional sub-hypergraphs]
    Let $q\geq 2$ be a prime power. Also let $d\geq k\geq 3, \ell\geq 1$. Consider the complete $d$-partite complex $X(d) = V_1\times\cdots\times V_d$, where we identify every part with the vector space $\F^\ell_q$, and define the $k$-dimensional sub-hypergraph $\cF:= \cF(d, k, q, \ell)\seq X(k)$ as follows. For any $k$-set $I\in\binom{[d]}{k}$, the tuple $v_I\in V_I$ is a hyperedge of $\cF_I$ if for every $\{i, j\}, \{i', j'\}\subset I$, we have $\langle v_i, v_j\rangle = \langle v_{i'}, v_{j'}\rangle$, where $\langle\cdot, \cdot\rangle$ is the usual inner product on $\F_q^\ell$.
\end{example}
Note that by symmetry $\mu(\cF_I) = \mu$ for all $I\in\binom{[d]}{k}$ for some $\mu > 0$.

\begin{theorem}\label{thm:pseudorandomness-example}
    $\cF = \cF(d, k, q, \ell)$ is $(\eps, \delta)$-pseudorandom for any $\eps\in(0, 1)$, and $\delta:= L_{\eps, n}^{1/\binom{d - 2}{k - 2}}$, where $n = q^\ell$ and
    \[L_{\eps, n}:= \min\{q^{-1} + (\eps\sqrt{n})^{-1}, 1\}.\]
\end{theorem}

To prove this theorem, we shall need the following consequence of the expander-mixing lemma for an `inner-product' bipartite graph which is naturally associated to the above hypergraph.

\begin{lemma}\label{lem:expander-mixing-inner-product}
    For any sets $X, Y\seq\F_q^\ell$ and any $c\in\F_q$, we have
    \[\#\{(x, y)\in X\times Y:\langle x, y\rangle = c\}\leq \frac{|X|\cdot|Y|}{q} + \sqrt{n\cdot|X|\cdot|Y|},\]
    where $n = |\F_q^\ell| = q^\ell$.
\end{lemma}
We prove \cref{lem:expander-mixing-inner-product} after proving \cref{thm:pseudorandomness-example}. We are now ready to prove \cref{thm:pseudorandomness-example}.

\begin{proof}[Proof of \cref{thm:pseudorandomness-example}]
    Fix any $I = \{i_1, i_2\}\subset[d]$, and write $I':= [d]\setminus I$. Also fix arbitrary $v_{I'}\in V_{I'}, \cT\seq\binom{I'}{k - 2}$. To establish the result we need to show that for any $X, Y\seq\F_q^\ell$ with $|X|, |Y|\geq\eps n = \eps q^\ell$, we have
    \[\frac{\left|G^{\cT}_{I}(v_{I'})\cap \left(X\times Y\right)\right|}{|X|\cdot|Y|}\leq\left(\mu + \delta\right)^{|\cT|}\]
    where recall that $\mu = \mu(\cF_J)$ for all $J\in\binom{[d]}{k}$. Assume $G^{\cT}_{I}(v_{I'})$ is non-empty, otherwise the inequality is trivial. Similarly, also assume $|\cT| > 0$ since otherwise the inequality is trivial.

    We first consider the case when $\cT = \{T\}$ is a singleton set. Write $C_T:= \{c\in\F_q: \langle v_i, v_j\rangle = c\text{ for all }i\neq j\in T\}$. Note that $|C_T| = 1$ if $|T|\geq 2$, and $C_T = \F_q$ if $|T| = 1$.

    Then note that
    \[G^{\cT}_{I}(v_{I'})\cap \left(X\times Y\right) = \bigsqcup_{c\in C_T}\{(x, y)\in X_c\times Y_c: \langle x, y\rangle = c\}\]
    where $X_c:= \{x\in X:\langle x, v_i\rangle = c\text{ for all }i\in T\}$, and $Y_c$ is similarly defined. Note that we have a disjoint union since we can identify any $x\in X$ with at most one $c\in C_T$ for which we can have $\langle x, v_i\rangle = c$ for all $i\in T$. Consequently, we have $\sum_{c\in C_T}|X_c|\leq|X|, \sum_{c\in C_T}|Y_c|\leq|Y|$. By \cref{lem:expander-mixing-inner-product}, we have, for any $c\in C_T$, $\#\{(x, y)\in X_c\times Y_c: \langle x, y\rangle = c\}\leq |X_c|\cdot|Y_c|/q + \sqrt{n|X_c|\cdot|Y_c|}$, and thus
    \[\left|G^{\cT}_{I}(v_{I'})\cap \left(X\times Y\right)\right|\leq \frac{1}{q}\cdot\sum_{c\in C_T}|X_c|\cdot|Y_c| + \sqrt{n}\cdot\sum_{c\in C_T}\sqrt{|X_c|\cdot|Y_c|}\]
    \[\leq \frac{1}{q}\cdot\left(\sum_{c\in C_T}|X_c|\right)\cdot\left(\sum_{c\in C_T}|Y_c|\right) + \sqrt{n}\cdot\sqrt{\sum_{c\in C_T}|X_c|}\cdot\sqrt{\sum_{c\in C_T}|Y_c|} \leq \frac{1}{q}\cdot|X|\cdot|Y| + \sqrt{n}\cdot\sqrt{|X|}\cdot\sqrt{|Y|},\]
    and thus
    \[\frac{\left|G^{\cT}_{I}(v_{I'})\cap \left(X\times Y\right)\right|}{|X|\cdot|Y|}\leq \frac{1}{q} + \sqrt{\frac{n}{|X|\cdot|Y|}}\leq\frac{1}{q} + \frac{1}{\eps\sqrt{n}},\]
    where in the last inequality we use the fact that $|X|, |Y|\geq\eps n$. Note that we also have $\frac{\left|G^{\cT}_{I}(v_{I'})\cap \left(X\times Y\right)\right|}{|X|\cdot|Y|}\leq 1$, and thus $\frac{\left|G^{\cT}_{I}(v_{I'})\cap \left(X\times Y\right)\right|}{|X|\cdot|Y|}\leq L_{\eps, n}\leq L_{\eps, n}^{1/\binom{d - 2}{k - 2}} = \delta\leq\mu + \delta$, as desired.

    Now consider the case $|\cT| = s\geq 2$. Fix any $T_0\in\cT$ and note that
    \[\frac{\left|G^{\cT}_{I}(v_{I'})\cap \left(X\times Y\right)\right|}{|X|\cdot|Y|}\leq \frac{\left|G^{\{T_0\}}_{I}(v_{I'})\cap \left(X\times Y\right)\right|}{|X|\cdot|Y|}\leq L_{\eps, n} = \delta^{\binom{d - 2}{k - 2}}\leq\delta^s\leq(\mu + \delta)^s,\]
    as desired.
\end{proof}
\begin{remark}
    In the proof, although it might seem that the $|\cT|\geq 2$ case was not handled tightly, that is not the case. To see that, choose $v_{I'} = \bm{0}$. Then for any $T\in\binom{[d]\setminus I}{k - 2}$, we have $G^{\{T\}}_{I}(v_{I'}) = \{(x, y)\in\F_q^\ell\times\F_q^\ell:\langle x, y\rangle = 0\}$. Consequently, $G^{\cT}_{I}(v_{I'}) = G^{\cT'}_{I}(v_{I'})$ for all non-empty $\cT, \cT'$, and thus increasing $|\cT|$ will not cause any decay in $\left|G^{\cT}_{I}(v_{I'})\cap \left(X\times Y\right)\right|/(|X|\cdot|Y|)$.
\end{remark}

\begin{proof}[Proof of \cref{lem:expander-mixing-inner-product}]
    Let $\chi:\F_q\to\C^*$ be a non-trivial additive character, i.e. $\chi(t + s) = \chi(t)\chi(s)$ for all $t,s\in\F_q$, and there exists $t$ for which $\chi(t)\neq 1$. Then by orthogonality of characters we have
    \[\1(\langle x, y\rangle = c) = \frac{1}{q}\sum_{a\in\F_q}\chi(a(\langle x, y\rangle - c)).\]
    Consequently, we have
    \[\#\{(x, y)\in X\times Y:\langle x, y\rangle = c\} - \frac{|X|\cdot|Y|}{q} = \frac{1}{q}\sum_{a\neq 0}\chi(-ac)\sum_{x\in X, y\in Y}\chi(a\langle x, y\rangle)\]
    \[\implies\left|\#\{(x, y)\in X\times Y:\langle x, y\rangle = c\} - \frac{|X|\cdot|Y|}{q}\right| \leq \frac{1}{q}\left|\sum_{a\neq 0}\chi(-ac)\sum_{x\in X, y\in Y}\chi(a\langle x, y\rangle)\right|\]
    \[\leq \frac{1}{q}\sum_{a\neq 0}\left|\sum_{x\in X, y\in Y}\chi(a\langle x, y\rangle)\right|, \]
    where we use the fact that $|\chi(t)| = 1$ for all $t\in\F_q$. Now, by Cauchy-Schwarz
    \[\left|\sum_{x\in X, y\in Y}\chi(a\langle x, y\rangle)\right|^2\leq |X|\cdot\sum_{x\in X}\left|\sum_{y\in Y}\chi(a\langle x, y\rangle)\right|^2\leq |X|\cdot\sum_{x\in \F_q^\ell}\left|\sum_{y\in Y}\chi(a\langle x, y\rangle)\right|^2\]
    \[ = |X|\cdot\sum_{x\in \F_q^\ell}\sum_{y, y'\in Y}\chi(a\langle x, y - y'\rangle) = |X|\cdot\sum_{y, y'\in Y}\sum_{x\in \F_q^\ell}\chi(a\langle x, y - y'\rangle) = |X|\cdot\sum_{y, y'\in Y}n\cdot\1(y = y'),\]
    where we used orthogonality of characters and $a\neq 0$. However $|X|\cdot\sum_{y, y'\in Y}n\cdot\1(y = y') = n|X|\cdot|Y|$, and we're now done.
\end{proof}

\end{document}